\documentclass[11pt,a4paper]{amsart}
\usepackage{amsmath,amssymb,amsthm}
\usepackage{microtype}
\usepackage{xcolor}
\usepackage{tikz}
\usepackage[colorlinks=true,linkcolor=black,citecolor=black,urlcolor=black]{hyperref}

\newtheorem{theorem}{Theorem}[section]
\newtheorem{lemma}[theorem]{Lemma}
\newtheorem{proposition}[theorem]{Proposition}

\theoremstyle{definition}
\newtheorem{definition}[theorem]{Definition}

\theoremstyle{remark}
\newtheorem{remark}[theorem]{Remark}

\newif\ifshowchanges \showchangestrue
\newcommand{\chgcolor}{\ifshowchanges\color{green!45!black}\hypersetup{linkcolor=green!45!black,citecolor=green!45!black}\fi}
\DeclareRobustCommand{\chg}[1]{{\leavevmode\chgcolor #1}}

\DeclareRobustCommand{\chgold}[1]{}
\DeclareRobustCommand{\chgdel}[1]{\ifshowchanges\chg{\textsuperscript{[--]}}\fi}

\let\dint\int%
\renewcommand{\int}{\mathop{\textstyle\dint}\nolimits}%
\newcommand{\E}{\mathbb E}
\renewcommand{\P}{\mathbb P}
\newcommand{\R}{\mathbb R}
\newcommand{\eps}{\varepsilon}
\DeclareMathSymbol{Q}{\mathalpha}{AMSb}{"51}%
\newcommand{\MT}{\mathrm{MT}}
\newcommand{\MCov}{\mathrm{MCov}}
\DeclareMathOperator{\tr}{tr}

\title{The Bass martingale as the maximum entropy martingale}
\author{M.~Beiglb\"ock, M.~Zona}
\thanks{We are very grateful to Julio Backhoff-Veraguas for many discussions, for contributing many ideas during the
writing of this article, and for numerous comments on the draft.}
\date{December 29, 2026}

\begin{document}

\begin{abstract}
The Gaussian distribution has maximal entropy with a given variance budget. In analogy, we characterize
the Bass martingale as the maximum entropy martingale with given initial and terminal distribution.
More precisely, building on work of Dereich, we show that among all martingales with given initial and terminal laws,
the Bass martingale has maximal coding complexity with respect to the $L^2$ distance.

For win martingales, which start at a point and end in $0$ or $1$, it provides a new answer to
Aldous' question for the most exciting game.

We also exhibit that Dereich's coding complexity is linked to a specific relative entropy $h_D$ that
is analogous to the one defined by Gantert. With these notions, we have the equality
\[
 \mathrm{AW}_{2,\mathrm{qv}}(Q,\mathbb W)^2\ =\ 2h_D(Q\mid\mathbb W),
\]
where $Q$ is the law of a martingale, $\mathbb W$ is Wiener measure and
$\mathrm{AW}_{2,\mathrm{qv}}$ is the adapted Wasserstein distance with quadratic variation cost. This
is analogous to Lassalle's identity $\mathrm{AW}_{2,\mathrm{CM}}(Q,\mathbb W)^2=2H(Q\mid\mathbb W)$ for Cameron--Martin costs and usual entropy, and
implies F\"ollmer's inequality as well as the classical Gaussian Talagrand inequality.
\end{abstract}


\maketitle

\section{Introduction}

It is a classical fact that among all probability distributions on $\R$ with a given variance, the Gaussian
distribution has maximal entropy. The goal of this article is to establish an analogue of this principle for
martingales: given the initial and the terminal law of a martingale, which martingale is the ``most random'' one? We
show that the answer is given by the \emph{Bass martingale}, where ``most random'' is understood in the sense of
\emph{coding complexity}, i.e.\ the number of nats needed to describe a path of the martingale up to a small error in
$L^2$. To leading order, this number is governed by the mean volatility of the martingale, and among all martingales
with the given initial and terminal law the Bass martingale has the largest mean volatility. For win martingales,
i.e.\ martingales which start at a point and end in $\{0,1\}$, this gives a new answer to Aldous' question for the
most exciting game (Section~\ref{sec:heur}). Moreover, the Bass martingale minimizes a specific relative entropy
w.r.t.\ Wiener measure, analogous to the one of Gantert, and twice this entropy is the squared adapted Wasserstein
distance to Wiener measure; this identity yields the transport inequalities of F\"ollmer and Talagrand.

As the number of nats is an entropy, our result amounts to a maximum entropy principle for martingales. In this
section we introduce the relevant objects and state our main results; the underlying heuristics are explained in
Remark~\ref{rem:heur}. We first establish our results for real-valued martingales and extend them to higher
dimensions in Appendices~\ref{sec:dim} and~\ref{app:entropy-d}.

\subsection{The Bass martingale}\label{sec:bass}
Let $\mu,\nu$ be probability measures on $\R$ with finite second moments and the same mean which are in convex order, $\mu\preceq_c\nu$,
i.e.\ $\int\varphi\,d\mu\le\int\varphi\,d\nu$ for all convex functions $\varphi$. By Strassen's theorem \cite{Strassen}
this is precisely the condition for the existence of a martingale from $\mu$ to $\nu$. The \emph{martingale Benamou--Brenier problem} \cite{BBHK} is
\begin{equation}\label{eq:MT}
 \MT(\mu,\nu)=\sup\Bigl\{\E\int_0^1\sigma_t\,dt:\ dM_t=\sigma_t\,dB_t,\ M_0\sim\mu,\ M_1\sim\nu\Bigr\},
\end{equation}
where the supremum is taken over all filtered probability spaces with a Brownian motion $B$ and all predictable
processes $\sigma$ such that $M$ is a square-integrable martingale.
As $\E\int_0^1\sigma_t^2\,dt=\E(M_1-M_0)^2=\int y^2\,d\nu-\int x^2\,d\mu$ does not depend on the particular martingale,
\eqref{eq:MT} is equivalent to minimizing $\E\int_0^1(\sigma_t-1)^2\,dt$. Broadly speaking, it therefore asks for the
martingale which follows the movement of a Brownian particle as closely as possible: its volatility should be as close as
possible to the volatility $1$ of Brownian motion, i.e.\ Brownian motion is ``stretched'' as little as necessary to
reach $\nu$.

\begin{definition}[Bass martingale]\label{def:smb}
By \cite{BBHK} the problem \eqref{eq:MT} admits an optimizer, which is unique in law. We call this optimizer the
\emph{Bass martingale} from $\mu$ to $\nu$.\footnote{In \cite{BBHK} the term Bass martingale is only used when
$(\mu,\nu)$ is irreducible; in this case $M_t=\E[F(W_1)\mid\mathcal F_t]$ for an increasing function $F$ and a Brownian motion $W$ with a suitable, possibly
random, initial value; for a deterministic initial value this is Bass's construction \cite{Bass}.
If $(\mu,\nu)$ is not irreducible, \cite{BBHK} uses the term \emph{stretched Brownian motion}. Since ``Bass martingale''
is much better known in the literature and irreducibility plays no role in this paper, we use the term Bass martingale.}
\end{definition}

\subsection{Coding complexity and the main results}\label{sec:codingintro}
Let $X$ be a random path in the Skorokhod space $D[0,1]$ and $\|\cdot\|$ the norm of $L^2[0,1]$. A \emph{code}
for $X$ is a measurable map $q\colon D[0,1]\to L^2[0,1]$ with countable range. Its \emph{cost} is the Shannon
entropy $H(q(X))=-\sum_zp_z\log p_z$, where $p_z=\P(q(X)=z)$, and its \emph{error} is
$(\E\|X-q(X)\|^2)^{1/2}$. We use natural logarithms and measure the cost in nats. By Shannon's source coding
theorem, this cost agrees up to one bit with the least expected length of a binary prefix code transmitting
$q(X)$, see Appendix~\ref{app:coding}.

Following Dereich \cite{Dereich}, we prescribe a budget $R\ge0$ and ask how well we can reconstruct $X$,
\begin{equation}\label{eq:entropy-coding-error}
 D_X(R)=\inf\bigl\{(\E\|X-q(X)\|^2)^{1/2}:\ q\text{ a code with }H(q(X))\le R\bigr\}.
\end{equation}
We call $D_X(R)$ the \emph{entropy coding error} at cost $R$. For martingales $dM_t=\sigma_t(M_t)\,dB_t$ with
sufficiently regular $\sigma$, Dereich \cite[Theorem~1.1]{Dereich} showed that\footnote{This is a special case
of Dereich's result, which covers coding w.r.t.\ $L^p$-norms, $p\ge1$.}
\begin{equation}\label{eq:dereich-thm}
 \lim_{R\to\infty}\sqrt R\,D_M(R)=\frac{\sqrt2}{\pi}\,\E\int_0^1|\sigma_t(M_t)|\,dt .
\end{equation}

Since the optimization in the Bass problem is not limited to martingale diffusions, we need an extension of Dereich's
formula. In the following, a \emph{martingale} is a square-integrable c\`adl\`ag martingale $M=(M_t)_{t\in[0,1]}$ on a filtered
probability space satisfying the usual conditions; it may jump and may have singular quadratic variation. Let $[M]$ be its
quadratic variation and $a_t\,dt$ the absolutely continuous part of $d[M]_t$, so that $a$ is a predictable nonnegative
process. The \emph{mean volatility} of $M$ is
\[
 A(M)=\E\int_0^1\sqrt{a_t}\,dt .
\]
Jumps and singular continuous quadratic variation do not enter $A(M)$.

Our first main results are:

\begin{theorem}[Coding formula]\label{thm:coding}
For every martingale $M$ we have
\[
 \lim_{R\to\infty}\sqrt R\,D_M(R)=\frac{\sqrt2}{\pi}\,A(M).
\]
\end{theorem}

For a standard Brownian motion $B$ we have $A(B)=1$. Hence, by
Theorem~\ref{thm:coding}, $A(M)$ is the asymptotic ratio of the optimal errors for $M$ and for Brownian motion at the
same budget:
\[
 \frac{D_M(R)}{D_B(R)}\to A(M)\qquad\text{as }R\to\infty.
\]

\begin{theorem}[The Bass martingale is hardest to code]\label{thm:smb}
\begin{itemize}
 \item[(a)] Let $\mu\preceq_c\nu$ and let $M$ be a martingale from $\mu$ to $\nu$. Then $A(M)\le\MT(\mu,\nu)$ and
 \[
  \lim_{R\to\infty}\sqrt R\,D_M(R)\ \le\ \frac{\sqrt2}{\pi}\,\MT(\mu,\nu).
 \]
 Equality in either bound holds if and only if $M$ is the Bass martingale from $\mu$ to $\nu$.
 \item[(b)] Let $M_0=0$ and $\E M_1^2\le V$. Then
 \[
  \lim_{R\to\infty}\sqrt R\,D_M(R)\ \le\ \frac{\sqrt{2V}}{\pi},
 \]
 with equality if and only if $M=\sqrt V\,B$ for some standard Brownian motion $B$.
\end{itemize}
\end{theorem}

Loosely speaking, part (a) asserts that among martingales with prescribed initial and terminal law, the Bass martingale
plays the role which the Gaussian distribution plays among probability measures with prescribed variance: it is the
object which is hardest to describe. Part (b) is the corresponding statement under a variance budget: among all
martingales $M$ with $M_0=0$ and $\E M_1^2\le V$, the scaled Brownian motion $\sqrt V\,B$ is hardest to describe.

\begin{remark}[Heuristics]\label{rem:heur}
We briefly explain the heuristics behind Theorems~\ref{thm:coding} and~\ref{thm:smb}. By \cite{LP}, a
Brownian motion $B$ coded with a budget of $R$ nats has squared error
\[
 D_B(R)^2\ \approx\ \frac2{\pi^2R}\qquad\text{for large }R.
\]
Locally, a martingale $dM_t=\sigma_t\,dB_t$ with $\sigma_t>0$ behaves like a Brownian motion scaled by the factor
$\sigma_t$. On a short interval $[t,t+\ell]$, if we spend $r_t\ell$ nats, the squared
$L^2$-error is about
\[
 \sigma_t^2\ell^2\,D_B(r_t\ell)^2\ \approx\ \sigma_t^2\ell^2\,\frac2{\pi^2r_t\ell}\ =\ \frac2{\pi^2}\,\frac{\sigma_t^2}{r_t}\,\ell .
\]
Summing over the intervals and distributing the budget over time and over the different realizations of the
martingale, we are led to
\begin{equation}\label{eq:heur-min}
 D_M(R)^2\ \approx\ \frac2{\pi^2}\inf\Bigl\{\E\dint_0^1\frac{\sigma_t^2}{r_t}\,dt:\ r_t>0,\ \E\int_0^1r_t\,dt=R\Bigr\}.
\end{equation}
By the Cauchy--Schwarz inequality,
\[
 A(M)^2=\Bigl(\E\dint_0^1\frac{\sigma_t}{\sqrt{r_t}}\sqrt{r_t}\,dt\Bigr)^2
 \le\E\dint_0^1\frac{\sigma_t^2}{r_t}\,dt\cdot\E\int_0^1r_t\,dt=R\,\E\dint_0^1\frac{\sigma_t^2}{r_t}\,dt,
\]
with equality if and only if $r_t=R\sigma_t/A(M)$, i.e.\ one should spend twice as many nats where the volatility is
twice as large. Hence the infimum in \eqref{eq:heur-min} equals $A(M)^2/R$, and thus
\[
 \sqrt R\,D_M(R)\ \approx\ \frac{\sqrt2}{\pi}\,A(M),
\]
as in Theorem~\ref{thm:coding}. This directly suggests the characterization of the Bass martingale in
Theorem~\ref{thm:smb}(a). To motivate Theorem~\ref{thm:smb}(b), note that by the Cauchy--Schwarz inequality, for
$M_0=0$ and $\E M_1^2\le V$, we have $A(M)^2\le\E\int_0^1\sigma_t^2\,dt=\E M_1^2\le V$, with equality if and only if
$\sigma\equiv\sqrt V$, just as the Gaussian distribution maximizes entropy for a given variance.
\end{remark}

\subsection{The most exciting game}\label{sec:heur}
Theorem~\ref{thm:smb} gives a second answer to a question of Aldous \cite{Aldous,AldousNotes}. Which game
is the most exciting one? A game between two players is described by its \emph{win martingale} $M$, the
conditional probability that the first player wins, given the course of the game up to time $t$. If
$x_0\in(0,1)$ is the initial probability that the first player wins, then $M$ is a martingale from
$\mu=\delta_{x_0}$ to the Bernoulli law $\nu=(1-x_0)\delta_0+x_0\delta_1$. Aldous calls a game exciting if $M$
is as random as possible, measured by the Shannon entropy of a discretization of $M$. In continuous time
this entropy is infinite and has to be renormalized, and different renormalizations select different martingales. In \cite{Exciting} the authors show that
discretizing first in space and then in time, and maximizing entropy on each discretization, corresponds in the limit
to \emph{minimizing} Gantert's specific relative entropy $h_G$ of Section~\ref{sec:specific} below. Among continuous win
martingales this singles out the \emph{Aldous martingale}, given by
\[
 dM_t=\frac{\sin(\pi M_t)}{\pi\sqrt{1-t}}\,dB_t,\qquad M_0=x_0,
\]
where $B$ is a standard Brownian motion.

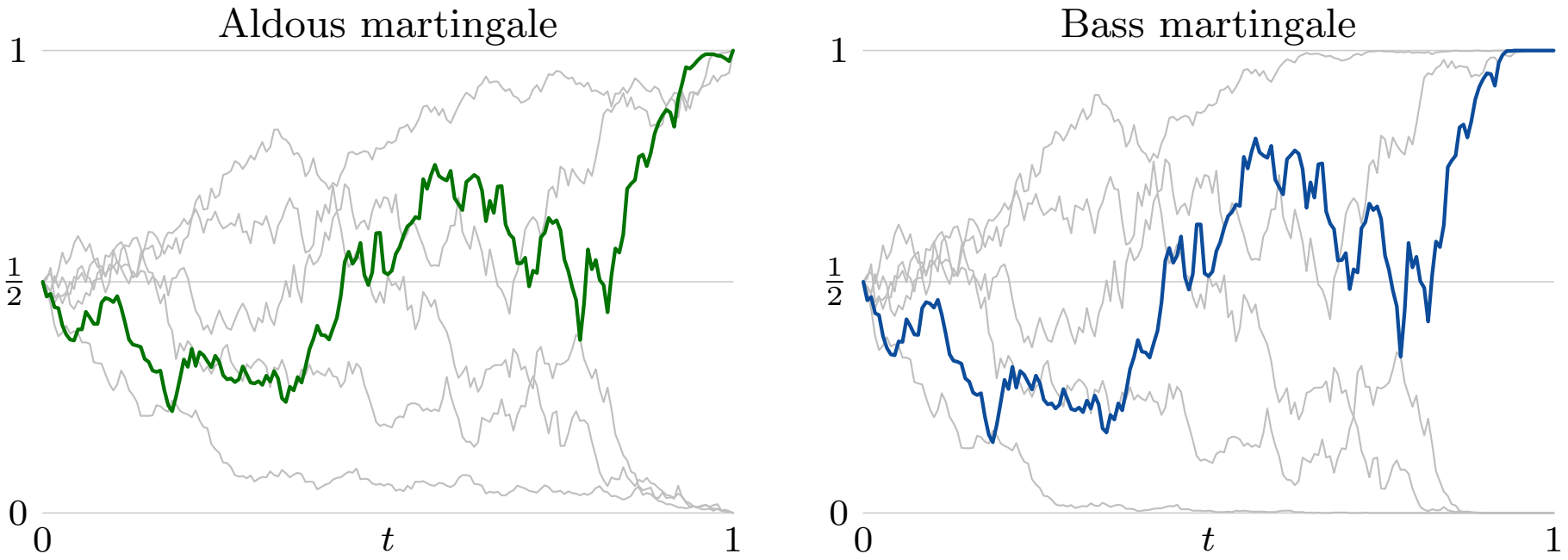
\begin{figure}[ht]
\centering
\begin{tikzpicture}[x=1cm,y=1cm,line join=round,line cap=round,
                     faint/.style={black!25,line width=0.4pt}]
 \foreach \shiftx/\gamename in {0/Aldous,6.3/Bass}{
  \begin{scope}[xshift=\shiftx cm]
   \node[font=\footnotesize,anchor=south,inner sep=1pt] at (2.65,3.55) {\gamename\ martingale};
   \foreach \yy/\val in {0/0,1.775/{\frac12},3.55/1}{
    \draw[black!20,line width=0.3pt] (0,\yy) -- (5.3,\yy);
    \node[font=\scriptsize,anchor=east,inner sep=3pt] at (0,\yy) {$\val$};
   }
   \foreach \xx/\val in {0/0,5.3/1}
    \node[font=\scriptsize,anchor=north,inner sep=3pt] at (\xx,0) {$\val$};
   \node[font=\scriptsize,anchor=north,inner sep=3pt] at (2.65,0) {$t$};
  \end{scope}}
 \begin{scope}[xshift=0cm,x=5.3cm/176,y=3.55cm/1000,
               prominent/.style={green!45!black,line width=0.8pt}]
  \draw[faint] plot coordinates {
   (0,500) (1,491) (2,480) (3,513) (4,487) (5,510) (6,494) (7,451) (8,441) (9,459)
   (10,452) (11,476) (12,470) (13,502) (14,506) (15,507) (16,477) (17,498) (18,567) (19,579)
   (20,586) (21,571) (22,538) (23,509) (24,515) (25,548) (26,574) (27,608) (28,607) (29,597)
   (30,580) (31,560) (32,579) (33,571) (34,595) (35,561) (36,591) (37,598) (38,637) (39,673)
   (40,687) (41,656) (42,658) (43,702) (44,681) (45,688) (46,731) (47,734) (48,740) (49,761)
   (50,756) (51,744) (52,756) (53,773) (54,764) (55,785) (56,802) (57,781) (58,791) (59,829)
   (60,829) (61,811) (62,807) (63,797) (64,775) (65,779) (66,765) (67,728) (68,740) (69,767)
   (70,732) (71,720) (72,714) (73,700) (74,714) (75,707) (76,732) (77,748) (78,779) (79,781)
   (80,775) (81,779) (82,783) (83,780) (84,764) (85,789) (86,787) (87,790) (88,803) (89,800)
   (90,805) (91,832) (92,834) (93,840) (94,824) (95,837) (96,854) (97,879) (98,881) (99,867)
   (100,878) (101,860) (102,874) (103,851) (104,843) (105,862) (106,880) (107,896) (108,909) (109,903)
   (110,895) (111,921) (112,929) (113,944) (114,930) (115,933) (116,933) (117,921) (118,912) (119,917)
   (120,902) (121,898) (122,887) (123,891) (124,896) (125,916) (126,925) (127,911) (128,930) (129,949)
   (130,947) (131,956) (132,954) (133,945) (134,939) (135,942) (136,927) (137,930) (138,922) (139,931)
   (140,912) (141,914) (142,909) (143,904) (144,912) (145,879) (146,907) (147,907) (148,920) (149,908)
   (150,922) (151,940) (152,933) (153,923) (154,914) (155,911) (156,922) (157,917) (158,895) (159,880)
   (160,893) (161,909) (162,906) (163,902) (164,870) (165,909) (166,910) (167,904) (168,921) (169,924)
   (170,928) (171,946) (172,933) (173,945) (174,947) (175,952) (176,1000)};
  \draw[faint] plot coordinates {
   (0,500) (1,485) (2,452) (3,406) (4,382) (5,390) (6,405) (7,388) (8,393) (9,389)
   (10,369) (11,369) (12,366) (13,326) (14,324) (15,323) (16,300) (17,279) (18,265) (19,278)
   (20,308) (21,293) (22,266) (23,255) (24,240) (25,210) (26,210) (27,210) (28,211) (29,233)
   (30,231) (31,223) (32,219) (33,243) (34,235) (35,221) (36,216) (37,213) (38,207) (39,222)
   (40,200) (41,186) (42,183) (43,149) (44,138) (45,130) (46,109) (47,108) (48,99) (49,82)
   (50,79) (51,80) (52,75) (53,81) (54,68) (55,74) (56,78) (57,77) (58,90) (59,82)
   (60,79) (61,93) (62,86) (63,77) (64,83) (65,87) (66,84) (67,67) (68,68) (69,67)
   (70,51) (71,56) (72,61) (73,64) (74,72) (75,76) (76,77) (77,84) (78,89) (79,87)
   (80,96) (81,73) (82,74) (83,73) (84,64) (85,61) (86,63) (87,59) (88,63) (89,60)
   (90,48) (91,51) (92,47) (93,59) (94,52) (95,68) (96,67) (97,69) (98,64) (99,60)
   (100,59) (101,65) (102,64) (103,59) (104,56) (105,61) (106,75) (107,82) (108,82) (109,80)
   (110,63) (111,62) (112,59) (113,42) (114,46) (115,44) (116,46) (117,38) (118,38) (119,45)
   (120,49) (121,59) (122,56) (123,53) (124,48) (125,46) (126,44) (127,52) (128,60) (129,56)
   (130,46) (131,46) (132,48) (133,41) (134,47) (135,43) (136,42) (137,38) (138,42) (139,39)
   (140,44) (141,54) (142,58) (143,47) (144,45) (145,36) (146,37) (147,33) (148,29) (149,32)
   (150,37) (151,51) (152,58) (153,49) (154,52) (155,55) (156,34) (157,32) (158,44) (159,32)
   (160,34) (161,31) (162,59) (163,34) (164,25) (165,21) (166,14) (167,11) (168,14) (169,18)
   (170,13) (171,17) (172,19) (173,6) (174,2) (175,3) (176,0)};
  \draw[faint] plot coordinates {
   (0,500) (1,512) (2,517) (3,497) (4,524) (5,563) (6,539) (7,552) (8,583) (9,599)
   (10,583) (11,566) (12,582) (13,550) (14,532) (15,534) (16,511) (17,537) (18,534) (19,517)
   (20,569) (21,579) (22,576) (23,593) (24,596) (25,572) (26,541) (27,521) (28,519) (29,483)
   (30,453) (31,473) (32,411) (33,394) (34,333) (35,367) (36,351) (37,372) (38,361) (39,335)
   (40,324) (41,306) (42,317) (43,301) (44,319) (45,324) (46,355) (47,364) (48,327) (49,313)
   (50,302) (51,285) (52,322) (53,313) (54,325) (55,333) (56,327) (57,317) (58,272) (59,315)
   (60,310) (61,331) (62,308) (63,267) (64,267) (65,280) (66,311) (67,299) (68,321) (69,299)
   (70,307) (71,301) (72,297) (73,313) (74,296) (75,294) (76,272) (77,285) (78,327) (79,301)
   (80,323) (81,314) (82,277) (83,253) (84,227) (85,197) (86,188) (87,192) (88,188) (89,185)
   (90,204) (91,209) (92,207) (93,233) (94,237) (95,237) (96,233) (97,221) (98,226) (99,220)
   (100,224) (101,220) (102,248) (103,294) (104,254) (105,226) (106,204) (107,165) (108,154) (109,154)
   (110,143) (111,153) (112,206) (113,201) (114,197) (115,216) (116,214) (117,246) (118,210) (119,213)
   (120,178) (121,212) (122,232) (123,230) (124,274) (125,296) (126,275) (127,229) (128,209) (129,172)
   (130,215) (131,220) (132,145) (133,145) (134,172) (135,205) (136,220) (137,199) (138,201) (139,192)
   (140,154) (141,123) (142,88) (143,71) (144,58) (145,77) (146,73) (147,73) (148,99) (149,78)
   (150,68) (151,58) (152,72) (153,67) (154,76) (155,65) (156,62) (157,54) (158,47) (159,39)
   (160,37) (161,33) (162,42) (163,36) (164,22) (165,14) (166,14) (167,13) (168,8) (169,8)
   (170,9) (171,5) (172,9) (173,5) (174,7) (175,4) (176,0)};
  \draw[faint] plot coordinates {
   (0,500) (1,505) (2,530) (3,465) (4,475) (5,453) (6,473) (7,473) (8,511) (9,506)
   (10,519) (11,499) (12,535) (13,545) (14,551) (15,506) (16,557) (17,554) (18,569) (19,542)
   (20,531) (21,538) (22,535) (23,511) (24,515) (25,562) (26,571) (27,572) (28,579) (29,549)
   (30,557) (31,591) (32,607) (33,605) (34,613) (35,621) (36,636) (37,624) (38,639) (39,657)
   (40,638) (41,606) (42,635) (43,634) (44,652) (45,629) (46,615) (47,620) (48,627) (49,621)
   (50,647) (51,607) (52,609) (53,583) (54,631) (55,628) (56,623) (57,642) (58,614) (59,583)
   (60,621) (61,637) (62,662) (63,681) (64,660) (65,658) (66,602) (67,563) (68,567) (69,580)
   (70,653) (71,630) (72,667) (73,648) (74,707) (75,653) (76,657) (77,711) (78,702) (79,649)
   (80,614) (81,627) (82,633) (83,613) (84,652) (85,678) (86,660) (87,683) (88,680) (89,650)
   (90,689) (91,617) (92,590) (93,605) (94,633) (95,623) (96,599) (97,578) (98,550) (99,534)
   (100,536) (101,534) (102,575) (103,588) (104,621) (105,622) (106,682) (107,608) (108,588) (109,571)
   (110,620) (111,594) (112,564) (113,514) (114,570) (115,530) (116,491) (117,482) (118,462) (119,431)
   (120,501) (121,522) (122,558) (123,613) (124,629) (125,640) (126,630) (127,596) (128,629) (129,697)
   (130,706) (131,682) (132,749) (133,742) (134,708) (135,744) (136,730) (137,719) (138,712) (139,744)
   (140,729) (141,767) (142,812) (143,863) (144,873) (145,867) (146,883) (147,889) (148,908) (149,879)
   (150,899) (151,873) (152,879) (153,874) (154,869) (155,836) (156,840) (157,834) (158,841) (159,881)
   (160,896) (161,892) (162,855) (163,911) (164,890) (165,874) (166,907) (167,908) (168,921) (169,944)
   (170,982) (171,992) (172,991) (173,995) (174,995) (175,997) (176,1000)};
  \draw[faint] plot coordinates {
   (0,500) (1,492) (2,479) (3,454) (4,470) (5,469) (6,477) (7,500) (8,484) (9,527)
   (10,534) (11,512) (12,507) (13,483) (14,519) (15,526) (16,516) (17,528) (18,531) (19,545)
   (20,529) (21,511) (22,496) (23,523) (24,510) (25,524) (26,521) (27,495) (28,512) (29,503)
   (30,486) (31,513) (32,470) (33,507) (34,509) (35,526) (36,530) (37,508) (38,471) (39,437)
   (40,424) (41,396) (42,406) (43,387) (44,415) (45,438) (46,417) (47,400) (48,396) (49,418)
   (50,438) (51,453) (52,437) (53,411) (54,393) (55,422) (56,412) (57,455) (58,423) (59,406)
   (60,445) (61,464) (62,502) (63,467) (64,536) (65,485) (66,455) (67,532) (68,559) (69,537)
   (70,544) (71,560) (72,607) (73,590) (74,638) (75,652) (76,616) (77,563) (78,532) (79,544)
   (80,565) (81,546) (82,514) (83,507) (84,474) (85,455) (86,478) (87,454) (88,513) (89,492)
   (90,497) (91,482) (92,511) (93,439) (94,449) (95,397) (96,420) (97,478) (98,465) (99,446)
   (100,461) (101,421) (102,407) (103,392) (104,363) (105,318) (106,292) (107,303) (108,317) (109,272)
   (110,292) (111,262) (112,277) (113,310) (114,312) (115,319) (116,320) (117,320) (118,331) (119,294)
   (120,355) (121,343) (122,310) (123,317) (124,286) (125,269) (126,348) (127,359) (128,323) (129,323)
   (130,291) (131,323) (132,321) (133,325) (134,332) (135,355) (136,386) (137,377) (138,333) (139,312)
   (140,291) (141,311) (142,267) (143,240) (144,271) (145,225) (146,170) (147,149) (148,125) (149,114)
   (150,89) (151,85) (152,55) (153,39) (154,43) (155,41) (156,33) (157,26) (158,24) (159,19)
   (160,19) (161,16) (162,12) (163,12) (164,10) (165,12) (166,14) (167,13) (168,16) (169,17)
   (170,13) (171,9) (172,9) (173,5) (174,4) (175,3) (176,0)};
  \draw[prominent] plot coordinates {
   (0,500) (1,468) (2,474) (3,445) (4,443) (5,406) (6,386) (7,375) (8,373) (9,397)
   (10,397) (11,435) (12,423) (13,409) (14,409) (15,455) (16,465) (17,462) (18,456) (19,469)
   (20,444) (21,411) (22,375) (23,364) (24,362) (25,359) (26,333) (27,327) (28,308) (29,305)
   (30,308) (31,266) (32,233) (33,220) (34,252) (35,291) (36,332) (37,316) (38,355) (39,318)
   (40,348) (41,341) (42,328) (43,315) (44,340) (45,327) (46,298) (47,289) (48,291) (49,283)
   (50,289) (51,317) (52,300) (53,282) (54,280) (55,285) (56,277) (57,297) (58,284) (59,307)
   (60,291) (61,248) (62,240) (63,273) (64,265) (65,294) (66,282) (67,316) (68,354) (69,376)
   (70,405) (71,385) (72,384) (73,375) (74,399) (75,422) (76,470) (77,543) (78,565) (79,539)
   (80,552) (81,584) (82,515) (83,493) (84,520) (85,605) (86,606) (87,521) (88,516) (89,524)
   (90,560) (91,575) (92,600) (93,620) (94,627) (95,640) (96,637) (97,722) (98,701) (99,731)
   (100,753) (101,729) (102,723) (103,719) (104,740) (105,681) (106,668) (107,655) (108,716) (109,723)
   (110,731) (111,725) (112,697) (113,631) (114,675) (115,649) (116,706) (117,707) (118,624) (119,603)
   (120,594) (121,540) (122,540) (123,552) (124,490) (125,524) (126,519) (127,596) (128,606) (129,638)
   (130,627) (131,633) (132,611) (133,548) (134,523) (135,488) (136,460) (137,374) (138,452) (139,570)
   (140,527) (141,547) (142,504) (143,493) (144,434) (145,514) (146,572) (147,563) (148,602) (149,701)
   (150,712) (151,720) (152,770) (153,775) (154,750) (155,778) (156,820) (157,844) (158,860) (159,872)
   (160,866) (161,835) (162,896) (163,928) (164,964) (165,961) (166,969) (167,979) (168,987) (169,992)
   (170,992) (171,992) (172,989) (173,988) (174,983) (175,977) (176,1000)};
 \end{scope}
 \begin{scope}[xshift=6.3cm,x=5.3cm/176,y=3.55cm/1000,
               prominent/.style={color={rgb,255:red,12;green,76;blue,155},line width=0.8pt}]
  \draw[faint] plot coordinates {
   (0,500) (1,489) (2,475) (3,517) (4,484) (5,512) (6,492) (7,439) (8,426) (9,449)
   (10,440) (11,470) (12,462) (13,503) (14,508) (15,509) (16,472) (17,497) (18,584) (19,599)
   (20,608) (21,588) (22,547) (23,512) (24,518) (25,560) (26,593) (27,636) (28,634) (29,621)
   (30,600) (31,575) (32,599) (33,589) (34,619) (35,577) (36,615) (37,623) (38,672) (39,717)
   (40,734) (41,695) (42,698) (43,753) (44,727) (45,736) (46,789) (47,793) (48,799) (49,825)
   (50,819) (51,805) (52,820) (53,840) (54,830) (55,854) (56,874) (57,851) (58,862) (59,904)
   (60,904) (61,885) (62,881) (63,871) (64,846) (65,851) (66,835) (67,792) (68,806) (69,839)
   (70,798) (71,783) (72,776) (73,759) (74,777) (75,768) (76,799) (77,817) (78,854) (79,857)
   (80,849) (81,855) (82,859) (83,856) (84,838) (85,867) (86,865) (87,869) (88,883) (89,881)
   (90,886) (91,914) (92,916) (93,923) (94,908) (95,921) (96,937) (97,958) (98,960) (99,950)
   (100,959) (101,945) (102,956) (103,939) (104,932) (105,948) (106,963) (107,973) (108,981) (109,978)
   (110,974) (111,987) (112,991) (113,995) (114,992) (115,993) (116,993) (117,990) (118,987) (119,989)
   (120,984) (121,982) (122,978) (123,980) (124,983) (125,990) (126,993) (127,990) (128,995) (129,998)
   (130,998) (131,999) (132,999) (133,998) (134,998) (135,998) (136,996) (137,997) (138,996) (139,998)
   (140,995) (141,996) (142,996) (143,995) (144,997) (145,992) (146,996) (147,997) (148,998) (149,998)
   (150,999) (151,1000) (152,999) (153,999) (154,999) (155,999) (156,1000) (157,1000) (158,999) (159,999)
   (160,999) (161,1000) (162,1000) (163,1000) (164,1000) (165,1000) (166,1000) (167,1000) (168,1000) (169,1000)
   (170,1000) (171,1000) (172,1000) (173,1000) (174,1000) (175,1000) (176,1000)};
  \draw[faint] plot coordinates {
   (0,500) (1,481) (2,440) (3,383) (4,352) (5,362) (6,380) (7,360) (8,365) (9,361)
   (10,336) (11,336) (12,332) (13,283) (14,280) (15,278) (16,249) (17,224) (18,207) (19,223)
   (20,259) (21,241) (22,208) (23,194) (24,176) (25,141) (26,140) (27,140) (28,141) (29,167)
   (30,164) (31,154) (32,150) (33,178) (34,168) (35,151) (36,145) (37,141) (38,135) (39,151)
   (40,127) (41,111) (42,107) (43,73) (44,62) (45,54) (46,37) (47,36) (48,29) (49,19)
   (50,16) (51,17) (52,14) (53,17) (54,11) (55,13) (56,15) (57,14) (58,21) (59,16)
   (60,15) (61,22) (62,18) (63,13) (64,16) (65,18) (66,16) (67,9) (68,9) (69,8)
   (70,4) (71,5) (72,6) (73,7) (74,9) (75,10) (76,10) (77,13) (78,15) (79,14)
   (80,18) (81,8) (82,8) (83,8) (84,5) (85,5) (86,5) (87,4) (88,5) (89,4)
   (90,2) (91,2) (92,2) (93,3) (94,2) (95,5) (96,4) (97,5) (98,4) (99,3)
   (100,3) (101,3) (102,3) (103,2) (104,2) (105,2) (106,4) (107,5) (108,5) (109,5)
   (110,2) (111,2) (112,2) (113,0) (114,1) (115,0) (116,1) (117,0) (118,0) (119,0)
   (120,1) (121,1) (122,1) (123,1) (124,0) (125,0) (126,0) (127,0) (128,1) (129,0)
   (130,0) (131,0) (132,0) (133,0) (134,0) (135,0) (136,0) (137,0) (138,0) (139,0)
   (140,0) (141,0) (142,0) (143,0) (144,0) (145,0) (146,0) (147,0) (148,0) (149,0)
   (150,0) (151,0) (152,0) (153,0) (154,0) (155,0) (156,0) (157,0) (158,0) (159,0)
   (160,0) (161,0) (162,0) (163,0) (164,0) (165,0) (166,0) (167,0) (168,0) (169,0)
   (170,0) (171,0) (172,0) (173,0) (174,0) (175,0) (176,0)};
  \draw[faint] plot coordinates {
   (0,500) (1,515) (2,521) (3,496) (4,529) (5,579) (6,549) (7,565) (8,603) (9,624)
   (10,604) (11,582) (12,603) (13,562) (14,541) (15,542) (16,513) (17,546) (18,543) (19,522)
   (20,586) (21,599) (22,595) (23,617) (24,620) (25,590) (26,551) (27,526) (28,524) (29,479)
   (30,442) (31,466) (32,389) (33,367) (34,291) (35,334) (36,314) (37,340) (38,325) (39,293)
   (40,280) (41,257) (42,270) (43,251) (44,273) (45,280) (46,318) (47,329) (48,282) (49,265)
   (50,252) (51,230) (52,276) (53,265) (54,280) (55,289) (56,282) (57,269) (58,215) (59,267)
   (60,261) (61,286) (62,258) (63,207) (64,207) (65,223) (66,261) (67,247) (68,272) (69,245)
   (70,255) (71,247) (72,243) (73,262) (74,242) (75,239) (76,212) (77,228) (78,279) (79,247)
   (80,273) (81,262) (82,217) (83,188) (84,157) (85,123) (86,113) (87,116) (88,112) (89,108)
   (90,128) (91,133) (92,131) (93,160) (94,165) (95,164) (96,159) (97,145) (98,151) (99,143)
   (100,147) (101,142) (102,173) (103,226) (104,179) (105,147) (106,123) (107,83) (108,72) (109,71)
   (110,60) (111,69) (112,120) (113,114) (114,109) (115,128) (116,125) (117,159) (118,120) (119,123)
   (120,87) (121,120) (122,140) (123,138) (124,183) (125,208) (126,184) (127,134) (128,113) (129,77)
   (130,117) (131,120) (132,53) (133,52) (134,73) (135,101) (136,114) (137,93) (138,94) (139,85)
   (140,53) (141,32) (142,13) (143,7) (144,4) (145,8) (146,6) (147,6) (148,13) (149,6)
   (150,4) (151,2) (152,4) (153,3) (154,3) (155,2) (156,1) (157,1) (158,0) (159,0)
   (160,0) (161,0) (162,0) (163,0) (164,0) (165,0) (166,0) (167,0) (168,0) (169,0)
   (170,0) (171,0) (172,0) (173,0) (174,0) (175,0) (176,0)};
  \draw[faint] plot coordinates {
   (0,500) (1,507) (2,538) (3,456) (4,469) (5,441) (6,466) (7,466) (8,513) (9,508)
   (10,524) (11,499) (12,544) (13,557) (14,565) (15,508) (16,571) (17,568) (18,587) (19,553)
   (20,539) (21,548) (22,544) (23,514) (24,519) (25,578) (26,589) (27,590) (28,599) (29,562)
   (30,571) (31,614) (32,634) (33,632) (34,641) (35,652) (36,670) (37,656) (38,674) (39,697)
   (40,673) (41,633) (42,670) (43,668) (44,690) (45,662) (46,644) (47,651) (48,659) (49,653)
   (50,685) (51,635) (52,638) (53,605) (54,665) (55,661) (56,655) (57,679) (58,644) (59,605)
   (60,653) (61,672) (62,704) (63,727) (64,701) (65,699) (66,630) (67,580) (68,585) (69,601)
   (70,693) (71,664) (72,711) (73,687) (74,760) (75,694) (76,699) (77,765) (78,755) (79,689)
   (80,646) (81,662) (82,669) (83,644) (84,693) (85,725) (86,703) (87,731) (88,728) (89,692)
   (90,740) (91,651) (92,616) (93,636) (94,670) (95,659) (96,628) (97,602) (98,567) (99,547)
   (100,550) (101,547) (102,599) (103,614) (104,656) (105,657) (106,731) (107,641) (108,615) (109,594)
   (110,656) (111,623) (112,586) (113,523) (114,594) (115,543) (116,494) (117,483) (118,458) (119,419)
   (120,507) (121,533) (122,579) (123,647) (124,668) (125,681) (126,669) (127,626) (128,668) (129,752)
   (130,763) (131,735) (132,816) (133,808) (134,768) (135,812) (136,795) (137,783) (138,775) (139,814)
   (140,797) (141,841) (142,892) (143,942) (144,951) (145,948) (146,962) (147,967) (148,980) (149,963)
   (150,977) (151,962) (152,967) (153,965) (154,964) (155,943) (156,948) (157,945) (158,953) (159,977)
   (160,985) (161,985) (162,972) (163,993) (164,989) (165,987) (166,995) (167,997) (168,998) (169,1000)
   (170,1000) (171,1000) (172,1000) (173,1000) (174,1000) (175,1000) (176,1000)};
  \draw[faint] plot coordinates {
   (0,500) (1,490) (2,473) (3,443) (4,463) (5,461) (6,472) (7,500) (8,479) (9,534)
   (10,543) (11,515) (12,508) (13,479) (14,524) (15,533) (16,520) (17,535) (18,539) (19,556)
   (20,537) (21,514) (22,495) (23,529) (24,512) (25,531) (26,527) (27,494) (28,515) (29,503)
   (30,482) (31,517) (32,462) (33,508) (34,512) (35,532) (36,538) (37,510) (38,463) (39,421)
   (40,405) (41,369) (42,382) (43,358) (44,393) (45,422) (46,396) (47,374) (48,370) (49,398)
   (50,422) (51,442) (52,421) (53,389) (54,366) (55,402) (56,390) (57,443) (58,404) (59,382)
   (60,431) (61,454) (62,503) (63,458) (64,545) (65,480) (66,443) (67,540) (68,573) (69,546)
   (70,555) (71,575) (72,634) (73,613) (74,673) (75,691) (76,646) (77,579) (78,540) (79,555)
   (80,581) (81,557) (82,517) (83,509) (84,467) (85,444) (86,473) (87,442) (88,516) (89,490)
   (90,497) (91,477) (92,514) (93,423) (94,437) (95,371) (96,400) (97,472) (98,456) (99,433)
   (100,451) (101,401) (102,383) (103,364) (104,328) (105,272) (106,239) (107,253) (108,270) (109,214)
   (110,239) (111,202) (112,220) (113,260) (114,263) (115,271) (116,271) (117,272) (118,285) (119,240)
   (120,314) (121,300) (122,259) (123,266) (124,229) (125,207) (126,304) (127,318) (128,273) (129,273)
   (130,233) (131,272) (132,269) (133,274) (134,282) (135,310) (136,348) (137,337) (138,282) (139,256)
   (140,230) (141,254) (142,200) (143,168) (144,204) (145,150) (146,90) (147,68) (148,46) (149,37)
   (150,19) (151,16) (152,5) (153,1) (154,2) (155,1) (156,1) (157,0) (158,0) (159,0)
   (160,0) (161,0) (162,0) (163,0) (164,0) (165,0) (166,0) (167,0) (168,0) (169,0)
   (170,0) (171,0) (172,0) (173,0) (174,0) (175,0) (176,0)};
  \draw[prominent] plot coordinates {
   (0,500) (1,460) (2,467) (3,432) (4,428) (5,383) (6,357) (7,343) (8,341) (9,371)
   (10,370) (11,419) (12,404) (13,386) (14,385) (15,443) (16,456) (17,453) (18,444) (19,461)
   (20,429) (21,388) (22,343) (23,329) (24,327) (25,323) (26,291) (27,284) (28,260) (29,255)
   (30,259) (31,208) (32,169) (33,153) (34,190) (35,238) (36,288) (37,268) (38,316) (39,271)
   (40,307) (41,299) (42,283) (43,267) (44,297) (45,281) (46,245) (47,235) (48,237) (49,226)
   (50,234) (51,268) (52,247) (53,225) (54,222) (55,228) (56,218) (57,243) (58,226) (59,254)
   (60,235) (61,183) (62,174) (63,212) (64,202) (65,237) (66,222) (67,263) (68,311) (69,337)
   (70,374) (71,349) (72,347) (73,336) (74,366) (75,394) (76,454) (77,546) (78,573) (79,541)
   (80,557) (81,598) (82,510) (83,483) (84,517) (85,624) (86,624) (87,518) (88,512) (89,522)
   (90,566) (91,586) (92,617) (93,642) (94,651) (95,667) (96,664) (97,770) (98,745) (99,782)
   (100,810) (101,780) (102,773) (103,768) (104,794) (105,721) (106,705) (107,689) (108,765) (109,774)
   (110,784) (111,777) (112,743) (113,660) (114,715) (115,682) (116,754) (117,756) (118,652) (119,626)
   (120,614) (121,546) (122,547) (123,562) (124,484) (125,527) (126,520) (127,616) (128,629) (129,669)
   (130,655) (131,663) (132,636) (133,557) (134,526) (135,481) (136,447) (137,338) (138,436) (139,584)
   (140,531) (141,554) (142,501) (143,487) (144,414) (145,513) (146,587) (147,575) (148,623) (149,748)
   (150,762) (151,773) (152,834) (153,840) (154,812) (155,847) (156,894) (157,921) (158,938) (159,951)
   (160,949) (161,924) (162,974) (163,991) (164,999) (165,999) (166,1000) (167,1000) (168,1000) (169,1000)
   (170,1000) (171,1000) (172,1000) (173,1000) (174,1000) (175,1000) (176,1000)};
 \end{scope}
\end{tikzpicture}
\caption{\footnotesize Six pairs of paths for a fair game.}
\label{fig:games}
\end{figure}

Here we allow any discretization $q(M)$ of the game whose Shannon entropy is at most $R$. The discretization is thus no longer a fixed grid in time and
space, but is adapted to the path and optimized for the error. Even with the
best such discretization we incur an error $D_M(R)$. Which game leaves us with the largest error as
$R\to\infty$? By Theorem~\ref{thm:smb}(a) the unique maximizer of the leading term is the Bass martingale.
Writing $\varphi$ and $\Phi$ for the density and the distribution function of the standard Gaussian law
$\gamma$, and $c=\Phi^{-1}(1-x_0)$, it is given by
\[
 M_t=\E\bigl[\mathbf 1_{\{B_1>c\}}\bigm|\mathcal F_t^B\bigr]
     =\Phi\Bigl(\frac{B_t-c}{\sqrt{1-t}}\Bigr),\quad t<1,\qquad
 M_1=\mathbf 1_{\{B_1>c\}} ,
\]
see \cite{BBLZhalf}. Since $\MT(\delta_{x_0},\nu)=\E[M_1B_1]$ for the Bass martingale, we obtain
\[
 \MT(\delta_{x_0},\nu)=\E\bigl[B_1\mathbf 1_{\{B_1>c\}}\bigr]=\varphi(c),\qquad
 \lim_{R\to\infty}\sqrt R\,D_M(R)=\frac{\sqrt2}{\pi}\,\varphi(c).
\]
For a fair game we have $x_0=\frac12$ and $c=0$. The optimal error for the Bass martingale is then
asymptotic to $1/\sqrt{\pi^3 R}$, and every other win martingale starting in $\frac12$ has a strictly
smaller leading coefficient. Moreover, $M_{1/2}=\Phi(\sqrt2\,B_{1/2})$ is uniformly distributed
on $(0,1)$, so that the Bass martingale satisfies Aldous' halftime principle exactly, see
\cite{BBLZhalf}. Thus the Aldous martingale and the Bass martingale are the most exciting games for two different
measures of randomness, the renormalized entropy per time step and the coding complexity.
Figure~\ref{fig:games} compares the two games driven by the same Brownian motion.

\subsection{Specific relative entropies}\label{sec:specific}
A familiar feature of, e.g., the Gibbs--Jaynes maximum entropy principle~\cite{Jaynes} (see also \cite[Chapter~12]{CT} or the survey \cite{NutzEOT}) is:
\begin{list}{}{\setlength{\leftmargin}{1em}\setlength{\rightmargin}{1em}\setlength{\topsep}{3pt}}
\item[]\emph{under prescribed moment equalities, relative entropy with respect to the maximizing distribution
measures the entropy deficit.}\hfill(P)
\end{list}
Indeed, whenever the logarithm of the maximizing
density is a linear combination of the prescribed moment functions and a constant, its
expectation is the same under every admissible law, see \cite[Section~12.1, p.~410]{CT}.

For instance, among centered distributions of variance one, the standard Gaussian law $\gamma$
maximizes differential entropy. Let $G\sim\gamma$ and let $X$ have a centered law $\rho$
of variance one, with density $p$ and finite differential entropy $\mathrm h(X)=-\int p\log p$.
Writing $H(\cdot\mid\cdot)$ for relative entropy, we have
\begin{align}
 H(\rho\mid\gamma)=\mathrm h(G)-\mathrm h(X).\label{eq:gaussian-deficit}
\end{align}
The reason is that the logarithm of the Gaussian density $\varphi$ is quadratic, so that
$\E\log\varphi(X)=\E\log\varphi(G)$.

Now Dereich's coding formula \eqref{eq:dereich-thm}, extended in Theorem~\ref{thm:coding},
suggests that the mean volatility $A(M)$ plays the role of entropy for martingale paths.
Moreover, among martingales satisfying $\E(M_1-M_0)^2=1$, standard Brownian motion $B$
maximizes precisely this quantity. Write $Q$ for the law of $M$ and $\mathbb W$ for Wiener
measure with the same initial law. The above principle (P) suggests that there exists a (specific)
relative entropy satisfying
\begin{align}
 h_D(Q\mid\mathbb W)\overset{?}{=}A(B)-A(M).\label{eq:hd-question}
\end{align}
Indeed, we shall construct such a specific relative entropy by modifying the construction of Gantert \cite{Gantert}.
The idea is to observe the values
of the martingale on a time grid with a small Gaussian error.

\medskip

\emph{Gantert's specific relative entropy.}
Write $V=\E(M_1-M_0)^2$. We no longer assume that $V=1$.
We first assume that $M$ is continuous with $[M]_t=\int_0^ta_s\,ds$.
We write $\mu$ and $\nu$ for its initial and terminal law and let $W$ be a Brownian motion with
initial law $\mu$. On the grid of mesh $1/n$ we record the initial value and the increments of a path.\footnote{We could equally well record the
values $(M_{i/n})_{i=0}^n$: they are determined by the initial value and the increments, and vice versa, so that the relative
entropies are the same.} Denote by $Q_n$ the law of $\bigl(M_0,(M_{i/n}-M_{(i-1)/n})_{i=1}^n\bigr)$ and by $\mathbb W_n$ the
corresponding law for $W$.\footnote{The classical principle applies directly to these discretizations. Let $\Delta M$ and $\Delta W$ be the vectors of the
increments, and suppose that $V=1$. Then $\Delta W$ is independent of $W_0$, and the logarithm of its density at $y\in\R^n$ is a
constant minus $\frac n2|y|^2$. By orthogonality of martingale increments, $\E|\Delta M|^2=V=1=\E|\Delta W|^2$. Hence
$H(Q_n\mid\mathbb W_n)={\mathrm h(\Delta W\mid W_0)}-{\mathrm h(\Delta M\mid M_0)}$, with the conditional differential entropies given
the initial value, whenever these are finite.}
Following Gantert \cite{Gantert}, we set
\begin{align}
 h^\circ_G(Q\mid\mathbb W)=\liminf_{n\to\infty}\frac1nH(Q_n\mid\mathbb W_n).\label{eq:gantert-grid}
\end{align}%
Its integral version is given by
\begin{align}
 h_G(Q\mid\mathbb W)=\frac12\,\E\int_0^1(a_t-1-\log a_t)\,dt.\label{eq:gantert-integral}
\end{align}
We have $h_G\le h^\circ_G$ \cite{Gantert,Foellmer,BB,Cont}, with equality for sufficiently regular martingale diffusions
\cite{BU}. For continuous martingales starting at zero with absolutely continuous
quadratic variation, \cite[Theorem~1.2]{BB} identifies $h_G$ as the convex lower semicontinuous
envelope of $h^\circ_G$. The two notions can differ drastically. For instance, if $\nu$ is singular
w.r.t.\ $\mu*\gamma$, observing the terminal value alone gives infinite relative entropy, whereas
$h_G$ may be finite, see e.g.\ \cite{Exciting}.

\medskip

\emph{A specific relative entropy \`a la Dereich.} 
For $n\ge1$ let $Z_0,Z_1,\dots,Z_{n-1}$ be independent standard normal random variables, independent of $M$ and $W$, and
$Z_n=-Z_0$. We observe the increments with a small
error: for $\tau\ge0$ let
\begin{align}
 Y_n^\tau(M)=\bigl(M_{i/n}-M_{(i-1)/n}+\tau(Z_i-Z_{i-1})\bigr)_{i=1}^n.\label{eq:noisy-observations}
\end{align}
Here $\tau Z_i$ is the error at time $i/n$. We denote the laws of $(M_0,Y_n^\tau(M))$ and $(W_0,Y_n^\tau(W))$ by $Q_n^\tau$ and
$\mathbb W_n^\tau$; in particular, $Q_n^0=Q_n$ and $\mathbb W_n^0=\mathbb W_n$.

The convention $Z_n=-Z_0$ ensures that all increments receive the same weight in the relative entropy calculation
(Section~\ref{sec:noise}).

Since all increments have the same weight, \eqref{eq:gaussian-deficit} has an exact analogue: for $V=1$ and $M_0=W_0\in\R$ we have, for every $n$
and $\tau>0$,
\begin{align}
 H\bigl(Q_n^\tau\bigm|\mathbb W_n^\tau\bigr)=\mathrm h\bigl(Y_n^\tau(W)\bigr)-\mathrm h\bigl(Y_n^\tau(M)\bigr),\label{eq:noise-deficit}
\end{align}
see \eqref{eq:noise-exact} for general $V$ and random initial values.

How much noise we add matters. If the noise is of the order of a Brownian increment, we recover
Gantert's integral entropy by letting the proportionality constant tend to zero.
Indeed, by Theorem~\ref{thm:noise}(a),
\begin{align}
 \lim_{c\downarrow0}\lim_{n\to\infty}\frac1n
 H\bigl(Q_n^{c/\sqrt n}\bigm|\mathbb W_n^{c/\sqrt n}\bigr)=h_G(Q\mid\mathbb W).\label{eq:gantert-noise}
\end{align}
As noise can only decrease the relative entropy, this contains the inequality $h_G\le h^\circ_G$
(Appendix~\ref{app:gantert-bound}).
For the coding problem we take noise which still tends to zero but is large compared with a
Brownian increment.

\begin{definition}[Dereich entropy]\label{def:dereich}
\begin{align}
 h_D(Q\mid\mathbb W):=\lim_{n\to\infty}\frac{2\tau_n}{\sqrt n}
 H\bigl(Q_n^{\tau_n}\bigm|\mathbb W_n^{\tau_n}\bigr),\qquad \tau_n=n^{-1/4}.\label{eq:dereich-limit}
\end{align}
\end{definition}

By Theorem~\ref{thm:noise}(b) the limit in \eqref{eq:dereich-limit} exists and
\begin{align}
 h_D(Q\mid\mathbb W)=\frac12\,\E\int_0^1(\sqrt{a_t}-1)^2\,dt
 =\frac{V+1}{2}-A(M).\label{eq:dereich-identity}
\end{align}
The last equality follows by expanding the square and using $\E\int_0^1a_t\,dt=\E[M]_1=V$.
The limit in \eqref{eq:dereich-limit} is unchanged whenever $\sqrt n\,\tau_n\to\infty$
and $\tau_n/\sqrt n\to0$.  Since $(\sqrt a-1)^2\le a-1-\log a$, we obtain $h_D\le h_G\le h^\circ_G$.

If $d[M]$ has a nontrivial singular part $\eta$ w.r.t.\ $dt$ (which contains the squared jumps), then $\eta([0,1])$ has to be
added inside the expectation in \eqref{eq:dereich-identity}.

For $V=1$, \eqref{eq:dereich-identity} gives precisely \eqref{eq:hd-question}.
Together with Theorem~\ref{thm:coding} this yields
\begin{align}
 h_D(Q\mid\mathbb W)=1-A(M)=A(B)-A(M)
 =\lim_{R\to\infty}\frac{D_B(R)-D_M(R)}{D_B(R)}.\label{eq:dereich-deficit}
\end{align}

\medskip

\begin{figure}[ht]
\centering
\begin{tikzpicture}[x=1cm,y=1cm]
 \pgfmathsetseed{20261218}
 \def\walkrow#1#2{%
 \begin{scope}[yshift=#2]
 \def\NN{#1}%
 \pgfmathtruncatemacro\MM{#1+4*sqrt(#1)+10}%
 \pgfmathsetmacro\stepn{1/sqrt(#1)}%
 \pgfmathsetmacro\dxs{5.3/#1}%
 \foreach \kk in {1,2,3,4,5,6}{%
  \xdef\stB{0}\xdef\stR{0}\xdef\stT{0}\xdef\gpath{(0,0)}\xdef\rpath{(0,0)}%
  \foreach \ii in {1,...,\MM}{%
   \pgfmathsetmacro\Uu{rnd}%
   \pgfmathsetmacro\pq{max((1-\Uu)/2,0.0001)}%
   \pgfmathsetmacro\tq{sqrt(-2*ln(\pq))}%
   \pgfmathsetmacro\gmag{\tq-(2.515517+0.802853*\tq+0.010328*\tq*\tq)/(1+1.432788*\tq+0.189269*\tq*\tq+0.001308*\tq*\tq*\tq)}%
   \pgfmathsetmacro\rmag{sqrt(-ln(max(1-\Uu,0.0001)))}%
   \pgfmathsetmacro\sgn{ifthenelse(rnd<0.5,-1,1)}%
   \pgfmathsetmacro\Bnew{\stB+\sgn*\gmag*\stepn}%
   \pgfmathsetmacro\Rnew{\stR+\sgn*\rmag*\stepn}%
   \pgfmathsetmacro\Tnew{\stT-ln(max(1-rnd,0.0001))/\NN}%
   \ifnum\ii>\NN\else
    \pgfmathsetmacro\gxx{\ii*\dxs}%
    \pgfmathsetmacro\gyo{1.4*\stB}%
    \pgfmathsetmacro\gyn{1.4*\Bnew}%
    \xdef\gpath{\gpath -- (\gxx,\gyo) -- (\gxx,\gyn)}%
   \fi
   \pgfmathsetmacro\rxx{5.3*\Tnew}%
   \pgfmathsetmacro\ryo{1.4*\stR}%
   \pgfmathsetmacro\ryn{1.4*\Rnew}%
   \xdef\rpath{\rpath -- (\rxx,\ryo) -- (\rxx,\ryn)}%
   \xdef\stB{\Bnew}\xdef\stR{\Rnew}\xdef\stT{\Tnew}%
  }%
  \begin{scope}
   \clip (0,-2.9) rectangle (5.3,2.9);
   \ifnum\kk<6
    \draw[black!25,line width=0.4pt] \gpath;
   \else
    \draw[green!45!black,line width=0.8pt] \gpath;
   \fi
  \end{scope}
  \begin{scope}[xshift=6.3cm]
   \clip (0,-2.9) rectangle (5.3,2.9);
   \ifnum\kk<6
    \draw[black!25,line width=0.4pt] \rpath;
   \else
    \draw[color={rgb,255:red,12;green,76;blue,155},line width=0.8pt] \rpath;
   \fi
  \end{scope}
 }%
 \draw[black!40] (0,0) -- (5.3,0);
 \draw[black!40] (6.3,0) -- (11.6,0);
 \node[font=\footnotesize,anchor=north,inner sep=1pt] at (2.65,-2.9) {$\Delta t=\frac1n,\quad\Delta B\sim N(0,\frac1n)$};
 \node[font=\footnotesize,anchor=north,inner sep=1pt] at (8.95,-2.9) {$\Delta t\sim\mathrm{Exp}(n),\quad(\Delta R)^2\sim\mathrm{Exp}(n)$};
 \end{scope}}
 \node[font=\footnotesize,anchor=south,inner sep=1pt] at (2.65,2.9) {Gaussian random walk};
 \node[font=\footnotesize,anchor=south,inner sep=1pt] at (8.95,2.9) {Poisson--Rayleigh walk $R_n$};
 \walkrow{60}{0cm}
\end{tikzpicture}
\caption{\footnotesize Sample paths of the Gaussian random walk (left) and of the Poisson--Rayleigh walk $R_n$ (right) for $n=60$
steps per unit of time, scaled as in the central limit theorem.}\label{fig:walks2}
\end{figure}
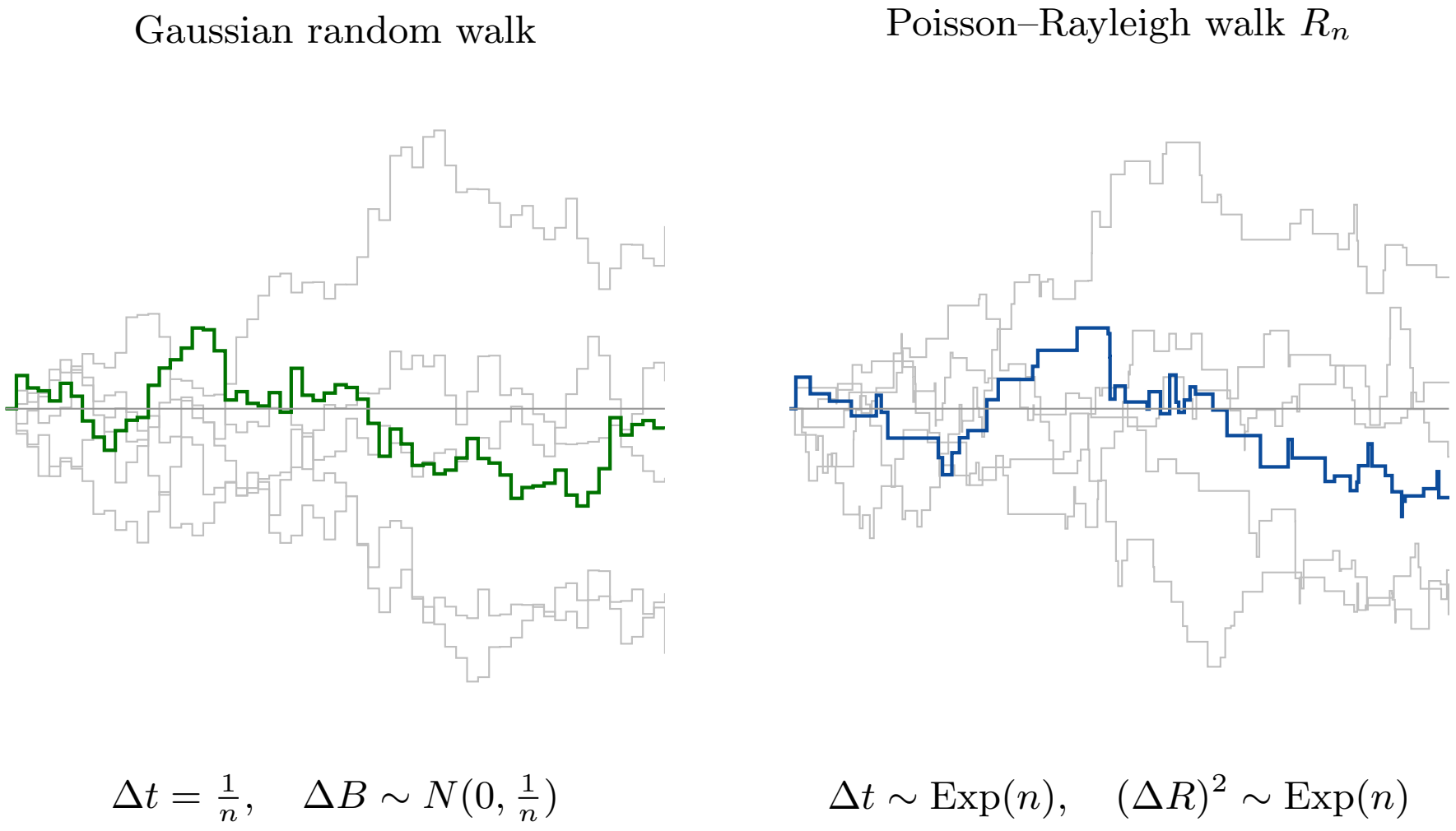

\emph{A second approximation.} One can also change the reference walk in Gantert's definition.
The Gaussian random walk $(W_{i/n})_{i=0}^n$ moves at the fixed times $i/n$. In the
\emph{Poisson--Rayleigh walk} $R_n$ the jumps occur at the times of a Poisson process of rate $n$,
and they have independent fair signs and exponentially distributed squares of mean $1/n$.
Both walks converge to Brownian motion (Figure~\ref{fig:walks2}). A walk of the second type can
produce a given quadratic variation rate by changing the frequency or the size of its jumps.
For regular diffusions, optimizing over these two choices gives approximating walks for which
the normalized relative entropy $\frac1n H(\,\cdot\mid R_n)$ converges to $2h_D(Q\mid\mathbb W)$
(Proposition~\ref{prop:gantert-type}).

\medskip

Next we explain heuristically the integral representations \eqref{eq:gantert-integral} and \eqref{eq:dereich-identity}, and
the connection with the Poisson--Rayleigh walk.

\emph{Heuristics for \eqref{eq:gantert-integral} and \eqref{eq:dereich-identity}.} Both formulas follow from the same
scheme. For constant volatility, all laws involved are Gaussian, so that the approximating relative entropies in
\eqref{eq:gantert-grid} and \eqref{eq:dereich-limit} can be computed exactly for every $n$, and then we let $n\to\infty$. If
the volatility is deterministic but depends on time, we freeze it on short intervals, as in Remark~\ref{rem:heur}, and sum up
the contributions.

\medskip

\emph{Heuristics for the Poisson--Rayleigh walk.} To produce a volatility $\sigma>0$, we multiply both the jump rate of $R_n$
and the mean squared jump size by $\sigma$. The quadratic variation rate is then $\sigma^2$. There are $n\sigma$ jumps per unit
of time, and multiplying the mean of an exponential variable by $\sigma$ gives a law of relative entropy $\sigma-1-\log\sigma$ nats w.r.t.\ the original one. Thus the relative
entropy per unit of time, divided by $n$, is
\[
 \underbrace{\sigma\log\sigma-\sigma+1}_{\text{change of the jump rate}}
 +\ \underbrace{\sigma\bigl(\sigma-1-\log\sigma\bigr)}_{\text{change of the jump sizes}}
 \ =\ (\sigma-1)^2 .
\]
The logarithms cancel exactly, and we obtain the integrand of $2h_D(Q\mid\mathbb W)$. By Lemma~\ref{lem:onestep}, equal factors
are the cheapest choice among all pairs of factors with product $\sigma^2$.

\subsection{Adapted transport and a Lassalle-type identity}\label{sec:chain}
Following \cite{BBLZ} (see also \cite{Lassalle,ContLim}), we call a pair $(X,Y)$ of processes defined on a common filtered probability space a
\emph{bicausal coupling} of $Q$ and $\mathbb W$ if $X\sim Q$, $Y\sim\mathbb W$, $Y_0=X_0$, and the natural filtrations of
$X$ and $Y$ are immersed in the common filtration, i.e.\ every martingale w.r.t.\ the natural filtration of $X$ or of $Y$
remains a martingale w.r.t.\ the common filtration. In particular, $X$ and $Y$ are martingales w.r.t.\ the common
filtration. The \emph{adapted Wasserstein distance with quadratic variation cost} is defined as
\[
 \mathrm{AW}_{2,\mathrm{qv}}(Q,\mathbb W)^2=\inf\ \E[X-Y]_1 ,
\]
where the infimum is taken over all bicausal couplings \cite{BBLZ}. Note that $X-Y$ is a square-integrable martingale
started in $0$, hence $\E[X-Y]_1=\E(X_1-Y_1)^2$.

\begin{theorem}[A Lassalle-type identity]\label{thm:chain}
Let $Q$ be the law of a martingale $M$. Then
\[
 \mathrm{AW}_{2,\mathrm{qv}}(Q,\mathbb W)^2\ =\ 2h_D(Q\mid\mathbb W).
\]
Moreover, the coupling in which $Y-Y_0$ is the intrinsic Brownian motion of $M$ is optimal.
\end{theorem}

If $dM_t=\sigma_t\,dB_t$ as in \eqref{eq:MT} with $\sigma_t\ge0$, then $B$ is the intrinsic Brownian motion of $M$, and for
this coupling $\E[X-Y]_1=\E\int_0^1(\sigma_t-1)^2\,dt$ is the quantity minimized in \eqref{eq:MT}. For laws of finite
specific relative entropy, the optimality of this coupling is due to F\"ollmer \cite[Theorem~32 and (59)]{Foellmer}, who
calls $B$ the intrinsic Wiener process; together with \eqref{eq:dereich-identity}, his result gives the identity (see
Section~\ref{sec:transport}). For general martingales, $B$ is given in \eqref{eq:B}.

This identity is analogous to Lassalle's identity, which has the Cameron--Martin cost in place of the quadratic
variation cost and the usual relative entropy $H$ in place of $h_D$. It implies F\"ollmer's inequality and the classical
Talagrand inequality for the Gaussian measure; the details are given in Section~\ref{sec:transport}.

Together with two straightforward inequalities, the identity gives a chain: if $\nu$ denotes the terminal law of
$M$, so that $\nu$ and $\mu*\gamma$ are the time-one marginals of $Q$ and $\mathbb W$, then
\begin{equation}\label{eq:chain}
 W_2(\nu,\mu*\gamma)^2\ \le\ \mathrm{AW}_{2,\mathrm{qv}}(Q,\mathbb W)^2\ =\ 2h_D(Q\mid\mathbb W)\ \le\ 2h_G(Q\mid\mathbb W).
\end{equation}
The first inequality holds since every bicausal coupling is in particular a coupling of the time-one marginals, and the
second one since $(a-1-\log a)-(\sqrt a-1)^2=2(\sqrt a-1-\log\sqrt a)\ge0$. With $\sigma_t=\sqrt{a_t}$, the gap $2h_G(Q\mid\mathbb W)-2h_D(Q\mid\mathbb W)=2\,\E\int_0^1(\sigma_t-1-\log\sigma_t)\,dt$
thus vanishes if and only if $a_t=1$ almost everywhere; for general martingales, the singular part $\eta$ contributes
the same amount to $h_D$ and $h_G$.

\subsection{Related literature}
\emph{Bass martingales.}
The martingale Benamou--Brenier problem \eqref{eq:MT} was introduced in \cite{BBHK}. Independently, and motivated by
option pricing with market impact, Loeper \cite{Loeper} used PDE methods to study its geometric version, where
$dM_t=\sigma_tM_t\,dB_t$; its optimizers are the geometric Bass martingales of Backhoff, Loeper and Ob\l\'oj
\cite{GeometricBass}. In mathematical finance, Bass martingales yield local volatility models which match
prescribed marginals at finitely many maturities. Conze and Henry-Labord\`ere \cite{CHL} proposed a fixed-point iteration
to calibrate these models, and Acciaio, Marini and Pammer \cite{AMP} proved that it converges at a linear rate.

\medskip
\emph{Coding of stochastic processes.}
For a survey of the different coding problems and the role of the allocation of the rate we refer
to Dereich \cite{DereichSurvey}. The asymptotics $D_B(R)\sim\sqrt2/(\pi\sqrt R)$ for standard
Brownian motion follow from Luschgy and Pag\`es \cite{LP}, see Section~\ref{sec:bm}. For the
corresponding problem with a mutual information constraint, Kazi obtained the asymptotics for
smooth, strictly positive deterministic volatility \cite[Example~2]{Kazi67} and bounds for
martingale diffusions \cite{Kazi69}. For regular scalar diffusions and every $p\ge1$,
Dereich \cite{Dereich} determined the leading term of the coding complexity in $L^p$.
For $p=2$ his result is \eqref{eq:dereich-thm}. His regularity assumptions on the volatility
are not evident for the Bass martingale, whose volatility may degenerate at the terminal time.
For L\'evy processes, the contribution of jumps was studied by Aurzada and Dereich \cite{AD}.
The
novelty of the present article lies in the coding formula for \emph{all} square-integrable c\`adl\`ag martingales,
without any regularity or Markovianity assumptions, and in the identification of the maximizer under marginal constraints.

An earlier link between coding and
relative entropy for stochastic processes is due to Binia, Zakai and Ziv \cite{BZZ}: if the law of a process has finite
relative entropy w.r.t.\ the law of the Gaussian process with the same mean and covariance, then this relative entropy is the
limit, as the error tends to zero, of the mutual information cost of the Gaussian process minus that of the given
process. In our setting the relative entropy w.r.t.\ Wiener measure is typically infinite.

\medskip
\emph{Brownian motion and win martingales.}
A result of F\"ollmer \cite[Proposition~18]{FoellmerRisk} is particularly close to
Theorem~\ref{thm:smb}(b). He minimizes Gantert's specific relative entropy at fixed expected
quadratic variation. In the case of continuous martingales starting in $0$ with $\E M_1^2=V>0$,
his result reads $h_G^\circ(Q\mid\mathbb W)\ge\frac12(V-1-\log V)$, with equality for $\sqrt V\,B$.
In this comparison it matters that the variance is fixed. For $V>1$ the
constraint $\E M_1^2\le V$ already admits standard Brownian motion, whose relative entropy is zero.

There is also a direct link with the specific Wasserstein divergences of
\cite[Theorem~2.9 and Remark~2.11]{BZ}. For a continuous martingale starting at a point
with absolutely continuous quadratic variation, their result gives, in their notation,
\[
 \mathrm{SW}_1(Q\Vert P_\delta)=\sqrt{2/\pi}\,A(M),\qquad
 \mathrm{SW}_2(Q\Vert\mathbb W)=\frac4\pi\,h_D(Q\mid\mathbb W),
\]
where $P_\delta$ is the law of the constant martingale. In particular, they already obtain the
Bass martingale as the most exciting game for the first of these criteria. For a different
answer based on reciprocal specific relative entropy see \cite{BZrec}. Games with early
termination are studied in \cite{GHPR} and games with several players in \cite{BWZ}.

\medskip
\emph{Specific relative entropy and transport.}
Benamou, Chazareix, Hoffmann, Loeper and Vialard \cite{BCHLV} use rescaled relative entropy
on time grids to regularize semimartingale transport. Buet-Golfouse, Despr\'es, Ren and Zhang
\cite[Theorem~3.2 and Remark~3.2]{BDRZ} show that different Poisson approximations of the same
limiting martingales can lead to different specific relative entropies. They use Gaussian
marks. In Section~\ref{sec:gantert} we use the Poisson--Rayleigh walk, i.e.\ signed Rayleigh marks, and minimize over the jump
intensity at a given quadratic variation rate.

\medskip

\emph{Exponential hedging.}
Both $h_G$ and $h_D$ also appear as penalties in the scaling limits of utility indifference prices in the Bachelier model with
unit volatility. For an investor with exponential utility who trades at the times $i/n$ and has risk aversion $n$, the price of a
suitable claim $f$ converges to $\sup_M\{\E f(M)-h_G(Q\mid\mathbb W)\}$, where $M$ runs through the martingales
$dM_t=\sigma_t\,dB_t$ started at the initial price and $Q$ is the law of $M$; see Dolinsky and Zhang \cite{DZ} and, for
path-dependent claims and additional short-dated options in the market, Cohen and Dolinsky \cite{CD}. Bank and Dolinsky \cite{BD} consider an
investor who can trade at any time, but whose information is delayed by $\delta$. For risk aversion $1/\delta$ and $\delta\to0$ the
penalty is $\frac12\,\E\int_0^1(\sigma_t-1)^2\,dt$ \cite[Theorem~1.2]{BD}, which is $h_D(Q\mid\mathbb W)$ if $\sigma\ge0$. In their proof it
arises as the limit of relative entropies w.r.t.\ Wiener measure, multiplied by $\delta$ \cite[(2.15)]{BD}; see also
Remark~\ref{rem:delay}. They also note that for a prescribed terminal law the optimal $M$ comes from the martingale
Benamou--Brenier problem \cite[Remark~1.6]{BD}, i.e.\ it is the Bass martingale. Thus trading at discrete times leads to
Gantert's entropy, and delayed information to the Dereich entropy.

\medskip
While we were completing this paper, closely related preprints by Cont appeared in quick succession. The preprint \cite{Cont}
proves a sharp symmetrized transport inequality for laws of continuous martingales in terms of the integral form of Gantert's
specific relative entropy; the identification \cite[Theorem~2.6]{Cont} of the least action and the least specific relative entropy for a
prescribed centered terminal law of finite relative entropy w.r.t.\ $\gamma$ is closely related to
Proposition~\ref{prop:talagrand}. The preprint \cite{ContGaussian} computes the adapted Wasserstein distance between a continuous
martingale in $\R^d$ and a Gaussian one. This contains the identity of Theorem~\ref{thm:chain} for continuous martingales with a
deterministic initial value; for the earlier results \cite{Foellmer,BZ} see Section~\ref{sec:transport}.

\subsection{Outline of the paper}
Section~\ref{sec:transport} relates \eqref{eq:chain} to the inequalities of Talagrand and F\"ollmer and to
Lassalle's identity; it is not needed for the proofs of the main results. In Section~\ref{sec:costs} we put a price on each nat and give a coding
interpretation of \eqref{eq:dereich-identity}. Of this section, the proofs of the main results use only the
price formulation \eqref{eq:price}, Lemma~\ref{lem:price} and the codes of Theorem~\ref{thm:mismatch}. In Section~\ref{sec:proofcoding} we prove Theorem~\ref{thm:coding}. In Section~\ref{sec:proofsmb} we recall the static formulation of
the Bass martingale and prove Theorem~\ref{thm:smb}. Section~\ref{sec:entropy} contains the proofs of
Theorems~\ref{thm:chain} and~\ref{thm:noise} and a Gantert-type interpretation of the Dereich entropy, as well as a
representation of it through delayed information.
Appendix~\ref{app:coding} recalls background on coding and constructs the Brownian code of Theorem~\ref{thm:mismatch}. In Appendix~\ref{app:jumps} we show that jumps and singular
quadratic variation do not contribute to the leading terms. Appendices~\ref{sec:dim} and~\ref{app:entropy-d}
extend the results on coding and on specific relative entropy, respectively, to higher dimensions.
\section{Talagrand, Lassalle and F\"ollmer}\label{sec:transport}
Talagrand's $T_2$ inequality for the standard Gaussian law $\gamma$ asserts that $W_2(\rho,\gamma)^2\le2H(\rho\mid\gamma)$
\cite{Talagrand}; on Wiener space, the corresponding inequality with the Cameron--Martin cost holds as well
\cite{Talagrand,FeyelUstunel}. For bicausal couplings it even becomes an identity, as shown by Lassalle
\cite[Lemma~5]{Lassalle} (see also \cite[Rem.~17]{FoellmerDoob}): if $H(Q\mid\mathbb W)<\infty$, then
\[
 \mathrm{AW}_{2,\mathrm{CM}}(Q,\mathbb W)^2=2H(Q\mid\mathbb W),
\]
where $\mathrm{AW}_{2,\mathrm{CM}}$ is defined as $\mathrm{AW}_{2,\mathrm{qv}}$ (for arbitrary $Q$), but with the Cameron--Martin cost
$\E\int_0^1|\tfrac{d}{dt}(X-Y)_t|^2dt$ (which is set to $+\infty$ if $X-Y$ is not absolutely continuous). Lassalle also observes that this identity implies
Talagrand's inequality on Wiener space, since bicausal couplings are in particular couplings
\cite[Proposition~7]{Lassalle}. If the volatility
of a martingale is not equal to $1$, then its law is not absolutely continuous w.r.t.\ $\mathbb W$, hence
$H(Q\mid\mathbb W)=\infty$. F\"ollmer \cite{Foellmer} extended Talagrand's inequality to such laws, replacing $H$ by
Gantert's specific relative entropy and the Cameron--Martin cost by the quadratic variation cost:
\[
 \mathrm{AW}_{2,\mathrm{qv}}(Q,\mathbb W)^2\le2h^\circ_G(Q\mid\mathbb W).
\]
This follows from \eqref{eq:chain}
and the inequality $h_G\le h^\circ_G$, proved in Appendix~\ref{app:gantert-bound} for every square-integrable martingale.

The identity of Theorem~\ref{thm:chain}, in the form
$\mathrm{AW}_{2,\mathrm{qv}}(Q,\mathbb W)^2=\E\bigl[\int_0^1(\sqrt{a_t}-1)^2\,dt+\eta([0,1])\bigr]$, is due to F\"ollmer
\cite[Theorem~32 and (59)]{Foellmer}, for laws of finite specific relative entropy; the optimal coupling is given by the
intrinsic Wiener process, i.e.\ by the Brownian motion of \eqref{eq:B}. See also the proof of
\cite[Proposition~2.16]{BZ} and, for continuous martingales in $\R^d$ with a deterministic initial value, \cite[Corollary~4.3]{ContGaussian}. Our contribution is the interpretation of this quantity as a specific relative entropy:
through the coding complexity (Theorem~\ref{thm:mismatch}), through noisy observations (Theorem~\ref{thm:noise}) and
through the Poisson--Rayleigh walk (Section~\ref{sec:gantert}). For delayed information, such an interpretation is implicit in
Bank and Dolinsky \cite[(2.15) and Lemma~2.5]{BD}; see Remark~\ref{rem:delay}.

\medskip
\noindent\textbf{A refinement of Talagrand's inequality.}
Applying the chain of inequalities to the Bass martingale, we obtain a refinement of Talagrand's inequality. The idea
is that for the Bass martingale started in a Dirac mass, the synchronous coupling with its driving Brownian motion
couples the terminal values monotonically, so that the first inequality in \eqref{eq:chain} becomes an equality.
The comparison of $h_G$ with the relative entropy of the terminal law is due to Cont \cite{Cont}.

\begin{proposition}\label{prop:talagrand}
Let $\rho$ be a centered probability measure on $\R$ with finite second moment and $H(\rho\mid\gamma)<\infty$, and
let $T$ be the increasing map satisfying $T_\#\gamma=\rho$. Let $B$ be a Brownian motion with $B_0=0$, and $Q$
the law of the Bass martingale $M_t=\E[T(B_1)\mid\mathcal F_t^B]$ from $\delta_0$ to $\rho$. Then
\[
 W_2(\rho,\gamma)^2=\mathrm{AW}_{2,\mathrm{qv}}(Q,\mathbb W)^2=2h_D(Q\mid\mathbb W)\ \le\ 2h_G(Q\mid\mathbb W)\ \le\ 2H(\rho\mid\gamma).
\]
\end{proposition}

\begin{proof}
Let $p_u$ be the centered Gaussian density of variance $u$. For $t<1$ we have $M_t=(p_{1-t}*T)(B_t)$, where
$p_{1-t}*T$ is smooth and increasing. Hence $dM_t=\sigma_t\,dB_t$ with $\sigma_t=(p_{1-t}*T)'(B_t)\ge0$, so that
$A(M)=\E\int_0^1\sigma_t\,dt=\E[M_1B_1]$ by It\^o's isometry. Since $T$ is the optimal map,
\eqref{eq:dereich-identity} gives
\[
 W_2(\rho,\gamma)^2=\E\bigl(T(B_1)-B_1\bigr)^2=\E M_1^2+1-2A(M)=2h_D(Q\mid\mathbb W).
\]
Together with Theorem~\ref{thm:chain} and \eqref{eq:chain}, this gives the first two relations and $2h_D\le2h_G$.
The last inequality is \cite[Proposition~2.4]{Cont}; in the notation there, $h_G(Q\mid\mathbb W)$ is the action
$J_I(Q)$.
\end{proof}

Thus Talagrand's inequality $W_2(\rho,\gamma)^2\le2H(\rho\mid\gamma)$ holds with the intermediate
terms $2h_D\le2h_G$. For a non-centered $\rho$ with mean $m$, Talagrand's inequality follows from the centered case,
since translating $\rho$ by $-m$ decreases both $W_2(\rho,\gamma)^2$ and $2H(\rho\mid\gamma)$ by $m^2$.
\section{The cost of using a Brownian code}\label{sec:costs}
In the introduction we used the principle (P) to motivate the form \eqref{eq:hd-question} of the Dereich entropy. In this
section we give a second, more detailed motivation, based on the classical coding interpretation of relative entropy.
In \eqref{eq:dereich-deficit} we compared two different sources, Brownian motion and $M$, each
described with a code chosen for it. Here we ask how much we lose if we use a code designed for
Brownian motion to describe the paths of $M$. If letters with a strictly positive law $Q$ on a finite alphabet are
coded with the ideal lengths for another strictly positive law $P$, then, by the classical coding interpretation of
relative entropy, this costs us on average
\[
 \sum_i Q(i)\bigl(-\log P(i)\bigr)-\sum_i Q(i)\bigl(-\log Q(i)\bigr)=H(Q\mid P)
\]
extra nats per letter.

For paths, the Brownian code may use more nats or make a larger error. We
put a price on each nat and add the cost of the message to the squared error. We shall construct a
Brownian code for which the extra cost, divided by the optimal cost for Brownian motion,
tends to $h_D(Q\mid\mathbb W)$. As in Section~\ref{sec:specific}, $Q$ is the law of an arbitrary martingale $M$, $\mathbb W$ is
the law of a Brownian motion $W$ with the same initial law, and $V=\E(M_1-M_0)^2$. Recall from
\eqref{eq:dereich-identity} (Theorem~\ref{thm:noise}(b)) that $h_D(Q\mid\mathbb W)=\frac{V+1}2-A(M)$.

\subsection{Putting a price on a nat}\label{sec:price}
Following \cite{GLL}, we measure the price $\lambda>0$ of a nat in units of squared error and minimize
\begin{align}
 F_X(\lambda)
 &=\inf_q\bigl\{\E\|X-q(X)\|^2+\lambda H(q(X))\bigr\}\notag\\
 &=\inf_{r\ge0}\bigl\{D_X(r)^2+\lambda r\bigr\}.\label{eq:price}
\end{align}
For the second equality, take $r=H(q(X))$ in one direction and codes approaching the
infimum defining $D_X(r)$ in the other.

For Brownian motion, $D_B(r)^2\sim2/(\pi^2r)$ as $r\to\infty$. The derivative of $r\mapsto2/(\pi^2r)+\lambda r$ vanishes
at $r=R$ if and only if
\[
 \lambda=\lambda_R=\frac2{\pi^2R^2}.
\]
At $r=R$ the two terms are equal,
\[
 \frac2{\pi^2R}=\lambda_RR,
\]
and we use their sum $2\lambda_RR=4/(\pi^2R)$ as our unit of cost. For $M$ the squared error and the price of the message are
also asymptotically equal in the optimal cost, both being $\sim A(M)\lambda_RR$, see \eqref{eq:price-split}. This follows
from the next lemma, which we use again in Section~\ref{sec:proofcoding}.

In a given family of codes let $r$ be the cost of a code in nats and $b$ its squared error. We write
\[
 D(r)=\inf\{\sqrt b:\ \text{codes of cost at most }r\},\qquad F(\lambda)=\inf\{b+\lambda r:\ \text{codes}\},
\]
i.e.\ $D(r)$ is the least root mean square error at cost at most $r$, and $F(\lambda)$ the least value of $b+\lambda r$.

\begin{lemma}\label{lem:price}
Let $c\ge0$. Then $\sqrt r\,D(r)\to c$ as $r\to\infty$ if and only if $F(\lambda)/\sqrt\lambda\to2c$ as
$\lambda\downarrow0$. In this case, any codes with $b_\lambda+\lambda r_\lambda=F(\lambda)+o(\sqrt\lambda)$ satisfy
\[
 \sqrt\lambda\,r_\lambda\longrightarrow c,\qquad
 b_\lambda/\sqrt\lambda\longrightarrow c.
\]
\end{lemma}
\begin{proof}
Assume one of the two limits. For $u>0$ and $r=u/\sqrt\lambda$ we have $F(\lambda)\le D(r)^2+\lambda r$, i.e.\
$uF(\lambda)/\sqrt\lambda\le rD(r)^2+u^2$. If $\sqrt r\,D(r)\to c$, this gives
$\limsup_{\lambda\downarrow0}F(\lambda)/\sqrt\lambda\le\inf_{u>0}(c^2/u+u)=2c$. If $F(\lambda)/\sqrt\lambda\to2c$, it
gives $\liminf_{r\to\infty}rD(r)^2\ge\sup_{u>0}(2cu-u^2)=c^2$. Thus in either case
\begin{equation}\label{eq:price-bounds}
 \limsup_{\lambda\downarrow0}\frac{F(\lambda)}{\sqrt\lambda}\le2c,\qquad\liminf_{r\to\infty}r\,D(r)^2\ge c^2 .
\end{equation}

Now take codes as in the lemma; for small $\lambda$ such codes exist, for instance with
$b_\lambda+\lambda r_\lambda\le F(\lambda)+\lambda$, since $F(\lambda)<\infty$ by \eqref{eq:price-bounds}. Let
$s=r_\lambda+\lambda^{-1/4}$, so that $s\to\infty$ and the chosen code has cost at most $s$. By \eqref{eq:price-bounds},
the numbers $x=b_\lambda/\sqrt\lambda$ and $y=\sqrt\lambda\,s=\sqrt\lambda\,r_\lambda+\lambda^{1/4}$ satisfy
\[
 x+y=\frac{b_\lambda+\lambda r_\lambda}{\sqrt\lambda}+\lambda^{1/4}\le2c+o(1),\qquad xy=s\,b_\lambda\ge s\,D(s)^2\ge c^2-o(1).
\]
Hence $(x-y)^2=(x+y)^2-4xy\to0$ and $x+y\ge2\sqrt{xy}$, so that $x\to c$ and $y\to c$, also for $c=0$. This proves the
assertion on the codes and also $F(\lambda)/\sqrt\lambda=(b_\lambda+\lambda r_\lambda)/\sqrt\lambda+o(1)\to2c$.

Finally, let $u>c$, let $\sqrt\lambda=u/r$, and take codes as above. Then
$r_\lambda/r=\sqrt\lambda\,r_\lambda/u\to c/u<1$. Hence the code chosen at the price $\lambda$ meets the budget $r$ for
large $r$, and $\limsup_{r\to\infty}rD(r)^2\le\lim_{r\to\infty}u\,b_\lambda/\sqrt\lambda=uc$. Letting $u\downarrow c$
and using \eqref{eq:price-bounds}, we obtain $\sqrt r\,D(r)\to c$.
\end{proof}

By Theorem~\ref{thm:coding} and Lemma~\ref{lem:price}, any codes $q_R$ for $M$ attaining
the infimum in \eqref{eq:price} at price $\lambda_R$ up to $o(1/R)$ satisfy
\begin{align}
 \lim_{R\to\infty}\frac{H(q_R(M))}{R}
 =\lim_{R\to\infty}\frac{\E\|M-q_R(M)\|^2}{\lambda_R R}
 =A(M).\label{eq:price-split}
\end{align}
Indeed, by Theorem~\ref{thm:coding}, $\sqrt R\,D_M(R)\to c:=\frac{\sqrt2}\pi A(M)$. We apply Lemma~\ref{lem:price} to
the family of all codes $q$ for $M$ with finitely or countably many values, with cost $r=H(q(M))$ and squared error
$b=\E\|M-q(M)\|^2$; then $D=D_M$ and $F=F_M$ by \eqref{eq:price}. The lemma says that any codes $q_\lambda$ with
$b_\lambda+\lambda r_\lambda=F_M(\lambda)+o(\sqrt\lambda)$ satisfy
\[
 \sqrt\lambda\,r_\lambda\to c,\qquad b_\lambda/\sqrt\lambda\to c .
\]
For $\lambda=\lambda_R=2/(\pi^2R^2)$ we have $\sqrt{\lambda_R}=\sqrt2/(\pi R)$, so that $o(\sqrt{\lambda_R})=o(1/R)$, and
$R\sqrt{\lambda_R}=\sqrt2/\pi$. Dividing by $R\sqrt{\lambda_R}$ gives
\begin{align*}
 \frac{H(q_R(M))}R&=\frac{\sqrt{\lambda_R}\,r_{\lambda_R}}{R\sqrt{\lambda_R}}\to\frac{c}{\sqrt2/\pi}=A(M),\\
 \frac{\E\|M-q_R(M)\|^2}{\lambda_RR}&=\frac{b_{\lambda_R}/\sqrt{\lambda_R}}{R\sqrt{\lambda_R}}\to A(M),
\end{align*}
which is \eqref{eq:price-split}. For Brownian motion the same computation, with $A(B)=1$, gives $R+o(R)$ nats and squared error
$\lambda_RR(1+o(1))$. Thus, at the same price per nat, we spend $R+o(R)$ nats on Brownian motion and $A(M)R+o(R)$ nats
on $M$, and the two contributions to the optimal cost, the price of the message and the squared error, agree to
leading order.

\subsection{Using a Brownian code}\label{sec:mismatch}
So far we have chosen the code separately for each source. We now want to use the
\emph{same} Brownian code on every martingale. This means that we must also keep the
lengths of the messages fixed. Indeed, if we charged $H(q(M))$ for the Brownian
reconstruction $q(M)$, we would already be choosing the lengths to suit the law of $M$.

We therefore specify a binary prefix code $C$, consisting of a measurable encoder on
$D[0,1]$ and a decoder with values in $L^2[0,1]$. Write $\ell_C(X)$ for the length of the
message in nats, i.e.\ the number of bits times $\log 2$, and $\widehat X_C$ for the
reconstruction. Set
\[
 \mathcal J_\lambda(C,X)=\E\|X-\widehat X_C\|^2+\lambda\,\E\ell_C(X),\qquad
 \mathcal J_\lambda^*(X)=\inf_C\mathcal J_\lambda(C,X).
\]
The entropy of the reconstruction is at most the expected length of the message.
Conversely, by Shannon's theorem (Appendix~\ref{app:coding}), we can transmit $q(X)$
using at most $H(q(X))+\log 2$ nats on average. Hence
$F_X(\lambda)\le\mathcal J_\lambda^*(X)\le F_X(\lambda)+\lambda\log 2$.

In finite dimensions, Gray and Linder \cite[Theorem~2]{GrayLinder} consider this question
with ideal message lengths. Under their assumptions the excess cost divided by the price
per nat tends to the relative entropy. For paths we divide by the optimal cost for
Brownian motion.

\begin{theorem}[Excess cost of a Brownian code]\label{thm:mismatch}
There is a family of prefix codes $C_R^{\mathrm B}$, independent of the law of $M$, such
that for every martingale $M$,
\begin{align}
 \E\ell_{C_R^{\mathrm B}}(M)&=R+o(R),&
 \E\|M-\widehat M_{C_R^{\mathrm B}}\|^2&=\frac{2V}{\pi^2R}+o(R^{-1}).\label{eq:brownian-code}
\end{align}
These codes are asymptotically optimal for Brownian motion. Their excess cost on $M$ satisfies
\begin{align}
 \lim_{R\to\infty}
 \frac{\mathcal J_{\lambda_R}(C_R^{\mathrm B},M)-\mathcal J_{\lambda_R}^*(M)}
      {\mathcal J_{\lambda_R}^*(W)}
 =h_D(Q\mid\mathbb W).\label{eq:mismatch}
\end{align}
\end{theorem}

\begin{proof}
We construct the codes in Appendix~\ref{app:brownian-code}. The idea is to code the sine and cosine coefficients of the path in pairs, at odd frequencies. After subtracting the
mean of the two endpoint values, each
pair has $V$ times the expected squared norm of the corresponding Brownian pair. Thus one
covering of a fixed ellipsoid, rescaled according to the path, serves every martingale.

Both columns of the table below describe $M$. We divide the costs by
$2\lambda_R R$ and give their limits as $R\to\infty$.
\[
 \renewcommand{\arraystretch}{1.22}
 \begin{array}{@{}lcc@{}}
  &\text{Brownian code on }M&\text{Code optimized for }M\\
  \hline
  \text{Cost of the message}&1/2&A(M)/2\\
  \text{Squared error}&V/2&A(M)/2\\
  \hline
  \text{Total cost}&(1+V)/2&A(M)
 \end{array}
\]
Recall that $\lambda_RR=2/(\pi^2R)$ and that the cost of a code $C$ on $M$ is $\mathcal J_{\lambda_R}(C,M)=\E\|M-\widehat M_C\|^2+\lambda_R\E\ell_C(M)$.
We divide both terms by $2\lambda_RR$ and let $R\to\infty$.

\emph{Brownian code on $M$.} By \eqref{eq:brownian-code},
\begin{align*}
 \frac{\lambda_R\,\E\ell_{C_R^{\mathrm B}}(M)}{2\lambda_RR}&=\frac{R+o(R)}{2R}\to\frac12,\\
 \frac{\E\|M-\widehat M_{C_R^{\mathrm B}}\|^2}{2\lambda_RR}&=\frac{2V/(\pi^2R)+o(1/R)}{4/(\pi^2R)}\to\frac V2,
\end{align*}
so the total is $(1+V)/2$.

\emph{Code optimized for $M$.} Let $q_R$ be as in \eqref{eq:price-split}, i.e.\ $H(q_R(M))=A(M)R+o(R)$ and
$\E\|M-q_R(M)\|^2=A(M)\lambda_RR+o(1/R)$. Transmitting $q_R(M)$ with Shannon's code costs at most $H(q_R(M))+\log 2$ nats
on average, hence $\mathcal J_{\lambda_R}^*(M)\le\E\|M-q_R(M)\|^2+\lambda_R\big(H(q_R(M))+\log 2\big)
=2A(M)\lambda_RR+o(1/R)$, while $\mathcal J_{\lambda_R}^*(M)\ge F_M(\lambda_R)=2A(M)\lambda_RR+o(1/R)$ by Lemma~\ref{lem:price}
and \eqref{eq:price}. After division by $2\lambda_RR$ the two contributions are therefore $A(M)/2$ each, and the total is $A(M)$.

\emph{Conclusion.} For $W$ we have $V=A(W)=1$, so both totals are $1$; thus
$\mathcal J_{\lambda_R}^*(W)=2\lambda_RR\,(1+o(1))$ and the Brownian code is asymptotically optimal for Brownian motion. For $M$,
\[
 \mathcal J_{\lambda_R}(C_R^{\mathrm B},M)-\mathcal J_{\lambda_R}^*(M)=2\lambda_RR\Big(\frac{1+V}2-A(M)\Big)+o(1/R),
\]
and dividing by $\mathcal J_{\lambda_R}^*(W)$ gives $(1+V)/2-A(M)=h_D(Q\mid\mathbb W)$ by \eqref{eq:dereich-identity}. This is
\eqref{eq:mismatch}.
\end{proof}

For prescribed initial and terminal laws, $V=\E M_1^2-\E M_0^2$ is fixed. Thus the
martingale which is hardest to describe, the Bass martingale, is precisely the one for
which we lose the least by using the Brownian code.

\section{Proof of the coding formula}\label{sec:proofcoding}
We prove Theorem~\ref{thm:coding} in the price formulation \eqref{eq:price} and return to budgets only at the very end,
by Lemma~\ref{lem:price}. Prices have three advantages. A description may use information which is not
contained in the path, see \eqref{eq:gibbs}; this replaces randomized codes. The square root of the optimal cost is
subadditive, see \eqref{eq:triangle}, so that the parts of $M$ can be described separately. And the price decouples the
time intervals: on a short interval with known volatility the martingale is a scaled Brownian motion, for which the
answer is due to Luschgy and Pag\`es \cite{LP}.

The strategy is analogous to the one of Dereich \cite{Dereich}, who freezes the volatility of a regular diffusion on short
time intervals. In our case, the volatility is not assumed to be Markovian, but only predictable and square integrable, and we approximate it in
$L^2(\P\otimes dt)$. The error of this approximation is again a martingale, and the Brownian code of
Theorem~\ref{thm:mismatch} describes every martingale at most at the price of a Brownian motion with the same variance, see
\eqref{eq:brownian-bound}. Jumps and singular quadratic variation do not contribute to the leading order. We split them off
in Lemma~\ref{lem:split}, which we prove in Appendix~\ref{app:jumps}.

\subsection{Two properties of prices}\label{sec:prices}
First, for every random element $Z$ of $L^2[0,1]$ with
countably many values, defined on the same probability space as $X$,
\begin{equation}\label{eq:gibbs}
 F_X(\lambda)\ \le\ \E\|X-Z\|^2+\lambda H(Z).
\end{equation}
Indeed, write $p_z=\P(Z=z)$, and let $q(x)$ be the first value $z$ with $p_z>0$, in a fixed enumeration, which
minimizes $\|x-z\|^2-\lambda\log p_z$; the minimum is attained, since only finitely many $p_z$ exceed a given positive
level. Then $q$ is a code, and by Gibbs' inequality $H(q(X))\le-\E\log p_{q(X)}$ and by the minimality of $q$,
\begin{align*}
 \E\|X-q(X)\|^2+\lambda H(q(X))&\ \le\ \E\bigl[\|X-q(X)\|^2-\lambda\log p_{q(X)}\bigr]\\
 &\ \le\ \E\bigl[\|X-Z\|^2-\lambda\log p_Z\bigr],
\end{align*}
and the right-hand side equals $\E\|X-Z\|^2+\lambda H(Z)$.

Second, for processes $X,Y$ defined on the same probability space,
\begin{equation}\label{eq:triangle}
 \begin{gathered}
 \sqrt{F_{X+Y}(\lambda)}\ \le\ \sqrt{F_X(\lambda)}+\sqrt{F_Y(\lambda)},\\
 \Bigl|\sqrt{F_X(\lambda)}-\sqrt{F_Y(\lambda)}\Bigr|\ \le\ \sqrt{F_{X-Y}(\lambda)} .
 \end{gathered}
\end{equation}
Indeed, let $q,q'$ be codes for $X$ and $Y$ with squared errors $b,b'$ and costs $r,r'$. By \eqref{eq:gibbs} with
$Z=q(X)+q'(Y)$, by Minkowski's inequality and since $H(Z)\le r+r'$,
\[
 F_{X+Y}(\lambda)\ \le\ \bigl(\sqrt b+\sqrt{b'}\bigr)^2+\lambda(r+r')\ \le\ \Bigl(\sqrt{b+\lambda r}+\sqrt{b'+\lambda r'}\Bigr)^2 .
\]
Taking the infimum over $q$ and $q'$ gives the first inequality. The second one follows from the first, applied to
$X=(X-Y)+Y$ and to $Y=(Y-X)+X$, since $F_{Y-X}=F_{X-Y}$.

\subsection{Preliminaries}\label{sec:prelim}
\emph{Simple processes.} A process $\sigma$ is \emph{simple} if there are deterministic times $0=t_0<\dots<t_m=1$ such
that $\sigma=\sigma_i$ on $(t_i,t_{i+1}]$ with $\mathcal F_{t_i}$-measurable random variables $\sigma_i$; it is
\emph{finite-valued} if each $\sigma_i$ takes only finitely many values. The finite unions of sets $A\times(s,t]$ with
$s<t$ and $A\in\mathcal F_s$ form an algebra which generates the predictable $\sigma$-field on $\Omega\times(0,1]$ \cite[Theorem~I.2.2]{JS}, so
that every predictable set can be approximated in $\P\otimes dt$-measure by such unions \cite[\S13, Theorem~D]{Halmos}.
Hence the finite-valued simple processes are dense in the space of predictable processes in $L^2(\P\otimes dt)$, and nonnegative
ones approximate a nonnegative $\sigma$ (take positive parts).

\emph{A bound for all martingales.} Let $X$ be a martingale and $u>0$. We describe $X$ with the Brownian codes of
Theorem~\ref{thm:mismatch}, for $R=u/\sqrt\lambda$; these codes are constructed in Appendix~\ref{app:brownian-code},
independently of Theorem~\ref{thm:coding}. As the entropy of the reconstruction is at most the expected length of the
message, \eqref{eq:brownian-code} gives
\[
 \limsup_{\lambda\downarrow0}\frac{F_X(\lambda)}{\sqrt\lambda}\ \le\ \frac{2\,\E(X_1-X_0)^2}{\pi^2u}+u .
\]
Minimizing over $u$, we obtain
\begin{equation}\label{eq:brownian-bound}
 \limsup_{\lambda\downarrow0}\frac{F_X(\lambda)}{\sqrt\lambda}\ \le\ \tfrac{2\sqrt2}\pi\bigl(\E(X_1-X_0)^2\bigr)^{1/2}.
\end{equation}
This is the inequality of Theorem~\ref{thm:smb}(b) in the price formulation. In particular, a random path which is
constant in time has the price $o(\sqrt\lambda)$.

\subsection{Brownian motion}\label{sec:bm}
For a standard Brownian motion $B$ on $[0,1]$ and $r\ge0$ we set
\begin{align*}
 e_B(r)&=\inf\bigl\{(\E\|B-q(B)\|^2)^{1/2}:\ q\text{ a code taking at most }e^r\text{ values}\bigr\},\\
 d_B(r)&=\inf\bigl\{(\E\|B-\widehat B\|^2)^{1/2}:\ I(B;\widehat B)\le r\bigr\},
\end{align*}
where in $d_B$ the infimum is taken over all random elements $\widehat B$ of $L^2[0,1]$, with an arbitrary joint law
with $B$, and $I(B;\widehat B)$ denotes the mutual information, i.e.\ the relative entropy of the joint law of
$(B,\widehat B)$ w.r.t.\ the product of its marginals.
Luschgy and Pag\`es \cite[Remark~2.3(v) and (3.6)]{LP} proved that $\sqrt r\,e_B(r)$ and $\sqrt r\,d_B(r)$ tend to
$\frac{\sqrt2}\pi$ as $r\to\infty$. Since $d_B\le D_B\le e_B$ by \eqref{eq:coding-order}, we obtain
\begin{equation}\label{eq:bm}
 \lim_{R\to\infty}\sqrt R\,D_B(R)=\tfrac{\sqrt2}\pi .
\end{equation}

In the price formulation we need \eqref{eq:bm} for a Brownian motion scaled by a factor $b\ge0$. For $b=0$ there is
nothing to prove, so let $b>0$ and put $c=\frac{\sqrt2}\pi b$. By \eqref{eq:bm} and the scaling, $\sqrt r\,b\,d_B(r)\to c$ as
$r\to\infty$, and $d_B$ is decreasing. Given $\varepsilon\in(0,c)$ choose $r_0$ with
\[
 \frac{(c-\varepsilon)^2}r\ \le\ b^2d_B(r)^2\ \le\ \frac{(c+\varepsilon)^2}r\qquad\text{for }r\ge r_0 .
\]
We claim that, as $\lambda\downarrow0$,
\begin{equation}\label{eq:bm-price}
 \inf_{r\ge0}\bigl\{b^2d_B(r)^2+\lambda r\bigr\}=2c\sqrt\lambda+o(\sqrt\lambda)=\tfrac{2\sqrt2}\pi\,b\sqrt\lambda+o(\sqrt\lambda).
\end{equation}
For the upper bound take $r=c/\sqrt\lambda\ge r_0$, which gives $b^2d_B(r)^2+\lambda r\le\big(\frac{(c+\varepsilon)^2}c+c\big)\sqrt\lambda$. For the lower
bound, if $r\ge r_0$ then $b^2d_B(r)^2+\lambda r\ge\frac{(c-\varepsilon)^2}r+\lambda r\ge2(c-\varepsilon)\sqrt\lambda$, and if
$r<r_0$ then $b^2d_B(r)^2+\lambda r\ge b^2d_B(r_0)^2\ge\frac{(c-\varepsilon)^2}{r_0}>2c\sqrt\lambda$ for small $\lambda$. Letting
first $\lambda\downarrow0$ and then $\varepsilon\downarrow0$ gives \eqref{eq:bm-price}. The same argument applies to $e_B$,
since also $\sqrt r\,e_B(r)\to\frac{\sqrt2}\pi$. This is the implication from budgets to prices in Lemma~\ref{lem:price}, written out
for this function.

\subsection{Stochastic integrals}

\emph{Blocks in time order.} Let $K_1,\dots,K_m$ be random variables with finitely many values, and
let $U_1,\dots,U_m$ be random elements such that, given $K_i$, $U_i$ is independent of $P_i=(K_j,U_j)_{j<i}$; a later
$K_i$ may depend on earlier blocks. Then every random element $Y=(Y_1,\dots,Y_m)$ satisfies, with $K=(K_i)_i$, $U=(U_i)_i$
and conditional mutual informations averaged over the condition,
\begin{equation}\label{eq:chronological}
 \sum_iI(U_i;Y_i\mid K_i)\ \le\ I(K,U;Y).
\end{equation}
Indeed, as $I(U_i;P_i\mid K_i)=0$, the chain rule gives $I(U_i;Y_i\mid K_i)\le I(U_i;Y,P_i\mid K_i)=I(U_i;Y\mid P_i,K_i)$,
and these are some of the terms of the chain rule for $I(K,U;Y)$ in the order $K_1,U_1,K_2,U_2,\dots$.

\begin{proposition}\label{prop:steps}
Let $B$ be a Brownian motion w.r.t.\ the given filtration, and let $X=\int\sigma\,dB$ for a finite-valued simple
process $\sigma\ge0$. Then
\[
 \lim_{\lambda\downarrow0}\frac{F_X(\lambda)}{\sqrt\lambda}=\tfrac{2\sqrt2}\pi\,\E\int_0^1\sigma_t\,dt .
\]
\end{proposition}

\begin{proof}
Let $0=t_0<\dots<t_m=1$ and $\sigma_0,\dots,\sigma_{m-1}$ be as in the definition of simple processes, and set
$\ell_i=t_{i+1}-t_i$ and $K_i=\ell_i\sigma_i$, so that $\E\sum_iK_i=\E\int_0^1\sigma_t\,dt$. On $(t_i,t_{i+1}]$ we subtract
$X_{t_i}$ and rescale to $(0,1]$ by the isometry $f\mapsto\sqrt{\ell_i}\,f(t_i+\ell_i\,\cdot)$ of the $L^2$ spaces. This
gives $U_i=K_iW_i$, where $W_i(u)=(B_{t_i+u\ell_i}-B_{t_i})/\sqrt{\ell_i}$ is a standard Brownian motion independent of
$\mathcal F_{t_i}$. The step function formed by the starting values $X_{t_i}$ has the price $o(\sqrt\lambda)$, by
\eqref{eq:triangle} and by \eqref{eq:brownian-bound} for the constant paths $X_{t_i}$, since restricting a path to an interval does
not increase its price. By
\eqref{eq:triangle} it therefore suffices to show that the price $F_U$ of $U=(U_i)_i$, in the direct sum of $m$ copies of
$L^2[0,1]$, satisfies $F_U(\lambda)/\sqrt\lambda\to\frac{2\sqrt2}\pi\E\sum_iK_i$. With $K=(K_i)_i$ we claim
\begin{equation}\label{eq:block-prices}
 \E\sum_i\inf_{r\ge0}\bigl\{K_i^2d_B(r)^2+\lambda r\bigr\}\ \le\ F_U(\lambda)\ \le\ \lambda H(K)+\E\sum_i\inf_{r\ge0}\bigl\{K_i^2e_B(r)^2+\lambda r\bigr\}.
\end{equation}
As $K$ has finitely many values, \eqref{eq:bm-price} then gives the assertion.

For the lower bound, let $Y=(Y_i)_i$ be a code for $U$ with $H(Y)<\infty$. Given $K_i$, the block $U_i$ is a scaled
Brownian motion which is independent of the earlier blocks and coefficients, so that \eqref{eq:chronological} gives
$\sum_iI(U_i;Y_i\mid K_i)\le I(K,U;Y)\le H(Y)$. Write $r_i(b)$ for the mutual information of $U_i$ and $Y_i$ under the
conditional law given $K_i=b$, so that $\E r_i(K_i)=I(U_i;Y_i\mid K_i)$. Under this law $U_i=bW_i$, hence the conditional
expected squared error on block $i$ is at least $b^2d_B(r_i(b))^2$. As the squared errors of the blocks add,
\[
 \E\|U-Y\|^2+\lambda H(Y)\ \ge\ \E\sum_i\bigl(K_i^2d_B(r_i(K_i))^2+\lambda r_i(K_i)\bigr),
\]
which gives the lower bound in \eqref{eq:block-prices}. For the upper bound we describe $K$ and, given $K_i=b$, the block
$U_i=bW_i$ by $b\,q_b(W_i)$, where $q_b$ is a quantizer with $e^{r(b)}$ values which attains $e_B(r(b))$. By
\eqref{eq:gibbs} this description need not be a function of $U$. Its entropy is at most $H(K)+\E\sum_ir(K_i)$, since
given $K$ the index of block $i$ takes at most $e^{r(K_i)}$ values. Choosing $r(b)$ optimally for each of the finitely
many values $b$ gives the upper bound.
\end{proof}

\emph{General integrands.} Let $X=\int\sigma\,dB$ for a predictable process $\sigma\ge0$ with
$\E\int_0^1\sigma_t^2\,dt<\infty$. Then
\begin{equation}\label{eq:ito-price}
 \lim_{\lambda\downarrow0}\frac{F_X(\lambda)}{\sqrt\lambda}=\tfrac{2\sqrt2}\pi\,\E\int_0^1\sigma_t\,dt .
\end{equation}
Indeed, by Section~\ref{sec:prelim} there are finite-valued simple processes $\sigma^{(j)}\ge0$ with
$v_j=\E\int_0^1(\sigma_t-\sigma^{(j)}_t)^2\,dt\to0$. Let $X^{(j)}=\int\sigma^{(j)}\,dB$. By \eqref{eq:triangle}, by
\eqref{eq:brownian-bound} for the martingale $X-X^{(j)}$ and by It\^o's isometry,
\[
 \limsup_{\lambda\downarrow0}\biggl|\Bigl(\frac{F_X(\lambda)}{\sqrt\lambda}\Bigr)^{1/2}-\Bigl(\frac{F_{X^{(j)}}(\lambda)}{\sqrt\lambda}\Bigr)^{1/2}\biggr|
 \ \le\ \limsup_{\lambda\downarrow0}\Bigl(\frac{F_{X-X^{(j)}}(\lambda)}{\sqrt\lambda}\Bigr)^{1/2}\ \le\ v_j^{1/4} .
\]
We let $j\to\infty$, using Proposition~\ref{prop:steps} and that
$\E\int_0^1\sigma^{(j)}_t\,dt\to\E\int_0^1\sigma_t\,dt$.

\subsection{Proof of Theorem~\ref{thm:coding}}\label{sec:proof1}
Recall that $a_t\,dt$ is the absolutely continuous part of $d[M]_t$, and let $\eta$ be the singular part.

\begin{lemma}\label{lem:split}
After enlarging the filtered probability space by an independent Brownian motion, there are a Brownian motion $B$ and a
martingale $N$ with $N_0=0$ such that
\begin{equation}\label{eq:B}
 M=M_0+\int\sqrt a\,dB+N,\qquad[N,B]=0,\qquad d[N]=\eta .
\end{equation}
Moreover, $F_N(\lambda)=o(\sqrt\lambda)$ as $\lambda\downarrow0$.
\end{lemma}

If $M$ is continuous with $d[M]_t=a_t\,dt$, then $N=0$ and \eqref{eq:B} is the usual representation of $M$ as a stochastic
integral. In general, $N$ collects the jumps and the singular continuous part of $M$. They live on a set of times of
Lebesgue measure zero, which is why they are cheap to describe. The proof is given in Appendix~\ref{app:jumps}.

\begin{proof}[Proof of Theorem~\ref{thm:coding}]
Let $X=\int\sqrt a\,dB$ with $B$ as in \eqref{eq:B}, and let $c=\frac{\sqrt2}\pi A(M)$. By \eqref{eq:ito-price} we have
$F_X(\lambda)/\sqrt\lambda\to2c$. By \eqref{eq:triangle}, by \eqref{eq:brownian-bound} for the constant path $M_0$ and by
Lemma~\ref{lem:split},
\[
 \Bigl|\sqrt{F_M(\lambda)}-\sqrt{F_X(\lambda)}\Bigr|\ \le\ \sqrt{F_{M_0}(\lambda)}+\sqrt{F_N(\lambda)}=o(\lambda^{1/4}) .
\]
Hence also $F_M(\lambda)/\sqrt\lambda\to2c$, and Lemma~\ref{lem:price}, applied to the codes for $M$, gives
$\sqrt R\,D_M(R)\to c$.
\end{proof}

\section{Proof of Theorem~\ref{thm:smb}}\label{sec:proofsmb}
For continuous martingales $dM=\sigma\,dB$ with $\sigma\ge0$ the statement of part (a) is almost a restatement of \cite{BBHK}: then
$A(M)=\E\int\sigma_t\,dt$ is the objective of \eqref{eq:MT}, and existence, uniqueness and the representation of the
optimizer are known. For arbitrary martingales, which may have jumps and a singular part, we write $A(M)$ as the
covariance of $M_1$ and $B_1$, for the Brownian motion $B$ of \eqref{eq:B}. In the case of equality, $M_1$ is then a
function of $M_0$ and $B_1$, by comonotonicity, which leads to the representation \eqref{eq:smbrep} of the Bass
martingale. The statements on the coding complexity follow from Theorem~\ref{thm:coding}.

\subsection{Static formulation of the Bass martingale}\label{sec:smb}
For a probability measure $\rho$ on $\R$ with finite second moment, we set
\[
 \MCov(\rho,\gamma)=\sup\bigl\{\E[YZ]:\ Y\sim\rho,\ Z\sim\gamma\bigr\},
\]
where the supremum is taken over all couplings and $\gamma$ is the standard Gaussian law. This supremum is attained by
the comonotone coupling $Y=T_\rho(Z)$, $T_\rho=F_\rho^{-1}\circ\Phi$, where $F_\rho$ and $\Phi$ denote the distribution
functions of $\rho$ and $\gamma$, respectively, and the comonotone coupling is the unique maximizer; $T_\rho$ is the map
$T$ of Proposition~\ref{prop:talagrand}. For a martingale coupling $\pi$ of $\mu$ and $\nu$
(i.e.\ the law of $(M_0,M_1)$ for a martingale from $\mu$ to $\nu$) we write $\pi_x$ for the conditional law of the
second coordinate given that the first one equals $x$. Then, by \cite[Theorem~2.2]{BBHK},
\begin{equation}\label{eq:static}
 \MT(\mu,\nu)=\sup_\pi\int\MCov(\pi_x,\gamma)\,\mu(dx),
\end{equation}
this supremum is attained by a unique martingale coupling $\pi^*$, and the Bass martingale is
given by
\begin{equation}\label{eq:smbrep}
 M_t=\E\bigl[T_{\pi^*_{M_0}}(B_1)\bigm|M_0,B_t\bigr],
\end{equation}
where $M_0\sim\mu$ is independent of the Brownian motion $B$ with $B_0=0$, see \cite[Remark~2.3]{BBHK}.

\subsection{The mean volatility as a covariance}\label{sec:covariance}
Let $M$ be a martingale, and let $B$ and $N$ be as in \eqref{eq:B}. Since $\E[X_1Y_1]=\E[X,Y]_1$ for square-integrable
martingales $X,Y$ started in $0$, and since $B_1$ is centered and independent of $\mathcal F_0$, we obtain
\begin{equation}\label{eq:covariance}
 \E[M_1B_1]=\E\Bigl[\int\sqrt a\,dB,\,B\Bigr]_1+\E[N,B]_1=\E\int_0^1\sqrt{a_t}\,dt=A(M).
\end{equation}%

\subsection{Proof of part (a)}
Let $M$ be a martingale from $\mu$ to $\nu$ and write $\pi_x$ for the conditional law of $M_1$ given $M_0=x$; then the
law $\pi$ of $(M_0,M_1)$ is a martingale coupling of $\mu$ and $\nu$. Since $B_1\sim\gamma$ is independent of
$\mathcal F_0$, given $M_0=x$ the pair $(M_1,B_1)$ is a coupling of $\pi_x$ and $\gamma$. Hence, by
\eqref{eq:covariance} and \eqref{eq:static},
\begin{equation}\label{eq:covariance-bound}
 A(M)=\E[M_1B_1]\le\int\MCov(\pi_x,\gamma)\,\mu(dx)\le\MT(\mu,\nu).
\end{equation}

\emph{Equality.} Assume that $A(M)=\MT(\mu,\nu)$. Then both inequalities in \eqref{eq:covariance-bound} are equalities. The second
one shows that $\pi=\pi^*$, the unique optimal martingale coupling. The first one shows that for $\mu$-almost every $x$
the coupling of $M_1$ and $B_1$ given $M_0=x$ attains $\MCov(\pi_x,\gamma)$, since the conditional covariances are at
most $\MCov(\pi_x,\gamma)$ and their integrals agree; hence this coupling is comonotone,
i.e.\ $M_1=T_{\pi^*_{M_0}}(B_1)$. Since $B_1-B_t$ is independent of $\mathcal F_t$, we obtain
$M_t=\E[M_1\mid\mathcal F_t]=\E[T_{\pi^*_{M_0}}(B_1)\mid M_0,B_t]$, which is \eqref{eq:smbrep}; hence $M$ is the Bass martingale. Conversely, let $M^*=M_0+\int\sigma\,dB$ be the Bass
martingale, so that $\E\int\sigma_t\,dt=\MT(\mu,\nu)$. Then $a=\sigma^2$, and therefore
$A(M^*)=\E\int|\sigma_t|\,dt\ge\E\int\sigma_t\,dt=\MT(\mu,\nu)$; hence equality holds by \eqref{eq:covariance-bound}. By Theorem~\ref{thm:coding}, the same equality criterion
holds for the coding bound.

\subsection{Proof of part (b)}
By \eqref{eq:covariance} and the Cauchy--Schwarz inequality,
$A(M)=\E[M_1B_1]\le(\E M_1^2)^{1/2}(\E B_1^2)^{1/2}\le\sqrt V$, with equality if and only if $M_1=\sqrt V\,B_1$, i.e.\ $M_t=\E[M_1\mid\mathcal F_t]=\sqrt V\,B_t$ for all $t$. By
Theorem~\ref{thm:coding}, $\lim_{R\to\infty}\sqrt R\,D_M(R)=\tfrac{\sqrt2}\pi A(M)\le\tfrac{\sqrt{2V}}\pi$, with the same
equality criterion. $\square$
\section{A Gantert-type interpretation of the Dereich entropy}\label{sec:entropy}
In this section we prove Theorem~\ref{thm:chain}, show that the Dereich entropy is a specific relative entropy w.r.t.\ the
Poisson--Rayleigh walk, and prove Theorem~\ref{thm:noise}. Section~\ref{sec:delay} contains one more representation of
$h_D$, through delayed information. We use the notation of
Section~\ref{sec:specific}: $M$ is an arbitrary martingale with initial law $\mu$, terminal law $\nu$ and law $Q$, $\mathbb W$ is
Wiener measure with initial law $\mu$, $a_t\,dt$ is the absolutely continuous part of $d[M]_t$, and $\eta$ denotes the
remaining part of the quadratic variation, which is singular w.r.t.\ $dt$ and contains the squared jumps.

\subsection{Proof of Theorem~\ref{thm:chain}}\label{sec:proofchain}
\emph{Mean volatility of a path.} Let $X$ be a square-integrable martingale with $d[X]_t=a_t\,dt+\eta(dt)$, where
$\eta$ is singular w.r.t.\ $dt$, and write $[X](I)$ for the mass of an interval $I$ under $d[X]$. Then, almost surely,
\begin{equation}\label{eq:dual-sqrt}
 \int_0^1\sqrt{a_t}\,dt=\lim_\pi\sum_{I\in\pi}\sqrt{|I|\,[X](I)}=\frac12\inf_k\Bigl\{\int k\,d[X]+\int_0^1k_t^{-1}\,dt\Bigr\},
\end{equation}
where $\pi$ runs through partitions of $(0,1]$ into intervals $I$ of length $|I|$, with mesh tending to $0$, and $k$
through the positive step functions with rational values which are constant on the intervals of a dyadic partition.
Indeed, the function equal to $\sqrt{[X](I)/|I|}$ on each $I\in\pi$ tends to $\sqrt a$ almost everywhere, by the
differentiation theorem for measures, and its squared norm in $L^2(dt)$ is $[X]_1$; hence it converges in $L^1(dt)$.
Along the dyadic partitions the sums decrease, by the Cauchy--Schwarz inequality, and
$\inf_{k>0}\{k\,[X](I)+|I|/k\}=2\sqrt{|I|\,[X](I)}$.

\begin{proof}[Proof of Theorem~\ref{thm:chain}]
Let $(X,Y)$ be a bicausal coupling with $\E[X-Y]_1<\infty$. Then $X$ and $Y$ are martingales w.r.t.\
the common filtration, $Y-Y_0$ is a Brownian motion, and, as $X\sim Q$, we have $d[X]_t=a_t\,dt+\eta(dt)$ with $a$ and
$\eta$ as above. For a positive step function $k$ as in \eqref{eq:dual-sqrt} let
\begin{equation}\label{eq:dual-walk}
 L_k=\int(1-k)\,d[X]+\int_0^1\bigl(1-k_t^{-1}\bigr)\,dt .
\end{equation}
On every interval $I$ on which $k$ is constant, expanding the brackets and using $[Y](I)=|I|$ gives
\[
 [X-Y](I)-(1-k)\,[X](I)-\bigl(1-k^{-1}\bigr)\,|I|=\bigl[\sqrt k\,X-Y/\sqrt k\,\bigr](I)\ \ge\ 0 .
\]
Summing over these intervals, we obtain $[X-Y]_1\ge L_k$ for every $k$; hence, by \eqref{eq:dual-sqrt},
\[
 [X-Y]_1\ \ge\ \sup_kL_k=[X]_1+1-2\int_0^1\sqrt{a_t}\,dt=\int_0^1(\sqrt{a_t}-1)^2\,dt+\eta([0,1]),
\]
and taking expectations, we obtain by Theorem~\ref{thm:noise}(b) that $\mathrm{AW}_{2,\mathrm{qv}}(Q,\mathbb W)^2\ge2h_D(Q\mid\mathbb W)$. For the converse
inequality, we may assume that $(\mathcal F_t)$ is the natural filtration of $M$, made to satisfy the usual conditions,
since $Q$, $a$ and $\eta$ are determined by the path of $M$. Let $B$ be the Brownian motion of \eqref{eq:B} and
set $Y=M_0+B$. Then $Y$ and $M$ are martingales w.r.t.\ the enlarged filtration of Lemma~\ref{lem:split}, and both
natural filtrations are immersed in it: for $M$ since the additional Brownian motion is independent of $M$, and for $Y$
since $Y_0=M_0$ is known at time $0$ and the increments of $B$ after time $t$ are independent of this filtration at time
$t$. By \eqref{eq:B}, $[M,B]_1=\int_0^1\sqrt{a_t}\,dt$, hence equality holds above.
\end{proof}

To second order at $a=1$, the integrands $(\sqrt a-1)^2$ of $2h_D$ and $\frac12(a-1-\log a)$ of $h_G$ both behave like
$\frac14(a-1)^2$; thus it is $2h_D=\mathrm{AW}_{2,\mathrm{qv}}^2$ which agrees with $h_G$ to second order. Yet $2h_D$
and $h_G$ are not ordered: $(\sqrt a-1)^2$ is larger than $\frac12(a-1-\log a)$ for $a=4$ and smaller for
$a=\frac14$.

\subsection{The Gantert-type interpretation}\label{sec:gantert}
Recall that Gantert's entropy $h_G^\circ$ is the lower limit of normalized relative entropies w.r.t.\ the Gaussian random walk, whose steps
over a time $1/n$ are $N(0,1/n)$; a Gaussian step of variance $a/n$ costs
$H(N(0,a/n)\mid N(0,1/n))=\frac12(a-1-\log a)$. The Dereich entropy arises in the same way from a different
reference process.

\emph{The Poisson--Rayleigh walk.} Recall from Figure~\ref{fig:walks2} that $R_n$ is the law of the compound Poisson process whose jump times form a
Poisson process of rate $n$ and whose jumps are $\pm\sqrt{E/n}$, with a fair sign and an exponentially distributed $E$
with mean $1$, all these random variables being independent. The sizes of its jumps are Rayleigh distributed, its
predictable quadratic variation $\langle X\rangle$ grows at the rate $n\cdot\E[E/n]=1$, it is a martingale, and it converges to Brownian motion as
$n\to\infty$. We consider competing walks $P_n$ of the same type in which, at time $t$,
the rate is $n\lambda_t$ and $E$ has mean $m_t$, for predictable processes $\lambda_t,m_t$. Their predictable quadratic variation $\langle X\rangle$
grows at the rate $a_t=\lambda_tm_t$. All the walks start with the same initial law as the
limiting martingale. We use predictable rates and mark laws in the natural filtration of the walk.
At rate zero there are no marks, and the term for the mark distribution is taken to be zero.

\begin{lemma}[One-step identity]\label{lem:onestep}
The relative entropy of $P_n$ with respect to $R_n$ is
\begin{align*}
 H(P_n\mid R_n)&=\E^{P_n}\int_0^1n\,\chi(\lambda_t,m_t)\,dt,\\
 \chi(\lambda,m)&=\lambda\log\lambda-\lambda+1+\lambda(m-1-\log m),
\end{align*}
and for every $a\ge0$,
\[
 \min_{\lambda m=a}\chi(\lambda,m)=\bigl(\sqrt a-1\bigr)^2,\qquad\text{attained at }\lambda=m=\sqrt a .
\]
\end{lemma}

\begin{proof}
Write $K_m$ for the law of $\pm\sqrt{E/n}$ with a fair sign and $E$ exponentially distributed with mean $m$.
Let $\mu^X(dt,dx)$ be the random measure which counts the jumps of $X$ by time and size. Its \emph{compensator} is the
predictable random measure $\nu(dt,dx)$ with $\E\int W\,d\mu^X=\E\int W\,d\nu$ for all nonnegative predictable $W$; loosely
speaking, $\nu(dt,dx)$ is the conditional rate at which a jump of size $dx$ occurs at time $t$, given the past. Under $R_n$ the
jumps arrive at rate $n$ with sizes distributed according to $K_1$, so that $\nu(dt,dx)=n\,dt\,K_1(dx)$. Under $P_n$ the rate is
$n\lambda_t$ and the sizes are distributed according to $K_{m_t}$, so that $\nu(dt,dx)=n\lambda_t\,dt\,K_{m_t}(dx)$.
Let $N$ be the number of jumps of $X$. If $\E^{P_n}N=\infty$, both sides of the identity are infinite: on the
one hand $\chi(\lambda,m)\ge\lambda-(e-1)$ and $\E^{P_n}\int_0^1n\lambda_t\,dt=\E^{P_n}N$; on the other hand, as $N$
is Poisson distributed with mean $n$ under $R_n$, Gibbs' inequality for $P_n$ and the measure
$e^{N\wedge j-n(e-1)}\,dR_n$ gives $H(P_n\mid R_n)\ge\E^{P_n}(N\wedge j)-n(e-1)$ for every $j$. Otherwise
$P_n\ll R_n$, since, given the past, the time and the mark of the next jump have densities w.r.t.\ those under $R_n$, and
the density of a marked point process \cite[Theorem~III.5.43]{JS} is
\[
 \log\frac{dP_n}{dR_n}=\sum_{t\le1:\,\Delta X_t\ne0}\log\Bigl(\lambda_t\,\frac{dK_{m_t}}{dK_1}(\Delta X_t)\Bigr)
 -\int_0^1n(\lambda_t-1)\,dt .
\]
Under $P_n$, the expectation of the sum is that of the integral of the summand against the compensator; the
negative parts have expectation at most $n/e$, as $u\log^-u\le1/e$ for the density $u=\lambda_t\,dK_{m_t}/dK_1$, and
$\E^{P_n}\int_0^1n\lambda_t\,dt=\E^{P_n}N<\infty$. Hence
\[
 H(P_n\mid R_n)=\E^{P_n}\int_0^1n\Bigl(\lambda_t\log\lambda_t-\lambda_t+1+\lambda_t\,H\bigl(K_{m_t}\bigm|K_1\bigr)\Bigr)\,dt .
\]
As the signs are fair under both laws, $H(K_m\mid K_1)$ is the relative entropy of an exponential law with mean $m$
w.r.t.\ one with mean $1$; the logarithm of the ratio of their densities at $x$ is $-\log m+(1-\frac1m)x$, which has
mean $m-1-\log m$ under the law with mean $m$. Concerning the minimum, for $a=\lambda m>0$ we have
$\chi(\lambda,m)-(\sqrt a-1)^2=2\bigl(\lambda\log(\lambda/\sqrt a)-\lambda+\sqrt a\bigr)\ge0$, since $y\log y\ge y-1$
for $y=\lambda/\sqrt a$, with equality if and only if $\lambda=\sqrt a$. For $a=0$ we suppress the jumps, at cost $1$, and may put $m=0$ by convention.
\end{proof}

Thus the cheapest way for the Poisson--Rayleigh walk to produce the rate $a$ of $\langle X\rangle$ is to multiply both the
frequency of the jumps and their mean squared size by $\sqrt a$, at the cost $(\sqrt a-1)^2$ per unit of $n$.

\begin{proposition}\label{prop:gantert-type}
Let $Q$ be the law of $dX_t=\sqrt{a(t,X_t)}\,dB_t$, where $a$ is a continuous function which is bounded and bounded away
from $0$. Then the walks $P_n$ with $\lambda_t=m_t=\sqrt{a(t,X_{t-})}$, where $X$ denotes the path of the walk,
converge weakly to $Q$, and
\[
 \lim_{n\to\infty}\frac1n\,H(P_n\mid R_n)=\E^Q\int_0^1\bigl(\sqrt{a(t,X_t)}-1\bigr)^2\,dt=2h_D(Q\mid\mathbb W).
\]
\end{proposition}

\begin{proof}
As $P_n$ and $Q$ are mixtures over the initial value with the same mixing law, we may assume that the initial law is a
Dirac mass. Let $\bar a=\sup a$. In the notation of the proof of Lemma~\ref{lem:onestep}, under $P_n$ the jumps of $X$
have the compensator $n\lambda_t\,dt\,K_{m_t}(dx)$, where $\lambda_t=m_t=\sqrt{a(t,X_{t-})}$, $\int x^2\,dK_m=m/n$ and
$\int x^4\,dK_m=2m^2/n^2$. Hence $X$ is a square-integrable martingale with $d\langle X\rangle_t=a(t,X_{t-})\,dt$, and for
every interval $I=(u,u+h]$ the second moment of $[X](I)-\langle X\rangle(I)$ is
$\E^{P_n}\int_I2a(t,X_{t-})^{3/2}\,dt/n\le2\bar a^{3/2}h/n$. By the Burkholder--Davis--Gundy inequality for $p=4$
\cite[Theorem~1.1]{MR}, with a constant $C$ depending on $\bar a$,
\[
 \E^{P_n}\sup_{t\in I}|X_t-X_u|^4\ \le\ C\,\E^{P_n}[X](I)^2\ \le\ C\,(h^2+h/n).
\]
Covering $[0,1]$ by $1/h$ such intervals, we see that $X$ oscillates by more than $\eps$ on one of them with probability
at most $C\eps^{-4}(h+1/n)$, and for $h=1$ the display bounds $\sup_t|X_t-X_0|$ in $L^4$. Hence the laws $P_n$ are
tight, and their limit points are concentrated on continuous paths \cite[Proposition~VI.3.26]{JS}. The same bound makes $X_t-X_0$ and $(X_t-X_0)^2-\int_0^ta(s,X_{s-})\,ds$ uniformly
integrable, so that their martingale properties under $P_n$, tested against bounded continuous functions of finitely
many earlier levels, pass to every limit point $P$. Thus, under $P$, the path is a continuous martingale with
$d\langle X\rangle_t=a(t,X_t)\,dt$, i.e.\ $P$ solves the martingale problem for $a$. This martingale problem is well
posed \cite[Theorem~7.2.1]{SV}, since $a$ is bounded, continuous and bounded away from $0$; hence $P=Q$, and $P_n\to Q$
weakly. By Lemma~\ref{lem:onestep}, as $\chi(\lambda_t,m_t)=(\sqrt{a(t,X_{t-})}-1)^2$,
\[
 \frac1nH(P_n\mid R_n)=\E^{P_n}\int_0^1\bigl(\sqrt{a(t,X_t)}-1\bigr)^2\,dt ,
\]
where we used that $X_t=X_{t-}$ for all but countably many $t$. The integrand is a bounded function of the path which is
continuous at every continuous path, and $Q$ is concentrated on continuous paths; hence the right-hand side converges to
$\E^Q\int_0^1(\sqrt{a(t,X_t)}-1)^2\,dt$, which equals $2h_D(Q\mid\mathbb W)$ by \eqref{eq:dereich-identity}.
\end{proof}

By Lemma~\ref{lem:onestep}, every walk of this type satisfies the bound
$\frac1nH(P_n\mid R_n)\ge\E^{P_n}\int_0^1(\sqrt{a_t}-1)^2\,dt$, where $a_t=\lambda_tm_t$. The factor $\frac12$ between
$h_D$ and this bound is the one of Gantert's entropy: changing only the size of the marks, i.e.\ $\lambda=1$ and $m=a$,
costs $\chi(1,a)=a-1-\log a$, twice the cost of a Gaussian step, since a Rayleigh mark is the length of a
two-dimensional Gaussian vector. The following asymptotic lower bound holds for every approximation of $Q$ by
square-integrable martingale laws, not only by walks of this type; here $R_n$ starts in the initial law of $Q$.

\begin{proposition}\label{prop:rayleigh-lower}
Let $Q$ be the law of a continuous square-integrable martingale, and let $P_n$ be laws on $D[0,1]$ under which the
coordinate process $X$ is a square-integrable martingale. If $P_n\to Q$ weakly, then
\[
 \liminf_{n\to\infty}\frac1n\,H(P_n\mid R_n)\ \ge\ 2h_D(Q\mid\mathbb W).
\]
\end{proposition}

The idea is to test the relative entropy with exponential martingales of $R_n$ which tilt the size of the marks by
a constant factor on each interval of a fixed partition, and to choose the best of finitely many such tilts after
seeing the path. This turns Lemma~\ref{lem:onestep} into a lower bound which only involves the masses of $[X]$ on these
intervals, and these masses converge in law.

\begin{proof}
We may assume that the lower limit is finite and, passing to a subsequence, that it is a limit and that
$H(P_n\mid R_n)<\infty$ for all $n$. Then $P_n\ll R_n$, so that under $P_n$ the path has finitely many jumps and $[X]$ is
the sum of its squared jumps. If $F$ is a random variable which is bounded from below and satisfies $\E^Re^F\le1$, then
$H(P\mid R)\ge\E^PF$, by Gibbs' inequality for $P$ and the measure $e^F\,dR$.

\emph{Tests.} For a positive step function $k$ as in \eqref{eq:dual-sqrt}, let $L_k$ be as in \eqref{eq:dual-walk},
the lower bound for the transport cost in the proof of Theorem~\ref{thm:chain}. For the walk with $\lambda_t=m_t=1/k_t$, the summands in the density formula in the proof of Lemma~\ref{lem:onestep}
are $\log\bigl(\lambda_t\frac{dK_{m_t}}{dK_1}(\Delta X_t)\bigr)=(1-k_t)\,n(\Delta X_t)^2$, and the integral term is
$n\int_0^1(1-k_t^{-1})\,dt$. Thus this walk has the density $e^{nL_k}$ w.r.t.\ $R_n$, and $\E^{R_n}e^{nL_k}=1$. Take
finitely many such $k^1,\dots,k^N$, one of which is the constant $1$. Then $F=n\max_{j\le N}L_{k^j}-\log N$ is bounded
from below by $-\log N$, and $\E^{R_n}e^F\le1$, as the maximum of the exponentials is at most their sum; hence
\begin{equation}\label{eq:rayleigh-list}
 \frac1nH(P_n\mid R_n)\ \ge\ \E^{P_n}\max_{j\le N}L_{k^j}-\frac{\log N}n .
\end{equation}
The single test $k=\frac12$, with $F=nL_k\ge-n$, gives $\E^{P_n}[X]_1\le2+\frac2nH(P_n\mid R_n)$, which is bounded
in $n$.

\emph{Convergence of the masses.} As $\E^{P_n}\sup_t|\Delta X_t|\le(\E^{P_n}[X]_1)^{1/2}$ is bounded, the laws of
$(X,[X])$ under $P_n$ converge to the law of $(X,[X])$ under $Q$ \cite[Corollary~VI.6.30]{JS}. As the limit is
continuous, the masses of $[X]$ on finitely many intervals under $P_n$ converge in law to those under $Q$.

\emph{Passage to the limit.} The maximum in \eqref{eq:rayleigh-list} is a nonnegative continuous function of finitely
many masses of $[X]$, hence $\lim_n\frac1nH(P_n\mid R_n)\ge\E^Q\max_{j\le N}L_{k^j}$. Exhausting the countably many step
functions $k$ by finite lists, monotone convergence and \eqref{eq:dual-sqrt} yield
\[
 \lim_{n\to\infty}\frac1nH(P_n\mid R_n)\ \ge\ \E^Q\sup_kL_k=1+\E^Q[X]_1-2A(X)=2h_D(Q\mid\mathbb W).
\]
\end{proof}

Proposition~\ref{prop:rayleigh-lower} concerns the whole path. Its analogue for the values on the time grid, which
suffice in Gantert's definition \eqref{eq:gantert-grid}, fails. For instance, for $M=5B$ we have $2h_D(Q\mid\mathbb W)=16$,
while the relative entropy of the law of $(M_{i/n})_{i\le n}$ w.r.t.\ the law of $(X_{i/n})_{i\le n}$ under $R_n$ is
less than $12\,n$. Indeed, both processes have independent stationary increments, so this relative entropy is $n$
times the relative entropy of $N(0,25)$ w.r.t.\ the law of $\sum_{k\le N}\pm\sqrt{E_k}$, where $N$ is Poisson with
mean $1$. This law is at least $\frac1{2e}f*f$, where $f(z)=|z|e^{-z^2}$ is the density of $\pm\sqrt{E_1}$ and
$\frac1{2e}$ is the probability of $\{N=2\}$. Let $(Z_1,Z_2)$ be a centered Gaussian vector with $\E Z_1^2=\E Z_2^2=\frac{13}2$
and $\E Z_1Z_2=6$, so that $Z_1+Z_2\sim N(0,25)$. By the data processing inequality for $(z_1,z_2)\mapsto z_1+z_2$, the
relative entropy is at most
\[
 1+\log2+H\bigl(\mathcal L(Z_1,Z_2)\bigm|f\otimes f\bigr)=14+\log2-\log(5\pi e)-2\,\E\log|Z_1|\ <\ 12,
\]
since $-\log f(z)=z^2-\log|z|$, the entropy of $(Z_1,Z_2)$ is $\log(5\pi e)$ (the determinant of its covariance matrix
is $\frac{25}4$), and $-\E\log|Z_1|\le2/\sqrt{13\pi}$, as the density of $Z_1$ is at most $1/\sqrt{13\pi}$.

\subsection{The noise theorem and its proof}\label{sec:noise}
We use the notation of Section~\ref{sec:specific}; in particular, $Y_n^\tau$ denotes the noisy increments
\eqref{eq:noisy-observations}, with the convention $Z_n=-Z_0$, and $Q_n^\tau$, $\mathbb W_n^\tau$ denote the laws of
$(M_0,Y_n^\tau(M))$ and $(W_0,Y_n^\tau(W))$. For a random vector $Y$ with density $p$ we write $\mathrm h(Y)=-\int p\log p$ for
its differential entropy, and $\mathrm h(Y\mid X)$ for the mean of the differential entropies of the conditional laws of $Y$
given $X$. Note that $Y_n^\tau(0)$ is the noise alone.

The martingale $M$ may have jumps, a singular part $\eta$ of $d[M]$ and a random initial value. Set $s_t=\sqrt{a_t}$,
$V=\E(M_1-M_0)^2$ and
\[
 \psi_c(s)=\operatorname{arsinh}\Bigl(\frac1{2c}\Bigr)-\operatorname{arsinh}\Bigl(\frac s{2c}\Bigr)+\frac{s^2-1}{2\sqrt{1+4c^2}},
 \qquad c>0 .
\]

\begin{theorem}[Brownian motion plus noise]\label{thm:noise}\leavevmode
\begin{itemize}
 \item[(a)] If $\tau_n=c/\sqrt n$ with $0<c<\infty$, then
 \begin{equation}\label{eq:noisec}
  \frac1n\,H\bigl(Q_n^{\tau_n}\bigm|\mathbb W_n^{\tau_n}\bigr)\ \longrightarrow\ \E\Bigl[\int_0^1\psi_c(s_t)\,dt+\frac{\eta([0,1])}{2\sqrt{1+4c^2}}\Bigr].
 \end{equation}%
 As $c\downarrow0$, $\psi_c(s)$ increases to $\frac12(s^2-1-2\log s)$, and as $c\to\infty$, $2c\,\psi_c(s)\to\frac12(s-1)^2$. In
 particular,
 \begin{equation}\label{eq:noise-hG}
  \lim_{c\downarrow0}\lim_{n\to\infty}\frac1nH\bigl(Q_n^{c/\sqrt n}\bigm|\mathbb W_n^{c/\sqrt n}\bigr)=h_G(Q\mid\mathbb W).
 \end{equation}
 \item[(b)] If $\sqrt n\,\tau_n\to\infty$ and $\tau_n/\sqrt n\to0$, for instance $\tau_n=n^{-1/4}$, then
 \begin{gather}
  \frac{2\tau_n}{\sqrt n}\Bigl[\mathrm h\bigl(Y_n^{\tau_n}(M)\bigm|M_0\bigr)-\mathrm h\bigl(Y_n^{\tau_n}(0)\bigr)\Bigr]\ \longrightarrow\ A(M),\label{eq:noisea}\\
  \frac{2\tau_n}{\sqrt n}\,H\bigl(Q_n^{\tau_n}\bigm|\mathbb W_n^{\tau_n}\bigr)\ \longrightarrow\ h_D(Q\mid\mathbb W)=\frac12\,\E\Bigl[\int_0^1(s_t-1)^2\,dt+\eta([0,1])\Bigr].\label{eq:noiseb}
 \end{gather}%
\end{itemize}
\end{theorem}

\begin{remark}\label{rem:noise}
The bracket in \eqref{eq:noisea} is the mutual information between the increments and the noisy increments, given $M_0$. Thus the
mean volatility is the normalized information which the noisy observations carry about the path. We
emphasize that neither transition densities nor ellipticity are needed, and that \eqref{eq:noiseb} is finite also if
the terminal law of $M$ is singular.
\end{remark}

\emph{Strategy of the proof.} By the convention $Z_n=-Z_0$, the law of the noise in \eqref{eq:noisy-observations} is invariant
under the shift $(y_1,\dots,y_n)\mapsto(-y_n,y_1,\dots,y_{n-1})$, and so is the law of the increments of a Brownian motion. This
symmetry has three consequences: the information which the noisy increments carry about a Brownian path has a closed form; no
martingale with the same $V$ gives more information; and in the comparison with Brownian motion all increments have the same
weight, so that only $V$ enters. General volatilities are then reached by approximation, as in
Section~\ref{sec:proofcoding}.

\emph{Notation.} Let $\Theta(y_1,\dots,y_m)=(-y_m,y_1,\dots,y_{m-1})$ be this shift on $\R^m$. It is orthogonal, and its
eigenvalues are the $m$ roots $\zeta$ of $\zeta^m=-1$; in particular, $\mathrm{Id}-\Theta$ is invertible. The increments of a path
$X$ determine its values on the grid up to a constant. We choose this constant such that the values at the two endpoints are
opposite, as in Appendix~\ref{app:brownian-code} and as for the sequence $Z_0,\dots,Z_n$, and write $X^n=\bigl(X_{i/n}-\frac12(X_0+X_1)\bigr)_{i=1}^n$. With
the standard normal vector $Z=(Z_1,\dots,Z_n)$ we then have
\begin{equation}\label{eq:noise-levels}
 Y_n^\tau(X)=(\mathrm{Id}-\Theta)\bigl(X^n+\tau Z\bigr).
\end{equation}
Thus the noisy increments carry the same information as $X^n+\tau Z$, where the errors are independent.

We write the noise level as
$\tau_n=b/\sqrt n$; in (a) we have $b=c$, and in (b) we have $b\to\infty$ and $b/n\to0$. For a square-integrable random
vector $U\in\R^n$ and a standard normal vector $Z\in\R^n$ independent of $U$, let
\[
 I_n(U;b)=I\bigl(U;U+bZ/\sqrt n\bigr)=\mathrm h\bigl(U+bZ/\sqrt n\bigr)-\mathrm h\bigl(bZ/\sqrt n\bigr)
\]
and $L_n(U;b)=\frac{2b}n\,I_n(U;b)$. For $b\in(0,\infty)$ and $s\ge0$ let
\[
 g_b(s)=2b\operatorname{arsinh}\frac s{2b},\qquad g_{b,n}(s)=\frac{2b}n\log\cosh\Bigl(n\operatorname{arsinh}\frac s{2b}\Bigr),
\]
and let $g_\infty(s)=s$. Then $g_b$ is increasing and $1$-Lipschitz, $g_b\to g_c$ locally uniformly as
$b\to c\in(0,\infty]$, $g_c'(1)=(1+1/(4c^2))^{-1/2}$ and $g_\infty'(1)=1$. Since $x-\log2\le\log\cosh x\le x$ for $x\ge0$, we
have $g_b(s)-\frac{2b}n\log2\le g_{b,n}(s)\le g_b(s)\le s$. Moreover,
$g_{b,n}'(1)=g_b'(1)\tanh\bigl(n\operatorname{arsinh}\frac1{2b}\bigr)$. Hence, if $b\to c$ and $b/n\to0$, then
$g_{b,n}(1)\to g_c(1)$ and $g_{b,n}'(1)\to g_c'(1)$.

Let $Y=Y_n^{\tau_n}(M)$, let $p(\cdot\mid M^n)$ be the conditional density of $Y$ given $M^n$, and let $w$ be the density of
$Y_n^{\tau_n}(W)$, which is independent of $W_0$. Splitting $\log\frac{p(Y\mid M^n)}{w(Y)}$ at the conditional density of $Y$
given $M_0$ gives
\begin{equation}\label{eq:noise-split}
 \frac{2b}n\,\E\log\frac{p(Y\mid M^n)}{w(Y)}=\frac{2b}n\,I(M^n;Y\mid M_0)+\frac{2b}n\,H\bigl(Q_n^{\tau_n}\bigm|\mathbb W_n^{\tau_n}\bigr).
\end{equation}
Here $I(M^n;Y\mid M_0)$ is the bracket in \eqref{eq:noisea}. If $M_0$ is deterministic, the first term on the right-hand side is
$L_n(M^n;b)$, by \eqref{eq:noise-levels}.

\begin{lemma}\label{lem:noise-shift}
Let $b\in(0,\infty)$, $n\ge1$ and $\tau_n=b/\sqrt n$.
\begin{itemize}
 \item[(a)] Let $B$ be a Brownian motion, $s\ge0$, $m\ge1$ and $U_i=s\bigl(B_{i/n}-\frac12(B_0+B_{m/n})\bigr)$ for
 $i\le m$. If $Z\in\R^m$ is standard normal and independent of $B$, then
 \[
  I(U;U+\tau_nZ)=\log\cosh\Bigl(m\operatorname{arsinh}\frac s{2b}\Bigr).
 \]
 \item[(b)] Every martingale $X$ with $\E(X_1-X_0)^2=s^2$ satisfies $L_n(X^n;b)\le g_{b,n}(s)\le s$.
 \item[(c)] For every martingale $M$, the left-hand side of \eqref{eq:noise-split} equals
 $g_{b,n}(1)+\frac12g_{b,n}'(1)(V-1)$.
\end{itemize}
\end{lemma}

By (c) and \eqref{eq:noise-split}, for every martingale $M$, every $n$ and every noise level $\tau_n=b/\sqrt n$,
\begin{equation}\label{eq:noise-exact}
 \frac{2b}n\,H\bigl(Q_n^{\tau_n}\bigm|\mathbb W_n^{\tau_n}\bigr)=g_{b,n}(1)+\tfrac12g_{b,n}'(1)(V-1)-\frac{2b}n\,I(M^n;Y\mid M_0).
\end{equation}
As $g_{b,n}(1)=L_n(W^n;b)$ by (a), this contains \eqref{eq:noise-deficit}.

\begin{proof}
We apply $\mathrm{Id}-\Theta$ to the observations in (a) and (b), which does not change mutual informations. As in
\eqref{eq:noise-levels}, this turns $X^n$ and $U$ into the vectors of the increments of $X$ and of $sB$. The noise then has the
covariance matrix $\tau_n^2C_0$, where for $s\ge0$
\[
 C_s=\frac{s^2}{b^2}\,\mathrm{Id}+(\mathrm{Id}-\Theta)(\mathrm{Id}-\Theta)^\top=\Bigl(\frac{s^2}{b^2}+2\Bigr)\mathrm{Id}-\Theta-\Theta^\top .
\]

(a) The increments of $sB$ are independent with variance $s^2/n=\tau_n^2s^2/b^2$, so that the observation has the covariance
matrix $\tau_n^2C_s$. Let $\kappa=\operatorname{arsinh}\frac s{2b}$. As $s^2/b^2+2=4\sinh^2\kappa+2=e^{2\kappa}+e^{-2\kappa}$,
\begin{align*}
 C_s&=e^{2\kappa}\bigl(\mathrm{Id}-e^{-2\kappa}\Theta\bigr)\bigl(\mathrm{Id}-e^{-2\kappa}\Theta\bigr)^\top,\\
 \det C_s&=e^{2m\kappa}\bigl(1+e^{-2m\kappa}\bigr)^2=4\cosh^2(m\kappa),
\end{align*}
since $\prod_\zeta(1-r\zeta)=1+r^m$ for $r\ge0$. Thus $I(U;U+\tau_nZ)=\frac12\log\frac{\det C_s}{\det C_0}=\log\cosh(m\kappa)$.

(b) Let $m=n$. The increments of $X$ are centered and uncorrelated. Hence they have a covariance matrix $\tau_n^2\Lambda$ with
$\Lambda$ diagonal and $\tr\Lambda=s^2/\tau_n^2=ns^2/b^2$. By the maximality of the Gaussian law,
$2I_n(X^n;b)\le\log\det(\Lambda+C_0)-\log\det C_0$. The map $\Theta$ commutes with $C_0$, and
$\Theta^k\Lambda\Theta^{-k}$ is the diagonal matrix with the cyclically shifted entries of $\Lambda$, so that the average of these
matrices over $0\le k<n$ is $\frac{s^2}{b^2}\mathrm{Id}$. By the concavity of $\log\det$,
\[
 \log\det(\Lambda+C_0)=\frac1n\sum_{k<n}\log\det\bigl(\Theta^k\Lambda\Theta^{-k}+C_0\bigr)\ \le\ \log\det C_s .
\]
By (a) with $m=n$ this gives $L_n(X^n;b)\le g_{b,n}(s)$.

(c) Let $m=n$ and let $\Lambda$ be as in (b) for $X=M$, so that $\tr\Lambda=nV/b^2$. The densities $p(\cdot\mid M^n)$ and $w$ are
Gaussian with the covariance matrices $\tau_n^2C_0$ and $\tau_n^2C_1$, and $Y$ is centered with covariance matrix
$\tau_n^2(\Lambda+C_0)$. Hence the left-hand side of \eqref{eq:noise-split} equals $\frac bn\tr(C_1^{-1}\Lambda)$ plus a constant
which depends only on $n$ and $b$. As $C_1^{-1}$ commutes with $\Theta$, all its diagonal entries are equal, i.e.\ all increments
of $M$ have the same weight. Since $\Lambda$ is diagonal, the left-hand side of \eqref{eq:noise-split} is therefore an affine
function of $V$, the same for all martingales.

To identify this function we take $M=sB$, so that $V=s^2$. As relative entropy is nonnegative, \eqref{eq:noise-split} and (a)
show that the function is at least $g_{b,n}(s)$ at $V=s^2$, with equality for $s=1$. Hence, as in the heuristics for
\eqref{eq:dereich-identity}, it is the tangent to $V\mapsto g_{b,n}(\sqrt V)$ at $V=1$, which is
$g_{b,n}(1)+\frac12g_{b,n}'(1)(V-1)$.
\end{proof}

\emph{Adding two signals.}
For square-integrable random vectors $U,U'$ in $\R^n$, defined on the same probability
space, we have the analogue of \eqref{eq:triangle},
\begin{equation}\label{eq:noise-triangle}
 \Bigl|\sqrt{L_n(U;b)}-\sqrt{L_n(U';b)}\Bigr|\ \le\ \sqrt{L_n(U-U';b)} .
\end{equation}
Indeed, let $f_U(r)=I(U;\sqrt r\,U+Z)$, so that $L_n(U;b)=\frac{2b}nf_U(n/b^2)$. Two observations $\sqrt rU+Z'$ and
$\sqrt{r'}U+Z''$ with independent noises are, after a rotation, the single observation $\sqrt{r+r'}\,U+Z$ together with
an independent noise. Hence $f_U(r+r')-f_U(r)=\mathrm h(\sqrt{r'}U+Z''\mid\sqrt rU+Z')-\mathrm h(Z'')$. This decreases in
$r$, since an observation with a smaller $r$ is obtained from one with a larger $r$ by scaling and adding independent
noise, and conditioning on less information increases the entropy. Thus $f_U$ is concave with $f_U(0)=0$, so that
$f_U(r')/r'\le f_U(r)/r$ for $r'\ge r$. Now observe $U$ and $U'$ separately, with independent noises of variances
$\tau_1^2$ and $\tau_2^2=\tau^2-\tau_1^2$ in each coordinate. The sum of the two observations is an observation of
$U+U'$ with noise variance $\tau^2$, so data processing and the subadditivity of $\mathrm h$ give, for $r=\tau^{-2}$,
\[
 f_{U+U'}(r)\ \le\ f_U\bigl(\tau_1^{-2}\bigr)+f_{U'}\bigl(\tau_2^{-2}\bigr)\ \le\ \frac{\tau^2}{\tau_1^2}f_U(r)+\frac{\tau^2}{\tau_2^2}f_{U'}(r) .
\]
Minimizing over $\tau_1$ gives $\sqrt{f_{U+U'}(r)}\le\sqrt{f_U(r)}+\sqrt{f_{U'}(r)}$. Applied to $U=(U-U')+U'$ and to
$U'=(U'-U)+U$, this gives \eqref{eq:noise-triangle}.

\begin{proposition}[Information in the noisy observations]\label{prop:noise-info}
If $b\to c\in(0,\infty]$ and $b/n\to0$, then for every martingale $M$
\begin{equation}\label{eq:noise-step1}
 L_n(M^n;b)\ \longrightarrow\ \E\int_0^1g_c(s_t)\,dt .
\end{equation}
\end{proposition}

\begin{proof}
\emph{Simple integrands.} Let $M=\int\sigma\,dB$ with $\sigma=\sigma_k$ on $(t_k,t_{k+1}]$, where $0=t_0<\dots<t_K=1$ are
deterministic and the $\sigma_k$ are $\mathcal F_{t_k}$-measurable random variables with finitely many values. We may move
the times $t_k$ to the next grid points $t_k^n=\lceil nt_k\rceil/n$: this changes $M$ by a martingale whose terminal value
has the second moment $O(1/n)$, and by \eqref{eq:noise-triangle} and Lemma~\ref{lem:noise-shift}(b) it changes
$\sqrt{L_n(M^n;b)}$ by $O(n^{-1/4})$. Let $m_k=n(t^n_{k+1}-t^n_k)$, which is positive for large $n$. We observe each block relative to the mean of its own
endpoint values: let $U\in\R^n$ have the blocks
$U^{(k)}=\bigl(M_{i/n}-\frac12(M_{t^n_k}+M_{t^n_{k+1}})\bigr)_{t^n_k<i/n\le t^n_{k+1}}$, and let
$\widetilde Y^{(k)}=U^{(k)}+\tau_nZ^{(k)}$ be the corresponding blocks of $U+\tau_nZ$. Given $\sigma_k$, the block $U^{(k)}$ is
independent of the earlier blocks and coefficients, and $U+\tau_nZ$ depends on $(\sigma,U)$ only through $U$. Hence
\eqref{eq:chronological} gives $\sum_kI(U^{(k)};\widetilde Y^{(k)}\mid\sigma_k)\le I_n(U;b)$. Conversely,
$\mathrm h(U+\tau_nZ)\le H(\sigma)+\sum_k\mathrm h(\widetilde Y^{(k)}\mid\sigma_k)$, since conditioning on $\sigma$
decreases $\mathrm h$ by at most $H(\sigma)$ and by the subadditivity of $\mathrm h$; thus
$I_n(U;b)\le H(\sigma)+\sum_kI(U^{(k)};\widetilde Y^{(k)}\mid\sigma_k)$. By Lemma~\ref{lem:noise-shift}(a) with $m=m_k$ and
$s=|\sigma_k|$, and since $x-\log2\le\log\cosh x\le x$,
\[
 \frac{2b}n\,I\bigl(U^{(k)};\widetilde Y^{(k)}\bigm|\sigma_k\bigr)=\frac{m_k}n\,\E g_b(|\sigma_k|)+O(b/n)
 \ \longrightarrow\ (t_{k+1}-t_k)\,\E g_c(|\sigma_k|).
\]
As $H(\sigma)<\infty$ and $b/n\to0$, we obtain $L_n(U;b)\to\E\int_0^1g_c(|\sigma_t|)\,dt$. Finally, the vector $M^n-U$ takes only
one random value on each block. Hence its covariance matrix has rank at most $K$, and its trace is $O(n)$. By the maximality
of the Gaussian law, $L_n(M^n-U;b)\le\frac{bK}n\log\bigl(1+O(n^2/b^2)\bigr)\to0$, and \eqref{eq:noise-triangle} proves
\eqref{eq:noise-step1} for simple integrands.

\emph{General martingales.} By Lemma~\ref{lem:split}, $M=M_0+\int\sqrt a\,dB+N$. The vector $M^n$ is the same for $M$ and
$M-M_0$, and $L_n(N^n;b)\to0$ by Lemma~\ref{lem:singular}(b). By \eqref{eq:noise-triangle} we may therefore assume that $M=\int\sqrt a\,dB$. By
Section~\ref{sec:prelim} there are simple integrands $\sigma^{(j)}\ge0$ as above with
$\xi_j^2=\E\int_0^1(s_t-\sigma^{(j)}_t)^2\,dt\to0$. Let $M^{(j)}=\int\sigma^{(j)}\,dB$. By \eqref{eq:noise-triangle} and by
Lemma~\ref{lem:noise-shift}(b) for the martingale $M-M^{(j)}$,
\[
 \Bigl|\sqrt{L_n(M^n;b)}-\sqrt{L_n\bigl((M^{(j)})^n;b\bigr)}\Bigr|\ \le\ \sqrt{\xi_j}\qquad\text{for all }n .
\]
By the first part, $L_n((M^{(j)})^n;b)$ converges to $\E\int_0^1g_c(\sigma^{(j)}_t)\,dt$ as $n\to\infty$, and this limit
differs from $\E\int_0^1g_c(s_t)\,dt$ by at most $\xi_j$, as $g_c$ is $1$-Lipschitz. Letting first $n\to\infty$ and then $j\to\infty$, we obtain
\eqref{eq:noise-step1}.
\end{proof}

\begin{proof}[Proof of Theorem~\ref{thm:noise}]
Let $b\to c\in(0,\infty]$ and $b/n\to0$. We first show that
\begin{multline}\label{eq:noise-limit}
 \frac{2b}n\,H\bigl(Q_n^{\tau_n}\bigm|\mathbb W_n^{\tau_n}\bigr)\\
 \longrightarrow\ \E\Bigl[\int_0^1\Bigl(g_c(1)+\tfrac12g_c'(1)(s_t^2-1)-g_c(s_t)\Bigr)dt+\tfrac12g_c'(1)\,\eta([0,1])\Bigr].
\end{multline}
If $M_0$ is deterministic, the last term in \eqref{eq:noise-exact} is $L_n(M^n;b)$, and \eqref{eq:noise-limit} follows from
\eqref{eq:noise-step1}, since $V=\E\int_0^1s_t^2\,dt+\E\eta([0,1])$. In general we condition on $M_0=x$. Then $M$ is a martingale
with $V_x=\E[(M_1-M_0)^2\mid M_0=x]$ in place of $V$, and $W$ is a Brownian motion started in $x$. Since $M_0$ and $W_0$ have the same law, both sides of
\eqref{eq:noise-limit} are the means w.r.t.\ $\mu(dx)$ of the corresponding expressions for these martingales. By
\eqref{eq:noise-exact}, the expressions on the left lie between $0$ and $1+\frac12V_x$, and $\int V_x\,\mu(dx)=V<\infty$. Hence
\eqref{eq:noise-limit} follows by dominated convergence. The integrand in \eqref{eq:noise-limit} is the gap between the concave
function $a\mapsto g_c(\sqrt a)$ and its tangent at $a=1$, evaluated at $a=s_t^2$.

(a) For $b=c<\infty$ we divide by $2c$. Since $g_c(s)/(2c)=\operatorname{arsinh}(s/(2c))$ and
$g_c'(1)/(4c)=1/(2\sqrt{1+4c^2})$, this is \eqref{eq:noisec}. For $M=x+sB$, more noise can only decrease the relative
entropy, by the data processing inequality, hence $\psi_c(s)$ decreases in $c$. As $c\downarrow0$, it tends to
$\frac12(s^2-1-2\log s)$ (to $+\infty$ for $s=0$), since $\operatorname{arsinh}u=\log(2u)+o(1)$ as $u\to\infty$, and monotone
convergence gives \eqref{eq:noise-hG}. As $c\to\infty$,
$2c\,\psi_c(s)=g_c(1)-g_c(s)+\frac12g_c'(1)(s^2-1)\to1-s+\frac12(s^2-1)=\frac12(s-1)^2$.

(b) For $c=\infty$ the integrand in \eqref{eq:noise-limit} is $\frac12(s_t-1)^2$, which gives \eqref{eq:noiseb}. The left-hand side
of \eqref{eq:noisea} is $\frac{2b}nI(M^n;Y\mid M_0)$. By \eqref{eq:noise-exact} and \eqref{eq:noiseb} it tends to
$\frac{V+1}2-h_D(Q\mid\mathbb W)=A(M)$.
\end{proof}

\begin{remark}[Why the noise]\label{rem:why-noise}
Without noise, and for $M=x+sB$ with a constant $s>0$, the increments are independent, and
$\frac1nH(Q_n\mid\mathbb W_n)=\frac12(s^2-1-2\log s)$ for every $n$. This is Gantert's integrand
$\frac12(a-1-\log a)$ at $a=s^2$, and no normalization which does not depend on $s$ turns it into $\frac12(s-1)^2$. The
noise interpolates between the two. Near $a=1$ the relative entropy rate $\psi_c(\sqrt a)$ is quadratic with second derivative
$\frac{1+2c^2}{2(1+4c^2)^{3/2}}$ at $a=1$, the Fisher information for $a$ per observation; this agrees with the local
asymptotic normality result of Gloter and Jacod \cite[Theorem~2.1 and (2.5)]{GJ} for noise levels with $n\tau_n^2\to c^2$.
\end{remark}

\subsection{Delayed information}\label{sec:delay}

\begin{remark}\label{rem:delay}
A representation of $h_D$ on the path space $C[0,1]$, without any discretization, is implicit in the work of Bank and
Dolinsky \cite{BD} on hedging with delayed information. Let $X$ be the coordinate process on $C[0,1]$ and
$\mathcal F_t=\sigma(X_u:u\le t)$. For the law $Q$ of a continuous martingale $M$,
\begin{equation}\label{eq:delay}
 h_D(Q\mid\mathbb W)\ =\ \min\ \liminf_{\delta\to0}\ \delta\,H(P^\delta\mid\mathbb W),
\end{equation}
where the minimum is taken over all families of laws $P^\delta$ on $C[0,1]$ which converge weakly to $Q$ and satisfy
$\E^{P^\delta}[X_t-X_s\mid\mathcal F_{(s-\delta)^+}]=0$ for $s\le t$: an observer who sees the path with the delay $\delta$
cannot predict its increments. The minimum is attained by the laws $Q^\delta$ of
$M^\delta_t=Y_t+\frac1\delta\int_{t-\delta}^t(M-Y)_u\,du$, where $Y=M_0+B$ with $B$ as in \eqref{eq:B} and $M-Y=0$ at
negative times; compare \cite[Section~2.2]{BD}. Indeed, $M^\delta\to M$ uniformly, as $M-Y$ is continuous, and the drift of $M^\delta$ is a martingale increment;
by Girsanov's theorem, data processing, the orthogonality of martingale increments and Theorem~\ref{thm:chain},
$\delta\,H(Q^\delta\mid\mathbb W)\le\frac1{2\delta}\int_{1-\delta}^1\E(M_t-Y_t)^2\,dt\le\frac12\,\E(M_1-Y_1)^2=h_D(Q\mid\mathbb W)$.
Conversely, if $X=Y+\int\alpha_u\,du$ with a Brownian motion $Y$ under $P^\delta$, then $\alpha_u$ is orthogonal to
$\mathcal F_{u-\delta}$, and as in \cite[Lemma~2.5]{BD} the Cauchy--Schwarz inequality gives
$\E^{P^\delta}\big(\int_s^t\alpha_u\,du\big)^2\le\delta\,\E^{P^\delta}\int_s^t\alpha_u^2\,du\le2\delta\,H(P^\delta\mid\mathbb W)$.
Hence limit points of the laws of $(X,Y)$ are laws of pairs of martingales w.r.t.\ their common filtration, and the lower
bound in the proof of Theorem~\ref{thm:chain} gives $2h_D(Q\mid\mathbb W)\le\E(X_1-Y_1)^2\le\liminf_{\delta\to0}2\delta\,H(P^\delta\mid\mathbb W)$.
Thus Theorem~\ref{thm:chain} is the limit of Lassalle's identity:
$\delta\,\mathrm{AW}_{2,\mathrm{CM}}(Q^\delta,\mathbb W)^2=2\delta\,H(Q^\delta\mid\mathbb W)\to\mathrm{AW}_{2,\mathrm{qv}}(Q,\mathbb W)^2$.
\end{remark}

\appendix

\section{Background on coding}\label{app:coding}

We recall how the entropy budget of Section~\ref{sec:codingintro} is related to the expected length of a
description. We then compare the coding problem of Section~\ref{sec:codingintro}, also at prescribed accuracy,
with the notions used in the proof of Theorem~\ref{thm:coding}.
We refer to \cite{CT} for a comprehensive account.

\subsection{Prefix codes and Shannon's source coding theorem}
Let $Z$ be a random variable with countably many values $z$ and probabilities $p_z>0$. A (binary) \emph{prefix code}
assigns to every value $z$ a finite word of zeros and ones such that no word is the beginning of another one, so that a
concatenation of words can be decoded word by word, without separators. By \emph{Shannon's source coding theorem}
\cite{Shannon}, see \cite[Chapter~5]{CT}, if $H(Z)<\infty$, the infimum $L^*$ of the expected lengths of prefix codes, counted
in nats, i.e.\ as the number of bits times $\log2$, satisfies $H(Z)\le L^*<H(Z)+\log2$; the upper bound holds for the \emph{Shannon code}, which gives the value $z$ a
word of $\lceil-\log_2p_z\rceil$ bits. Thus, for a code $q$ of a path $X$, the value $q(X)$ can be transmitted with
fewer than $H(q(X))+\log2$ nats on average, but not with fewer than $H(q(X))$, and the use of integer bit lengths does
not affect the limit in Theorem~\ref{thm:coding}.

\subsection{Entropy coding complexity, quantization and rate--distortion}
Recall that $D_X(r)$ is the least error at cost at most $r$ (Section~\ref{sec:codingintro}), and write
$N(X,\eps)=\inf\{H(q(X)):\E\|X-q(X)\|^2\le\eps^2\}$ for the least cost at error at most $\eps$. The same definitions apply to a random element $X$ of a metric space
$(E,\varrho)$, with measurable maps $q\colon E\to E$ of countable range and error
$(\E\,\varrho(X,q(X))^2)^{1/2}$, see \cite{GL}. For paths the encoder may use the entire c\`adl\`ag path, while
the error is measured in $L^2$.

\begin{itemize}
 \item \emph{Quantization (fixed-length coding).} Here only maps $q$ with at most $e^r$ values are admitted, and
 $e_X(r)$ is the smallest error $(\E\,\varrho(X,q(X))^2)^{1/2}$ of such a map. All indices are given the same length.
 \item \emph{Rate--distortion (Shannon).} The quantity $d_X(r)$ is the smallest error $(\E\,\varrho(X,\widehat X)^2)^{1/2}$ over all random
 elements $\widehat X$, jointly distributed with $X$, whose mutual information with $X$ satisfies $I(X;\widehat X)\le r$.
\end{itemize}
A map with at most $e^r$ values has entropy at most $r$, and
$I(X;\widehat X)\le H(\widehat X)$ for countably-valued $\widehat X$ (if $H(\widehat X)<\infty$, then
$I(X;\widehat X)=H(\widehat X)-H(\widehat X\mid X)$), hence
\begin{equation}\label{eq:coding-order}
 d_X(r)\ \le\ D_X(r)\ \le\ e_X(r)\qquad\text{for all }r .
\end{equation}
Moreover, if a reconstruction $\widehat X$ is computed from a message $\Xi$ with countably many values, then
$I(X;\widehat X)\le I(X;\Xi)\le H(\Xi)$. This allows us to use mutual information in lower bounds.

\emph{$\eps$-entropy.} The $\eps$-entropy of Kolmogorov and Tikhomirov \cite{KT} is the logarithm of the least number
$N_\eps(K)$ of balls of radius $\eps$ which cover a totally bounded set $K$. It is a \emph{worst-case} notion, whereas
in $N(X,\eps)$ both the cost and the squared error are averaged over the law of $X$. If $X\in K$ almost surely, then
$N(X,\eps)\le\log N_\eps(K)$, by mapping $X$ to the center of the first ball of a minimal cover which contains it. For
Brownian paths the worst-case notion is meaningful only for sets of paths of large probability, since the support of
the law in $L^2$ is not totally bounded.

\subsection{Construction of the Brownian code}\label{app:brownian-code}
The only information about the law of the path used in computing the error will be the decay of the second moments of its Fourier coefficients. Taking the sine and
cosine coefficients together makes this decay the same, up to a constant factor, for all martingales.

\begin{proof}[Proof of \eqref{eq:brownian-code}]
\emph{The Fourier coefficients.} The encoder uses the value $M_1$, although a jump at time $1$ is invisible in $L^2$.
Let $c=(M_0+M_1)/2$, so that $M-c$ has opposite values at the two endpoints. The pairs
$\sqrt2\bigl(\cos(k\pi t),\sin(k\pi t)\bigr)$ with odd $k\ge1$ form an orthonormal basis of $L^2[0,1]$, as is seen by
multiplying the complex Fourier basis by $e^{i\pi t}$. Throughout this proof, $k$ runs through the odd positive integers.
Let $x_k$ be the pair of coefficients of $M-c$. Integration by parts gives
\begin{equation}\label{eq:pair-energy}
 x_k=\frac{\sqrt2}{\pi k}\int_0^1\bigl(-\sin(k\pi t),\cos(k\pi t)\bigr)\,dM_t,\qquad\E|x_k|^2=\frac{2V}{\pi^2k^2};
\end{equation}
the boundary terms vanish since $\sin(k\pi)=0$, $\cos(k\pi)=-1$ and $(M_0-c)+(M_1-c)=0$, also if $M$ jumps at time $1$,
and the second identity follows from the martingale isometry.

\emph{The target error.} Let $x=(x_k)_{k\le R}$ and $s^2=\sum_{k\le R}k^2|x_k|^2$. We discard the pairs with $k>R$ and
aim for the error $s/R$ on the retained pairs. By Parseval's identity and \eqref{eq:pair-energy}, the resulting mean
squared error is
\[
 \E\Bigl[\frac{s^2}{R^2}+\sum_{k>R}|x_k|^2\Bigr]=\frac{2V}{\pi^2}\sum_k\frac1{\max(k,R)^2}=\frac{2V}{\pi^2R}+o(R^{-1}).
\]

\emph{One covering.} In the coordinates of the pairs, the ellipsoid of all $y$ with $\sum_kk^2|y_k|^2\le1$ has the semiaxes
$1,1,\frac13,\frac13,\frac15,\dots$, the $j$th of which is asymptotic to $1/j$. By Luschgy and Pag\`es
\cite[Theorem~2 and (1.9)--(1.10)]{LPcover}, the least radius of a covering of this ellipsoid by $N$ balls is asymptotic
to $1/\log N$. Hence it is covered by $e^{R+o(R)}$ balls of radius $1/R$. We project their centers onto the span of the
pairs with $k\le R$ and then onto the unit ball, which does not increase their distances to the points of the ellipsoid
with $y_k=0$ for $k>R$, and denote the results by $v_1,v_2,\dots$. If $s>0$, then $x/s$ is such a point, so that some
$v_j$ satisfies $|x-s\,v_j|\le s/R\le|x|$; the last inequality holds as $k\le R$ for the retained pairs. Hence the segment
from $0$ to $s\,v_j$ meets the sphere of radius $s/R$ about $x$. As $|v_j|\le1$, rounding the position on this segment to
the mesh $1/R$ shows that there is an integer $l$ with $0\le l\le Rs+1$ and
$\bigl|\,|x-(l/R)\,v_j|-s/R\,\bigr|\le1/R$. We take the first such pair $(j,l)$ in a fixed enumeration; if $s=0$, we take $j=1$ and $l=0$.

\emph{The code.} We transmit $j$ with a fixed length of $R+o(R)$ nats, followed by $l$ and by the integer nearest to $Rc$.
To transmit an integer $i$ we use the Shannon code for the probabilities proportional to $(1+|i|)^{-2}$, whose length is
$O(1+\log(1+|i|))$ nats. As $s\le R|x|\le R\|M-c\|$, Jensen's inequality bounds the expected length of the last two
words by $O_M(\log R)$, and the concatenation is a prefix code with expected length $R+o(R)$. The decoder reconstructs
$M$ by the function with the coefficient pairs $(l/R)\,v_j$, plus the last integer divided by $R$. By Parseval's
identity, its error in $L^2$ differs from $\bigl(s^2/R^2+\sum_{k>R}|x_k|^2\bigr)^{1/2}$ by at most $2/R$, which is
$o(R^{-1/2})$; hence the triangle inequality gives \eqref{eq:brownian-code}.
\end{proof}

\section{Jumps and singular quadratic variation}\label{app:jumps}

In the main part we split a martingale into a stochastic integral w.r.t.\ a Brownian motion and a remainder, which
collects the jumps and the singular continuous part, and we used that the remainder does not contribute to the leading
terms. We now prove both facts. We consider martingales with values in $\R^d$, since we need this generality in
Appendices~\ref{sec:dim} and~\ref{app:entropy-d}. The idea is that the quadratic variation of the remainder lives on a set
of times of Lebesgue measure zero. Therefore the remainder moves so little along a time grid with $m$ points that rounding
it to a space grid of mesh $m^{-1/2}$ costs only $o(m)$ nats, whereas for Brownian motion this cost is of the order $m$.

For an $\R^d$-valued martingale $M$ we write $[M]$ for the matrix of quadratic covariation processes, $a_t\,dt$ for the
absolutely continuous part of $d[M]_t$, so that $a_t$ is a predictable symmetric positive semidefinite matrix, and $\eta$
for the singular part.

\subsection{The decomposition}
\begin{lemma}\label{lem:split-d}
Let $M$ be an $\R^d$-valued martingale. After enlarging the filtered probability space by an independent $d$-dimensional
Brownian motion, there are a $d$-dimensional Brownian motion $B$ and an $\R^d$-valued martingale $N$ with $N_0=0$ such that
\begin{equation}\label{eq:split-d}
 M=M_0+\int\sqrt a\,dB+N,\qquad[N^i,B^j]=0\quad(i,j\le d),\qquad d[N]=\eta .
\end{equation}
\end{lemma}

\begin{proof}
By \cite[Theorem~I.4.18]{JS}, applied to the coordinates, we have $M=M_0+M^c+J$, where $M^c$ is a continuous martingale and
$J$ is a purely discontinuous martingale, both started in $0$. To separate the singular part of $d[M^c]$ by a predictable
set of times, we consider the finite measure $\Gamma\mapsto\E\int_0^1\mathbf 1_\Gamma\,d\tr[M^c]$ on the predictable
$\sigma$-field. Its singular part w.r.t.\ $\P\otimes dt$ is carried by a predictable set $G$ with $(\P\otimes dt)(G)=0$. We set
\[
 X=\int\mathbf 1_{G^c}\,dM^c,\qquad S=\int\mathbf 1_G\,dM^c,\qquad N=S+J,
\]
so that $M=M_0+X+N$. As $\mathbf 1_G\mathbf 1_{G^c}=0$ and as continuous martingales are orthogonal to $J$, the martingales $X$, $S$
and $J$ are pairwise orthogonal, and $[M]=[X]+[S]+[J]$.

Almost every section of $G$ is a Lebesgue null set, so that $d[S]$ is singular w.r.t.\ $dt$; so is $d[J]$, since $[J]$ is
the sum of the squared jumps \cite[Theorem~I.4.52]{JS}. By the choice of $G$, the matrix-valued measure
$\Gamma\mapsto\E\int_0^1\mathbf 1_\Gamma\,d[X]$, whose entries are dominated by its trace, has a predictable density $a$
w.r.t.\ $\P\otimes dt$. Hence $[X]_t-\int_0^ta_u\,du$ is a martingale; being continuous and of finite variation, it vanishes.
Thus $d[X]_t=a_t\,dt$ is the absolutely continuous part of $d[M]_t$, and $d[N]=\eta$.

It remains to write $X$ as a stochastic integral. Let $\Pi_s$ be the orthogonal projection onto the range of $a_s$, let
$(\sqrt{a_s})^\dagger$ be the inverse of $\sqrt{a_s}$ on its range, extended by $0$, and let $B'$ be the additional Brownian
motion. We set
\[
 B_t=\int_0^t(\sqrt{a_s})^\dagger\,dX_s+\int_0^t(I_d-\Pi_s)\,dB'_s ;
\]
for $d=1$ this is $\int_0^t\mathbf 1_{\{a_s>0\}}a_s^{-1/2}\,dX_s+\int_0^t\mathbf 1_{\{a_s=0\}}\,dB'_s$. The two integrals are
orthogonal with brackets $\int_0^t\Pi_s\,ds$ and $\int_0^t(I_d-\Pi_s)\,ds$, so that $[B]_t=t\,I_d$, and $B$ is a Brownian
motion by L\'evy's characterization. As $\int(I_d-\Pi)\,dX$ has zero bracket, $\int\sqrt a\,dB=\int\Pi\,dX=X$. Finally,
$[N^i,B^j]=0$, since $S$ is orthogonal to $X$ and to $B'$, and $J$ to all continuous martingales.
\end{proof}

\subsection{Rounding}
We round a martingale along a time grid and move the rounded value only when necessary. The number of steps in space is
then controlled by the variation along the time grid, which is small if $d[X]$ is singular.

\begin{lemma}\label{lem:rounding}
Let $X$ be a real-valued martingale with $X_0=0$ such that $d[X]$ is singular w.r.t.\ $dt$ almost surely, and let
$\eps>0$. For $m\ge1$ and $\delta\ge\eps/\sqrt m$ there are random variables $\widehat X_1,\dots,\widehat X_m$ with countably
many values such that $|X_{j/m}-\widehat X_j|\le\delta$ for all $j\le m$ and
\[
 H\bigl(\widehat X_1,\dots,\widehat X_m\bigr)=o(m)\quad\text{as }m\to\infty,\text{ uniformly in }\delta .
\]
\end{lemma}

\begin{proof}
Set $K_0=0$, and for $j\ge1$ let $K_j$ be the integer closest to $X_{j/m}/\delta$ among the integers between $K_{j-1}$ and
$X_{j/m}/\delta$. Then $e_j=X_{j/m}/\delta-K_j$ satisfies $|e_j|<1$, and we set $\widehat X_j=\delta K_j$. Since $K_j$ lies
between $K_{j-1}$ and $X_{j/m}/\delta$,
\[
 |K_j-K_{j-1}|+|e_j|=\Bigl|\frac{X_{j/m}}\delta-K_{j-1}\Bigr|\ \le\ \frac1\delta\,\bigl|X_{j/m}-X_{(j-1)/m}\bigr|+|e_{j-1}| .
\]
Summing over $j\le m$ gives $\sum_{j\le m}|K_j-K_{j-1}|\le\frac1\delta\sum_{j\le m}|X_{j/m}-X_{(j-1)/m}|$. For an
integer-valued random variable $K$ and $\theta>0$, Gibbs' inequality with the probabilities proportional to $e^{-\theta|k|}$
gives $H(K)\le\theta\,\E|K|+\log\coth\frac\theta2$. We apply this to the differences $K_j-K_{j-1}$ and use the
subadditivity of the entropy:
\begin{equation}\label{eq:grid-cost}
 \frac1m\,H(K_1,\dots,K_m)\ \le\ \frac\theta{\sqrt m\,\delta}\cdot\frac1{\sqrt m}\,\E\sum_{j\le m}\bigl|X_{j/m}-X_{(j-1)/m}\bigr|+\log\coth\frac\theta2 .
\end{equation}
By the Burkholder--Davis--Gundy inequality for $p=1$ \cite[Theorem~1.1]{MR}, applied on each interval
$I=(\frac{j-1}m,\frac jm]$, there is a constant $C$ with
\[
 \frac1{\sqrt m}\,\E\sum_{j\le m}\bigl|X_{j/m}-X_{(j-1)/m}\bigr|\ \le\ C\,\E\sum_I\sqrt{|I|\,[X](I)} .
\]
By \eqref{eq:dual-sqrt} with $a=0$, the sum on the right tends to $0$ almost surely as $m\to\infty$, and it is at most
$[X]_1^{1/2}$, by the Cauchy--Schwarz inequality. Hence the right-hand side tends to $0$ by dominated convergence. As
$\sqrt m\,\delta\ge\eps$, letting first $m\to\infty$ and then $\theta\to\infty$ in \eqref{eq:grid-cost} gives
$H(K_1,\dots,K_m)=o(m)$, uniformly in $\delta$.
\end{proof}

\subsection{The remainder does not contribute}
For $\R^d$-valued $X$ we define $F_X$ by \eqref{eq:price} with the norm of $L^2([0,1];\R^d)$. We define $X^n$ and
$L_n(U;b)$ as in Section~\ref{sec:noise}; for a random vector $U$ in $(\R^d)^n$ the noise $Z$ is a standard normal vector in
$(\R^d)^n$.

\begin{lemma}\label{lem:singular}
Let $X$ be an $\R^d$-valued martingale with $X_0=0$ such that $d\tr[X]$ is singular w.r.t.\ $dt$ almost surely.
\begin{itemize}
 \item[(a)] $F_X(\lambda)=o(\sqrt\lambda)$ as $\lambda\downarrow0$.
 \item[(b)] If $b\to c\in(0,\infty]$ and $b/n\to0$, then $L_n(X^n;b)\to0$.
\end{itemize}
\end{lemma}

\begin{proof}
We may assume that $d=1$. Indeed, codes for the coordinates together give a code for $X$, so that $F_X$ is at most the sum
of the prices of the coordinates; the same holds for $L_n$, by the subadditivity of $\mathrm h$. We use
Lemma~\ref{lem:rounding} and set $\widehat X_0=0$.

(a) Let $k\in\mathbb N$, $m=\lceil k/\sqrt\lambda\rceil$ and $\delta=m^{-1/2}$. We describe $X$ on
$[\frac jm,\frac{j+1}m)$ by $\widehat X_j$. As the increments of $X$ are orthogonal, the expected squared error at a time in
this interval is at most $2\,\E(X_{(j+1)/m}-X_{j/m})^2+\frac2m$. Hence, by \eqref{eq:gibbs},
\[
 F_X(\lambda)\ \le\ \frac2m\bigl(\E X_1^2+1\bigr)+\lambda\,H\bigl(\widehat X_1,\dots,\widehat X_m\bigr)
 \ \le\ \frac{2\sqrt\lambda}k\bigl(\E X_1^2+1\bigr)+o(\sqrt\lambda).
\]
Letting first $\lambda\downarrow0$ and then $k\to\infty$ proves (a).

(b) If $U$ is a square-integrable random vector in $\R^n$ and $\widehat U$ a random vector with countably many values such
that $(U,\widehat U)$ is independent of $Z$, then, in analogy with \eqref{eq:gibbs},
\begin{equation}\label{eq:reveal}
 L_n(U;b)\ \le\ \frac{2b}n\,H(\widehat U)+\frac1b\,\E|U-\widehat U|^2 .
\end{equation}
Indeed, by the chain rule $I_n(U;b)\le H(\widehat U)+I(U;U+bZ/\sqrt n\mid\widehat U)$, and the last term is at most the
expected relative entropy of $N(U,\frac{b^2}n\mathrm{Id})$ w.r.t.\ $N(\widehat U,\frac{b^2}n\mathrm{Id})$, which is
$\frac n{2b^2}\E|U-\widehat U|^2$.

Let $k\in\mathbb N$ and $\delta=\sqrt{b/(kn)}$. If $b\le k$ we use the grid of all observation times, i.e.\ $m=n$, and if $b>k$
the coarser one with $m=\lceil kn/b\rceil\le n$. Then $m\to\infty$, and $\sqrt m\,\delta$ equals $\sqrt{b/k}$ in the first case
and is at least $1$ in the second, hence bounded away from $0$. For $i\le n$ let $\frac jm$ be the last time of the grid with
$\frac jm\le\frac in$. We approximate $X_{i/n}$ by $\widehat X_j$ and $X_1$ by $\widehat X_m$. Let $\widehat U$ be the
resulting approximation of $X^n=(X_{i/n}-\frac12X_1)_{i\le n}$. Then
\[
 \E|X^n-\widehat U|^2\ \le\ 2\sum_{i\le n}\E\bigl(X_{i/n}-X_{j/m}\bigr)^2+2n\bigl(\tfrac32\delta\bigr)^2 .
\]
The sum on the right vanishes if $m=n$. If $b>k$, each interval $[\frac jm,\frac{j+1}m)$ contains at most $2n/m\le2b/k$ of
the times $\frac in$, so that the sum is at most $\frac{2b}k\E X_1^2$. As $n\delta^2=b/k$, the right-hand side is in both
cases at most $\frac bk(4\,\E X_1^2+5)$. Moreover, $\frac{2b}nH(\widehat X_1,\dots,\widehat X_m)=\frac{2b}n\,o(m)\to0$, since
$bm/n\le k+b/n$. By \eqref{eq:reveal}, $\limsup_nL_n(X^n;b)\le\frac1k(4\,\E X_1^2+5)$, and letting $k\to\infty$ proves (b).
\end{proof}

\begin{proof}[Proof of Lemma~\ref{lem:split}]
The decomposition is Lemma~\ref{lem:split-d} for $d=1$, and $F_N(\lambda)=o(\sqrt\lambda)$ is Lemma~\ref{lem:singular}(a)
for $X=N$.
\end{proof}

\section{Coding complexity in higher dimensions}\label{sec:dim}
The proofs of Sections~\ref{sec:proofcoding} and~\ref{sec:proofsmb} carry over to $\R^d$ with two changes.
A matrix-valued volatility enters the coding error through its nuclear norm (see \eqref{eq:matrix-price}).
In the case of equality Brenier's theorem takes the place of the comonotone coupling.

\subsection{Statements}
Let $M$ be an $\R^d$-valued square-integrable c\`adl\`ag martingale. Now $\|\cdot\|$ denotes the norm of
$L^2([0,1];\R^d)$, and we use the definition of $D_M$ from Section~\ref{sec:codingintro}. With
$a_t\,dt$ the absolutely continuous part of $d[M]_t$, as in Appendix~\ref{app:jumps}, we set
\[
 A(M)=\E\int_0^1\tr\sqrt{a_t}\,dt .
\]
Given $\mu\preceq_c\nu$ on $\R^d$ with finite second moments, we define
\[
 \MT(\mu,\nu)=\sup\Bigl\{\E\int_0^1\tr\sigma_t\,dt:\ M_t=M_0+\int_0^t\sigma_s\,dB_s,\ M_0\sim\mu,\ M_1\sim\nu\Bigr\},
\]
where $\sigma_s$ is symmetric positive semidefinite and $B$ is a $d$-dimensional Brownian motion, and we call the
optimizer, which is unique in law \cite{BBHK}, stretched Brownian motion. We write $\gamma_d$ for the standard Gaussian
law on $\R^d$ and set
\[
 \MCov(\rho,\gamma_d)=\sup\bigl\{\E[Y\cdot Z]:\ Y\sim\rho,\ Z\sim\gamma_d\bigr\}.
\]
Since $\gamma_d$ is absolutely continuous, the maximizing coupling is unique and given by a map $T_\rho=\nabla f$ with
$f$ convex, by Brenier's theorem. Then \eqref{eq:static} and \eqref{eq:smbrep} hold in $\R^d$, with
$T_{\pi^*_{M_0}}$ in place of the one-dimensional map \cite{BBHK}.

\begin{theorem}\label{thm:coding-d}
For every $\R^d$-valued martingale $M$,
\[
 \lim_{R\to\infty}\sqrt R\,D_M(R)=\frac{\sqrt2}{\pi}\,A(M).
\]
\end{theorem}

\begin{theorem}\label{thm:smb-d}
\begin{itemize}
 \item[(a)] Let $M$ be a martingale from $\mu$ to $\nu$. Then $A(M)\le\MT(\mu,\nu)$ and
 \[
  \lim_{R\to\infty}\sqrt R\,D_M(R)\le\frac{\sqrt2}{\pi}\,\MT(\mu,\nu),
 \]
 with equality in either inequality if and only if $M$ is stretched Brownian motion.
 \item[(b)] Let $M$ be a martingale with $M_0=0$ and $\E|M_1|^2\le V$. Then
 \[
  \lim_{R\to\infty}\sqrt R\,D_M(R)\le\frac{\sqrt{2dV}}{\pi},
 \]
 with equality if and only if $M=\sqrt{V/d}\,B$ for some $d$-dimensional Brownian motion $B$.
\end{itemize}
\end{theorem}

\subsection{Scaling of Brownian motion by a matrix}
For a $d\times d$ matrix $K$ we write $\|K\|_*=\tr\sqrt{KK^\top}$ for its nuclear norm, i.e.\ the sum of the singular
values. For $d=1$ we have $\|K\|_*=|K|$.

Let $W$ be a $d$-dimensional standard Brownian motion and $K$ a fixed $d\times d$ matrix. We write
$K=\sum_js_ju_jv_j^\top$, summing over the singular values $s_j>0$, with orthonormal systems $(u_j)$ and $(v_j)$. Then
$KW=\sum_js_ju_jW^j$ with independent scalar Brownian motions $W^j=v_j^\top W$, and as $\lambda\downarrow0$,
\begin{equation}\label{eq:matrix-price}
 \inf_{\widehat Y}\Bigl\{\E\|KW-\widehat Y\|^2+\lambda\,I\bigl(KW;\widehat Y\bigr)\Bigr\}=\tfrac{2\sqrt2}\pi\,\|K\|_*\sqrt\lambda+o(\sqrt\lambda),
\end{equation}
where the infimum is taken over all random elements $\widehat Y$ of $L^2([0,1];\R^d)$ jointly distributed with $W$. The
same holds if $\widehat Y$ ranges over the functions of $W$ with at most $e^r$ values and $I(KW;\widehat Y)$ is replaced by
$r$. For $d=1$ this is \eqref{eq:bm-price}. For the upper bound we quantize each $W^j$ with $e^{r_j}$ values, where
$r_j=\frac{\sqrt2}\pi s_j/\sqrt\lambda$, and apply \eqref{eq:bm-price} with $e_B$ to each $j$; the joint quantizer has
$e^{\sum_jr_j}$ values. For the lower bound, let $r_j=I(W^j;u_j^\top\widehat Y)$. By \eqref{eq:chronological}, applied to the
independent blocks $W^j$ with deterministic coefficients and to $u_j^\top\widehat Y$ in place of $Y_j$, and as $KW$ and
$(W^j)_j$ determine each other, we have $\sum_jr_j\le I(KW;\widehat Y)$. Since the $u_j$ are orthonormal,
\[
 \E\|KW-\widehat Y\|^2\ \ge\ \sum_j\E\bigl\|s_jW^j-u_j^\top\widehat Y\bigr\|^2\ \ge\ \sum_js_j^2\,d_B(r_j)^2 ,
\]
and \eqref{eq:bm-price} applies to each $j$.

\subsection{Proof of Theorem~\ref{thm:coding-d}}
The proof given in Section~\ref{sec:proofcoding} carries over with the following modifications.
\begin{itemize}
 \item \emph{Prices.} Lemma~\ref{lem:price} and the inequalities \eqref{eq:gibbs} and \eqref{eq:triangle}
 do not use the dimension. Codes for the coordinates $X^1,\dots,X^d$ together give a code for $X$, so that
 $F_X\le\sum_jF_{X^j}$; by the Cauchy--Schwarz inequality, \eqref{eq:brownian-bound} holds with $\E|X_1-X_0|^2$ and
 the additional factor $\sqrt d$.
 \item \emph{Stochastic integrals.} In the proof of Proposition~\ref{prop:steps}, $K_i=\ell_i\sigma_i$ is a matrix, and the two infima in
 \eqref{eq:block-prices} are replaced by the two prices in \eqref{eq:matrix-price} for $K=K_i$, with mutual information
 and with functions of $W_i$ taking at most $e^r$ values, respectively; the rest of that proof does not use the
 dimension. In \eqref{eq:ito-price} the limit is
 $\tfrac{2\sqrt2}\pi\E\int_0^1\|\sigma_t\|_*\,dt$, and the approximation uses that $\|\cdot\|_*$ is a norm which is
 bounded by $\sqrt d$ times the Hilbert--Schmidt norm.
 \item \emph{Jumps and singular parts.} Lemma~\ref{lem:split} holds in $\R^d$, by Lemmas~\ref{lem:split-d}
 and~\ref{lem:singular}(a). As $\|\sqrt{a_t}\|_*=\tr\sqrt{a_t}$, the limit in \eqref{eq:ito-price} for $\int\sqrt a\,dB$ is
 $\tfrac{2\sqrt2}\pi A(M)$.
\end{itemize}
The theorem follows as in Section~\ref{sec:proof1}. $\square$

\subsection{Proof of Theorem~\ref{thm:smb-d}}
The proof in Section~\ref{sec:proofsmb} carries over. By \eqref{eq:split-d}, $d[M^i,B^j]_t=(\sqrt{a_t})_{ij}\,dt$, so that
\eqref{eq:covariance} becomes $A(M)=\E[M_1\cdot B_1]$, and \eqref{eq:covariance-bound} holds with
$\MCov(\cdot,\gamma_d)$. In the case of equality in part (a), Brenier's theorem takes the place of the uniqueness of the
comonotone coupling and gives $M_1=T_{\pi^*_{M_0}}(B_1)$. In the converse, $|\sigma_t|$ is replaced by
$\|\sigma_t\|_*=\tr\sqrt{\sigma_t\sigma_t^\top}\ge\tr\sigma_t$. In part (b), $\E|B_1|^2=d$ gives $A(M)\le\sqrt{dV}$, with
equality if and only if $M_1=\sqrt{V/d}\,B_1$. Theorem~\ref{thm:coding-d} turns the statements on $A(M)$ into those on
the leading coefficient. $\square$

\begin{remark}
For $d\ge2$ there exist Bass martingales between irreducible marginals which differ from stretched Brownian motion
\cite{BHP}. By Theorem~\ref{thm:smb-d}, the leading term in their coding error is strictly smaller.
For the existence of Bass martingales and the decomposition of stretched Brownian motion into
Bass martingales we refer to \cite{BBST,ST}.
\end{remark}
\section{Specific relative entropies in higher dimensions}\label{app:entropy-d}

The transport identity extends to $\R^d$ upon taking the trace of the quadratic variation.
For the noisy observations we can diagonalize the covariance on each block and apply the one-dimensional
calculation to each eigenvalue. We do not treat the Poisson--Rayleigh walk of Section~\ref{sec:gantert} in dimension
$d\ge2$.

\subsection{The transport identity}
Let $M$ be an $\R^d$-valued martingale from $\mu$ to $\nu$ with law $Q$, and let $\mathbb W$ be
Wiener measure with initial law $\mu$. As in Appendix~\ref{app:jumps}, we write $d[M]_t=a_t\,dt+\eta(dt)$,
where $\eta$ is singular w.r.t.\ $dt$, and set $s_t=\sqrt{a_t}$ and $V=\E|M_1-M_0|^2$. The definitions
in Section~\ref{sec:entropy} take the form
\begin{align*}
 h_D(Q\mid\mathbb W)&=\frac12\,\E\Bigl[\int_0^1\tr\bigl((s_t-I_d)^2\bigr)\,dt+\tr\eta([0,1])\Bigr],\\
 h_G(Q\mid\mathbb W)&=\frac12\,\E\Bigl[\int_0^1\bigl(\tr a_t-d-\log\det a_t\bigr)\,dt+\tr\eta([0,1])\Bigr],
\end{align*}
with $\log0=-\infty$. We define $h_G^\circ$ as in Section~\ref{sec:specific} and set $\mathrm{AW}_{2,\mathrm{qv}}(Q,\mathbb W)^2=\inf\E\tr[X-Y]_1$,
where the infimum is taken over all bicausal couplings as in Section~\ref{sec:chain}.

\begin{theorem}[Chain of inequalities in $\R^d$]\label{thm:chain-d}
We have
\[
 W_2(\nu,\mu*\gamma_d)^2\ \le\ \mathrm{AW}_{2,\mathrm{qv}}(Q,\mathbb W)^2\ =\ 2h_D(Q\mid\mathbb W)\ \le\ 2h_G(Q\mid\mathbb W).
\]
Moreover,
\begin{equation}\label{eq:hd-d}
 h_D(Q\mid\mathbb W)=\frac{V+d}2-A(M)
 =\frac{V+d}2-\frac{\pi}{\sqrt2}\lim_{R\to\infty}\sqrt R\,D_M(R).
\end{equation}
Among the martingales from $\mu$ to $\nu$, the Dereich entropy is minimal precisely for stretched
Brownian motion.
\end{theorem}

\begin{proof}[Proof of Theorem~\ref{thm:chain-d}]
The proof of Theorem~\ref{thm:chain} carries over with the following changes. For a bicausal coupling $(X,Y)$ and
an interval $I$, the matrix of the brackets of $(X,Y)$ on $I$ is positive semidefinite, and $[Y](I)=|I|\,I_d$. Hence
the Cauchy--Schwarz inequality for the terms $e_j^\top[X,Y](I)\,e_j$, with an orthonormal eigenbasis $(e_j)$ of $[X](I)$,
gives
\[
 \tr[X,Y](I)\ \le\ \sum_j\bigl(|I|\,e_j^\top[X](I)\,e_j\bigr)^{1/2}=|I|\tr\sqrt{[X](I)/|I|} .
\]
Summing over a partition and letting the mesh tend to $0$, the right-hand side tends to $\int_0^1\tr s_t\,dt$, by the
proof of \eqref{eq:dual-sqrt}, applied to the entries of $[X]$, and since $(\tr\sqrt A)^2\le d\tr A$. As $\tr[Y]_1=d$,
\[
 \tr[X-Y]_1\ \ge\ \tr[X]_1+d-2\int_0^1\tr s_t\,dt=\int_0^1\tr\bigl((s_t-I_d)^2\bigr)\,dt+\tr\eta([0,1]),
\]
hence $\mathrm{AW}_{2,\mathrm{qv}}(Q,\mathbb W)^2\ge2h_D(Q\mid\mathbb W)$. For the converse inequality we take $Y=M_0+B$
with the Brownian motion $B$ of Lemma~\ref{lem:split-d}; then $[M,Y]_1=\int_0^1s_t\,dt$. The first inequality holds as in Section~\ref{sec:chain}, since
$\E\tr[X-Y]_1=\E|X_1-Y_1|^2$. For the second inequality we apply $(s-1)^2\le s^2-1-2\log s$ to each eigenvalue of $s_t$. Expanding the square in $h_D$ gives the first
equality in \eqref{eq:hd-d}, and the second follows from Theorem~\ref{thm:coding-d}. Since
$V=\int|y|^2\,\nu(dy)-\int|x|^2\,\mu(dx)$, the last assertion is Theorem~\ref{thm:smb-d}(a).
\end{proof}

\emph{The cost of using a Brownian code.}
We use the code of Theorem~\ref{thm:mismatch} on each coordinate and concatenate the messages; lengths and squared
errors add. As in the proof of Theorem~\ref{thm:mismatch}, with Theorem~\ref{thm:coding-d} in place of
Theorem~\ref{thm:coding}, the excess cost of this code on $M$, divided by the cost $2\lambda_RR$ of one Brownian
coordinate, tends to $\frac{d+V}2-A(M)=h_D(Q\mid\mathbb W)$.

\subsection{Noisy observations} 
Denote the eigenvalues of $s_t=\sqrt{a_t}$ by $s_t^1,\dots,s_t^d$. We use the notation of Section~\ref{sec:specific} with
independent standard Gaussian vectors $Z_0,\dots,Z_{n-1}$ in $\R^d$, independent of $M$ and of the reference Brownian
motion. In particular, $Q_n^\tau$ and $\mathbb W_n^\tau$ are the laws of $(X_0,Y_n^\tau(X))$ under $Q$ and $\mathbb W$, where
$Y_n^\tau(X)=\bigl(X_{i/n}-X_{(i-1)/n}+\tau(Z_i-Z_{i-1})\bigr)_{i=1}^n$ and $Z_n=-Z_0$.

\begin{theorem}\label{thm:noise-d}
Let $M$ be an $\R^d$-valued martingale.
\begin{itemize}
 \item[(a)] If $\tau_n=c/\sqrt n$ with $0<c<\infty$, then
 \[
  \frac1n\,H\bigl(Q_n^{\tau_n}\bigm|\mathbb W_n^{\tau_n}\bigr)\ \longrightarrow\ \E\Bigl[\int_0^1\sum_{j=1}^d\psi_c(s_t^j)\,dt+\frac{\tr\eta([0,1])}{2\sqrt{1+4c^2}}\Bigr],
 \]%
 with $\psi_c$ as in Theorem~\ref{thm:noise}(a). In particular,
 \[
  \lim_{c\downarrow0}\lim_{n\to\infty}\frac1nH\bigl(Q_n^{c/\sqrt n}\bigm|\mathbb W_n^{c/\sqrt n}\bigr)=h_G(Q\mid\mathbb W).
 \]
 \item[(b)] If $\sqrt n\,\tau_n\to\infty$ and $\tau_n/\sqrt n\to0$, then
 \begin{gather*}
  \frac{2\tau_n}{\sqrt n}\Bigl[\mathrm h\bigl(Y_n^{\tau_n}(M)\bigm|M_0\bigr)-\mathrm h\bigl(Y_n^{\tau_n}(0)\bigr)\Bigr]\ \longrightarrow\ A(M),\\
  \frac{2\tau_n}{\sqrt n}\,H\bigl(Q_n^{\tau_n}\bigm|\mathbb W_n^{\tau_n}\bigr)\ \longrightarrow\ h_D(Q\mid\mathbb W)=\frac{V+d}2-A(M).
 \end{gather*}%
\end{itemize}
\end{theorem}

In particular, \eqref{eq:dereich-limit} holds in $\R^d$, by part (b) with $\tau_n=n^{-1/4}$.

\begin{proof}[Proof of Theorem~\ref{thm:noise-d}]
The proof of Theorem~\ref{thm:noise} carries over. We indicate the changes. Vectors in $(\R^d)^n$ are written
$U=(U_i)_{i=1}^n$ with $U_i\in\R^d$, and $I_n(U;b)$, $L_n(U;b)$ are defined as before with a standard normal vector $Z$
in $(\R^d)^n$. Then \eqref{eq:noise-levels}, \eqref{eq:noise-split} and \eqref{eq:noise-triangle} hold verbatim, and the martingale $N$ of
Lemma~\ref{lem:split-d} satisfies $L_n(N^n;b)\to0$ by Lemma~\ref{lem:singular}(b). For a $d\times d$ matrix $S$ with singular values
$\varsigma_1(S)\ge\dots\ge\varsigma_d(S)$ and $b\in(0,\infty]$ we put $G_b(S)=\sum_jg_b(\varsigma_j(S))$; thus
$G_b(s_t)=\sum_jg_b(s_t^j)$ and $G_\infty(s_t)=\tr s_t$.

\emph{Comparison with Brownian motion.} The densities $w$ and $p(\cdot\mid M^n)$ factor over the $d$ coordinates. Hence
$\E\log\frac{p(Y\mid M^n)}{w(Y)}$ is the sum of the corresponding terms for the coordinates of $M$, also if these are
dependent. By Lemma~\ref{lem:noise-shift}(c), the left-hand side of \eqref{eq:noise-split} equals
$d\,g_{b,n}(1)+\frac12g_{b,n}'(1)(V-d)$.

\emph{Information in the noisy observations.} We show that $L_n(M^n;b)\to\E\int_0^1G_c(s_t)\,dt$ if $b\to c\in(0,\infty]$ and
$b/n\to0$. For a simple integrand we argue as in the proof of Proposition~\ref{prop:noise-info}. Given $\sigma_k=S$, we
write the levels of the block $U^{(k)}$ in an orthonormal basis of left singular vectors of $S$. As the noise is
invariant under rotations, the block and its noisy version then split into $d$ independent scalar blocks as in
Lemma~\ref{lem:noise-shift}(a), with the singular values of $S$ as scales, so that the main term becomes
$\sum_k\frac{m_k}n\,\E G_b(\sigma_k)$. For general martingales we use two facts. First, a square-integrable martingale
$X$ satisfies $L_n(X^n;b)\le\sqrt d\,(\E|X_1-X_0|^2)^{1/2}$, by the subadditivity of $\mathrm h$ over the
coordinates, Lemma~\ref{lem:noise-shift}(b) and the Cauchy--Schwarz inequality. Second, for the Frobenius norm
$|\cdot|_F$ we have $|G_c(S)-G_c(S')|\le\sqrt d\,|S-S'|_F$, by the $1$-Lipschitz continuity of $g_c$, Mirsky's
inequality $\sum_j(\varsigma_j(S)-\varsigma_j(S'))^2\le|S-S'|_F^2$ and the Cauchy--Schwarz inequality. Thus the
approximation works with $\xi_j^2=\E\int_0^1|s_t-\sigma^{(j)}_t|_F^2\,dt$ and with $\sqrt d\,\xi_j$ in place of
$\xi_j$.

\emph{Conclusion.} As $V=\E\int_0^1\tr a_t\,dt+\E\tr\eta([0,1])$, the right-hand side of \eqref{eq:noise-limit} is now the sum
over the eigenvalues $s_t^j$, with $\tr\eta$ in place of $\eta$, and we conclude as in the proof of
Theorem~\ref{thm:noise}, where the bound for the dominated convergence is now $d+\frac12V_x$.
\end{proof}

\subsection{Gantert's inequality}\label{app:gantert-bound}

For continuous martingales started at $0$, the inequality $h_G\le h_G^\circ$ was proved by
F\"ollmer \cite[Theorem~17]{Foellmer} in dimension one, in \cite[Theorem~1.1]{BB} for $\R^d$ and absolutely continuous quadratic
variation, and by Cont \cite[Lemma~2.3]{Cont} in $\R^d$ in general. Theorem~\ref{thm:noise-d} gives a short proof for every square-integrable c\`adl\`ag martingale $M$ in
$\R^d$, with any initial law and including the singular part. Together with Theorem~\ref{thm:chain-d} this yields F\"ollmer's
inequality $\mathrm{AW}_{2,\mathrm{qv}}(Q,\mathbb W)^2\le2h_G^\circ(Q\mid\mathbb W)$ for all such martingales.

Indeed, if we add the independent noise $\frac c{\sqrt n}(Z_i-Z_{i-1})$ to the increments, $Q_n$ and $\mathbb W_n$ turn into
$Q_n^{c/\sqrt n}$ and $\mathbb W_n^{c/\sqrt n}$. By the data processing inequality,
$H(Q_n\mid\mathbb W_n)\ge H\bigl(Q_n^{c/\sqrt n}\bigm|\mathbb W_n^{c/\sqrt n}\bigr)$ for all $n$ and $c>0$.
Dividing by $n$ and letting first $n\to\infty$ and then $c\downarrow0$, we obtain
$h_G^\circ(Q\mid\mathbb W)\ge h_G(Q\mid\mathbb W)$ by Theorem~\ref{thm:noise-d}(a).

\section*{Funding}
MB gratefully acknowledges financial support from FWF through P34743, P35197, and FW506064. MB and MZ gratefully
acknowledge financial support from OeNB through AB1898311.
This research was funded in whole or in part by the Austrian Science Fund (FWF) [doi: 10.55776/P35197].
For open access purposes, the authors have applied a CC BY public copyright license to any author-accepted manuscript
version arising from this submission.

\section*{AI disclosure}
The authors made substantial use of the AI assistants Claude (Anthropic) and ChatGPT (OpenAI) in preparing this work,
in particular for improving the presentation and for developing and checking proofs. The authors take full
responsibility for the AI-assisted content of the paper.

\raggedbottom

\end{document}